\documentclass[11pt]{article}
\usepackage{amsmath,amssymb,amsthm,mathtools,enumitem,fullpage,physics}
\usepackage{mathrsfs}
\usepackage[T1]{fontenc}
\usepackage{parskip}
\usepackage{xcolor}
\usepackage{appendix}
\newcommand{\R}{\mathbb{R}}
\renewcommand{\L}{\mathcal{L}}
\newcommand{\K}{\mathcal{K}}

\newcommand{\G}{\mathcal{G}}
\newcommand{\E}{\mathcal{E}}
\newcommand{\Real}{\operatorname{Re}}
\newcommand{\app}{\mathrm{app}}
\newcommand{\txts}{\mathrm{small}}
\newtheorem{lemma}{Lemma}[section]
\newtheorem{proposition}[lemma]{Proposition}
\newtheorem{corollary}[lemma]{Corollary}
\newtheorem{remark}[lemma]{Remark}
\newtheorem{theorem}[lemma]{Theorem}
\newtheorem{assumption}[lemma]{Assumption}
\numberwithin{equation}{section}
\title{Nonlinear stability of critical Fisher--KPP fronts with weak nonlocal advection}
\author{%
  Slim Ibrahim\thanks{Email: \texttt{ibrahims@uvic.ca}}
  and
  Zongzhi Yue\thanks{Email: \texttt{zongzhi@uvic.ca}}\\[0.5em]
  {\small Department of Mathematics and Statistics, University of Victoria}\\
  {\small Victoria, BC Canada}%
}
\date{Dec 2nd, 2026}
\begin{document}
\maketitle
\begin{abstract}
We study the nonlinear stability of the critical travelling front, with
speed $c=2$, for the one-dimensional Fisher--KPP equation with weak
nonlocal advection. We show that if the initial perturbation is small in
a weighted $W^{1,1}(\mathbb{R})$ norm, then the perturbation and its
first spatial derivative decay like $t^{-3/2}$ in $L^\infty(\mathbb{R})$
as $t\to\infty$. This is the same decay rate as for the classical
Fisher--KPP front. The estimate holds uniformly in the interaction
strength, for every sufficiently small strength of either sign. The
interaction kernel may be odd and discontinuous. We only require that
the kernel and its distributional derivative satisfy an exponential
moment condition.

The proof is built on an approximate resolvent kernel, which we
construct by matching spatial modes at the source point. Only
interactions that cross the source contribute to the matching error.
The moment condition therefore makes this error decay exponentially
with distance from the source, uniformly for spectral parameters near
zero. A Neumann series corrects the approximate kernel. The resolvent
identity then gives Lipschitz control of the resolvent in
$\sqrt{\lambda}$ near the edge of the essential spectrum. Inverting the
Laplace transform yields the linear semigroup estimates, which close the
nonlinear argument.
    \end{abstract}



\section{Introduction}
\label{intro:section}
In this paper, we focus on the asymptotic stability of critical
travelling fronts of the Fisher--KPP equation with nonlocal advection.
\begin{equation*}
    u_t
    =
    u_{xx}
    +\beta\,\partial_x\left[(\K*u)u\right]
    +u(1-u),
    \qquad x\in\R,\quad t>0,
\end{equation*}Here $u$ denotes the population density, $\beta\in\R$
measures the nonlocal interaction strength, and
$\K$ is an interaction kernel.
The convolution is defined by
\begin{align*}
    (\K*u)(t,x)
    :=
    \int_{\R}\K(z)u(t,x-z)\,dz.
\end{align*}
Nonlocal advection describes directed movement in models of aggregation
and pattern formation \cite{Topaz_Bertozzi_Lewis_2006,potts2019spatial,giunta2024weakly}
and of cell adhesion and tumour invasion \cite{Armstrong2006Continuum,hillen2020nonlocal,sherratt2009boundedness}.
In related Keller--Segel models, a chemical signal directs movement \cite{hamel2020propagation,henderson2022slow,nadin2008traveling}.
With population growth, these models have been used to study spreading speeds
and travelling fronts \cite{nadin2008traveling,salako2017spreading,salako2019chemotaxis}.

To study the travelling wave, we consider a frame moving to the left with speed $c>0$. The equation takes the form
\begin{equation}
    u_t
    =
    u_{xx}-cu_x
    +\beta\,\partial_x\left[(\K*u)u\right]
    +u(1-u),
    \qquad x\in\R,\quad t>0,
    \label{mother eq}
\end{equation}
where $x=y+ct$ is the moving coordinate and $y$ denotes the original
spatial coordinate. A travelling-wave profile is stationary in the moving
frame and satisfies
\begin{equation}
    \label{eq:TW-profile}
    U_\beta''-cU_\beta'
    +\beta\,\partial_x\left[(\K*U_\beta)U_\beta\right]
    +U_\beta(1-U_\beta)=0,\qquad
    U_\beta(-\infty)=0,
    \quad
    U_\beta(+\infty)=1.
\end{equation}
For the classical Fisher--KPP equation ($\beta=0$), travelling fronts
connecting $0$ and $1$ exist for all $c\geq2$. Here we fix $c=2$.
Under Assumption \ref{ass:kernel}, Lemma \ref{ass:profiles} gives a
strictly positive profile $U_\beta$ for all sufficiently small $|\beta|$.
We are interested in the asymptotic stability of these nonlocal profiles.

For classical Fisher--KPP fronts travelling at a supercritical
speed $c>2$, a suitable exponential weight opens a spectral gap and yields
exponential decay of localised perturbations \cite{SATTINGER1976312}.
At the critical speed $c=2$, this gap closes. The gap also closes for the
nonlocal equation because the advection term is quadratic in $u$ and leaves the linearisation at the end state $u=0$ unchanged. With the leading-edge weight $e^x$, the nonlocal equation has the same spatial roots $\pm\sqrt{\lambda}$ as the classical equation. They coalesce at $\lambda=0$, where the weighted essential spectrum meets
the imaginary axis. The spectral-gap argument for exponential decay
therefore breaks down.

To address this difficulty, Gallay \cite{gallay1994local} used a renormalisation group argument to establish the sharp $t^{-3/2}$ decay rate for localised perturbations of the classical critical Fisher--KPP front. Faye and Holzer \cite{faye2019asymptotic} subsequently recovered this decay rate using pointwise semigroup estimates. There are also generalisations to critical parabolic waves by Avery and Scheel \cite{avery2021asymptotic} using a resolvent expansion approach. This raises the question of whether the same decay rate persists in the presence of nonlocal advection.

When the nonlocal advection term presents, several results on the stability of travelling waves have been obtained for Keller-Segel models. For parabolic-elliptic Keller-Segel models with logistic type sources, Shen \cite{Shen2026ChemotaxisStability} established nonlinear stability with sufficiently large wave speed. Liang and Wu \cite{LiangWu2026SpectralStability} proved spectral stability at noncritical speeds in a class of Keller-Segel systems. Avery, Holzer, and Scheel \cite{AveryHolzerScheel2025Chemorepulsion} established marginal spectral stability for similar models at the crirical wave speed. These works address noncritical stability or the spectral stability of critical fronts, but do not establish nonlinear stability at the critical wave speed. To our knowledge, the nonlinear $t^{-3/2}$ decay rate has not previously been established for critical Fisher--KPP fronts with nonlocal advection, even when the advection strength is small.

Our analysis builds on the pointwise semigroup method of
Zumbrun and Howard for viscous shock waves \cite{zumbrun1998pointwise} and its subsequent development \cite{Zumbrun_Howard_2002,Howard_2002,mascia2004stability}. For a local second-order operator, matching the decaying spatial modes at each end in the middle gives the resolvent kernel. Then using Laplace inversion gives the pointwise bounds on the temporal Green's function.

For the nonlocal operator, however, matching its spatial modes only gives an approximate resolvent kernel with an error distributed over the real line. Therefore, we implement an alternative approach. We show that the error from the nonlocal mismatch is exponentially localized and uniformly bounded as $\lambda\to 0$. Thus, for sufficiently small $|\beta|$, we can correct the parametrix by Neumann series to obtain the resolvent kernel. Since the error is uniformly exponentially localized, the resolvent kernel has the spatial bound as the parametrix. The resolvent identity then gives Lipschitz control in $\sqrt{\lambda}$ near the origin, and Laplace inversion yields $t^{-3/2}$ decay. Using these semigroup estimates in Duhamel's formula, we close the nonlinear estimates and prove nonlinear stability. Our analysis allows interaction kernels whose derivative contains Dirac's delta.

The rest of the paper is organised as follows. Section \ref{sec:setup} states the stability theorem and derives the perturbation equation. Section 3 constructs the spatial eigenmodes. The parametrix using eigenmodes is given in Section 4. We then use the parametrix to estimate the resolvent kernel (see Section 5). Section 6 uses the resolvent estimate to obtain decay of the semigroup. Finally, Section 7 uses the semigroup to prove nonlinear stability.

\section{Setting and main result}
\label{sec:setup}

\subsection{Kernel assumptions, travelling profiles, and stability}
\label{subsec:assumptions}
We first state the assumptions on the interaction kernel $\K$.
\begin{assumption}[Interaction kernel]
\label{ass:kernel}
Let the interaction kernel $\K\in L^1(\R)$ be odd. Its distributional derivative $\K'$ is a finite signed Borel measure with no singular continuous part. Assume that, for some $\sigma_0>1+\sqrt{2}$,
\begin{equation}
    \int_{\R} e^{\sigma_0|z|}|\K(z)|\,dz
    + \int_{\R} e^{\sigma_0|z|}\,d|\K'|(z)
    <\infty.
    \label{kernel-exp-moment}
\end{equation}
Here $|\K'|$ denotes the total variation measure of $\K'$.
\end{assumption}
For a Borel function $g$, we write
\begin{align*}
    (\K'*g)(x)=\int_{\R}g(x-z)\,d\K'(z)
\end{align*}
whenever the integral is absolutely convergent.

Next, we list some properties of the travelling wave solutions.
\begin{lemma}[Travelling-wave profiles]
\label{ass:profiles}
Suppose that the kernel $\K$ satisfies Assumption \ref{ass:kernel}. Then there exists $\beta_*>0$ such that, for every
$|\beta|\leq\beta_*$, equation \eqref{mother eq} admits a positive profile
$U_\beta\in C^2(\R)$ satisfying \eqref{eq:TW-profile} with $U_\beta(0)=1/2$ and $c=2$. Let $H=\mathbf 1_{(0,\infty)}$, the Heaviside step function. For some $a>0$, the profiles satisfy
\begin{align*}
    \sup_{|\beta|\leq\beta_*}
    \left(
        \norm{e^{a|\cdot|}(U_\beta-H)}_{L^\infty}
        +
        \norm{e^{a|\cdot|}U_\beta'}_{L^\infty}
    \right)
    <\infty.
\end{align*}
Moreover,
\begin{equation}
\begin{aligned}
    &\norm{e^{a|\cdot|}
        (U_\beta-U_{\tilde\beta})}_{L^\infty}
    +
    \norm{e^{a|\cdot|}
        (U_\beta'-U_{\tilde\beta}')}_{L^\infty}
    \to 0
    \qquad\text{as }\tilde\beta\to\beta.
\end{aligned}
\label{continuous dependency of TW profile with exponential decay}
\end{equation}
\end{lemma}
The proof is given in the appendix.\\
\\
Next, we state our main result. Fix $0<\gamma<\sqrt{2}-1$ define the weight
\begin{equation}
    W(x):=
    \begin{cases}
        e^x, & x\leq-1,\\
        e^{-\gamma x}, & x\geq1.
    \end{cases}
    \label{eq:exponential-weight}
\end{equation}
On $[-1,1]$, we let $0<W(x)<1$ and smooth. This weight is also used in Fisher--KPP \cite{faye2019asymptotic}.

\begin{theorem}[Nonlinear stability of the travelling profile]
\label{thm:main-stability}
Suppose that Assumption \ref{ass:kernel} holds and fix $c=2$. There exist $\beta_1\in(0,\beta_*]$, $\varepsilon>0$, and $C>0$ such that the following holds for every $|\beta|\leq\beta_1$. If the initial value $u_0$ is locally absolutely continuous and satisfies
\begin{align*}
    E_0:=\int_{\R}\frac{1+|x|}{W(x)}
    \left(|u_0(x)-U_\beta(x)|+|u_0'(x)-U_\beta'(x)|\right)\,dx
    \le\varepsilon,
\end{align*}
then equation \eqref{mother eq} admits a
global classical solution $u$ for $t>0$, and
\begin{equation}
\label{eq:physical-perturbation-decay}
\begin{aligned}
    &\left\|
        \frac{u(t,\cdot)-U_\beta}{(1+|\cdot|)W}
    \right\|_{L^\infty}
    +\sqrt{\frac{t}{1+t}}\,
    \left\|
        \frac{\partial_x u(t,\cdot)-U_\beta'}{(1+|\cdot|)W}
    \right\|_{L^\infty}
    \le \frac{C E_0}{(1+t)^{3/2}}.
\end{aligned}
\end{equation}
In particular,
\begin{align}
\label{eq: unweighted decay}
    \|u(t,\cdot)-U_\beta\|_{L^\infty}
    \le \frac{C E_0}{(1+t)^{3/2}},\qquad t>0.
\end{align}
\end{theorem}

The proof will be given in Section \ref{sec:nonlinear-stability}.
\subsection{Examples of kernels and related models}
\label{subsec:kernel-examples}

Here, we give a list of kernels satisfies our Assumption \ref{ass:kernel}. In the following examples, $\mathbf K$ is an even potential and
$\K=\mathbf K'$ is the corresponding odd interaction kernel.\\
\\
\textbf{Fast decaying kernels.}
$\mathbf K\in C_c^2(\R)$ even or $\mathbf K$ is a centered Gaussian,then $\K$ satisfies \eqref{kernel-exp-moment} for every $\sigma_0>0$.

\textbf{Triangular potential}\\
For $C>0$, let $\mathbf K(z)=\max\{C-|z|,0\}/{C^2}$. This is the finite-range adhesion kernel
used in \cite{Armstrong2006Continuum,sherratt2009boundedness}.

\textbf{Exponential potential and Keller Segel models.}
\\
For $0<C<\frac{1}{\sqrt{2}+1}$, let $\mathbf K(z)=\frac{1}{2C}e^{-|z|/C}$. These kernels are used in models of biological aggregation \cite{Topaz_Bertozzi_Lewis_2006}.

The same potential arises in the parabolic--elliptic Keller Segel models
\begin{align*}
\begin{aligned}
    u_t &= u_{xx}-cu_x+\beta\,\partial_x(uv_x)+u(1-u),\\
    0   &= C^2v_{xx}-v+u.
\end{aligned}
\end{align*}
One can express the velocity fields using $v=\mathbf K*u$. Hence $v_x=\K*u$, and the first equation
reduces to \eqref{mother eq}. See \cite{nadin2008traveling} for their application.

\subsection{The proof strategy}
\label{subsec:proof-strategy}
In this subsection, we first derive the equation for our stability analysis and then present the strategy of the proof.\\
\\
Define $p(t)$ by $u(t,x)=U_\beta(x)+W(x)p(t,x).$ Substitute it into \eqref{mother eq} with $c=2$ and using \eqref{eq:TW-profile}
\begin{equation}
\begin{aligned}
    p_t
    =&
    p_{xx}
    +2\left(\frac{W'}{W}-1\right)p_x
    +\left(
        \frac{W''}{W}
        -2\frac{W'}{W}
        +1-2U_\beta
    \right)p\\
    &+
    \frac{\beta}{W}\,
    \partial_x\left[
        (\K*U_\beta)Wp
        +U_\beta\left(\K*(Wp)\right)
    \right]\\
    &+
    \frac{\beta}{W}\,
    \partial_x\left[
        Wp\left(\K*(Wp)\right)
    \right]
    -Wp^2.
\end{aligned}
\label{weighted equation}
\end{equation}
For the sake of notation, set
\begin{align*}
    \zeta_1(x)
    :=
    2\frac{W'(x)}{W(x)}-2,
    \qquad
    \zeta_0(x)
    :=
    \frac{W''(x)}{W(x)}
    -2\frac{W'(x)}{W(x)}
    +1-2U_0(x).
\end{align*}
At $\beta=0$, the linear part defines our local reference operator
\begin{equation*}
    \L_0p
    :=
    p_{xx}+\zeta_1(x)p_x+\zeta_0(x)p.
\end{equation*}
One of the nonlocal linear term in \eqref{weighted equation} doesn't vanish as $x\to+\infty$. So, we define our principal linear operator
\begin{equation*}
    \L_\beta p
    :=
    \L_0p
    +
    \beta\frac{U_\beta(x)}{W(x)}
    \left(\K'*(Wp)\right)(x).
\end{equation*}
Then, \eqref{weighted equation} becomes
\begin{equation}
\begin{aligned}
    p_t
    ={}&
    \L_\beta p
    -2(U_\beta-U_0)p
    +\beta(\K*U_\beta)p_x\\
    &+
    \beta\left[
        \K*U_\beta'
        +\frac{W'}{W}(\K*U_\beta)
    \right]p
    +
    \beta\frac{U_\beta'}{W}
    \left(\K*(Wp)\right)\\
    &+
    \frac{\beta}{W}
    \partial_x\left[
        Wp\left(\K*(Wp)\right)
    \right]
    -Wp^2.
\end{aligned}
\label{eq:principal-decomposition}
\end{equation}
Since $\K$ is odd and $U'_\beta$ decays exponentially fast, the rest of linear
terms are spatially localised. These terms are small in an algebriacally weighted space as $\beta\to 0$. So, we can view them as perturbative terms in a perturbation argument.\\
\\
Next, we present the strategy of the proof.
\paragraph{Step 1. Construct the spatial eigenmodes.}
For small $\lambda\notin(-\infty,0]$, Section 3 constructs four global
solutions of $\L_\beta p=\lambda p$, two normalised at each end
of the line. To build the kernel, we use $\phi^-_{\lambda,\beta}$, which
decays at $-\infty$, and $\phi^+_{\lambda,\beta}$, which decays at
$+\infty$. For $j=0,1$, these modes satisfy
\begin{align*}
\begin{aligned}
    |\partial_x^j\phi^-_{\lambda,\beta}(x)|
    &\le C e^{\Real\sqrt{\lambda}\,x}, &
    |\partial_x^j\phi^+_{\lambda,\beta}(x)|
    &\le C(1+|x|)e^{-\Real\sqrt{\lambda}\,x},
    &\qquad &x\le0,\\
    |\partial_x^j\phi^-_{\lambda,\beta}(x)|
    &\le C e^{\Real\mu_u\,x}, &
    |\partial_x^j\phi^+_{\lambda,\beta}(x)|
    &\le C e^{\Real\mu_s\,x},
    &\qquad &x\ge0.
\end{aligned}
\end{align*}
Here $\mu_s=\mu_s(\lambda,\beta)$ and $\mu_u=\mu_u(\lambda,\beta)$ are
the right-hand spatial exponents, with $\Real\mu_s<0<
\Real\mu_u$. The bounds are uniform as $\lambda\to0$ and for
small $|\beta|$. The constructions are given in
Propositions \ref{prop:left-eigenmodes} and \ref{prop:right-eigenmodes}.
The right-hand bound for $\phi^-_{\lambda,\beta}$ uses
Lemma \ref{lem:phi-minus-right-growth}.

\paragraph{Step 2. Define the parametrix.}
Then, we can define the parametrix by
\begin{align*}
    G^{\app}_{\lambda,\beta}(x,y)
    :=\frac{1}{\mathcal D_{\lambda,\beta}(y)}
    \begin{cases}
        \phi^-_{\lambda,\beta}(x)\phi^+_{\lambda,\beta}(y), & x\le y,\\
        \phi^+_{\lambda,\beta}(x)\phi^-_{\lambda,\beta}(y), & x>y,
    \end{cases}
\end{align*}
where
\begin{align*}
    \mathcal D_{\lambda,\beta}(y)
    :=\phi^+_{\lambda,\beta}(y)\,\partial_y\phi^-_{\lambda,\beta}(y)
     -\phi^-_{\lambda,\beta}(y)\,\partial_y\phi^+_{\lambda,\beta}(y).
\end{align*}
This approximate Green's function has a bound uniform in both $\lambda$ and $\beta$ small.
\begin{align*}
    |\partial_x^j G^{\app}_{\lambda,\beta}(x,y)|
    \le C(1+\min\{|x|,|y|\})e^{-\Real\sqrt{\lambda}|x-y|},
    \qquad j=0,1.
\end{align*}
See \ref{lem:Gapp-six-region} for details. Pointwise estimates for the $x$-derivative of a resolvent kernel or its parametrix are understood for $x\ne y$.

\paragraph{Step 3. Estimate the matching error.}
Apply $(\lambda-\L_\beta)_x$ to the parametrix,
\begin{align*}
    (\lambda-\L_\beta)G^{\app}_{\lambda,\beta}(x,y)
    =\delta_y+\beta E_{\lambda,\beta}(x,y).
\end{align*}
Since we used nonlocal eigenmodes to construct the parametrix, the error term $E_{\lambda,\beta}(x,y)$ contains an underlying cancellation structure. As shown in Lemma \ref{lem:error-kernel-estimate}, the error has a uniform bound
\begin{align*}
    |E_{\lambda,\beta}(x,y)|\le C_E e^{-\theta_0|x-y|},
\end{align*}
where $C_E$ and $\theta_0>0$ are independent of small $\lambda$ and $\beta$.

\begin{remark}[Choice of the approximate kernel] One may ask: why not use $G_{\lambda,0}$, the resolvent kernel of $\L_0$, as the
parametrix? However, this will not be a close enough approximation. A direct computation shows
\begin{align*}
    \left|-\frac{U_\beta(x)}{W(x)}
    \int_{\R}
    W(x-s)G_{\lambda,0}(x-s,y)\,d\K'(s)\right|
    \le C(1+\min\{|x|,|y|\})
    e^{-\Real\sqrt{\lambda}|x-y|}.
\end{align*}
The decay in this bound fails as $\lambda\to0$. The
correction in Step 4 needs a rate that stays uniformly positive.
\end{remark}

\paragraph{Step 4. Correct the parametrix.}
Let $\G^{\app}_{\lambda,\beta}$ and $\E_{\lambda,\beta}$
denote the integral operators with integral kernels $G^{\app}_{\lambda,\beta}$
and $E_{\lambda,\beta}$. The uniform bound on the error shows that
$I+\beta\E_{\lambda,\beta}$ is invertible using Neumann series. This gives our candidate for the resolvent $\G^{\app}_{\lambda,\beta}(I+\beta\E_{\lambda,\beta})^{-1}$.
Proposition \ref{thm:low-frequency-resolvent} will show this operator is indeed the resolvent when realized on polynomially weighted $L^1$ space. The resolvent kernel also satisfies the same pointwise bound
\begin{align*}
    |\partial_x^j G_{\lambda,\beta}(x,y)|
    \le C(1+\min\{|x|,|y|\})e^{-\Real\sqrt{\lambda}|x-y|},
    \qquad j=0,1.
\end{align*}
\paragraph{Step 5. Compare nearby frequencies and obtain time decay.}
With the sharp uniform bound obtain above, one can show the kernel $G_{\lambda,\beta}(x,y)$ is Lipschitz in
$\sqrt{\lambda}$ as $\lambda\to 0$ using a resolvent identity. Together
with the estimates away from zero, they give $t^{-3/2}$ decay of semigroup using inverse laplace tranformation (see Proposition \ref{lem:Green-operator-stability}). Section \ref{sec:nonlinear-stability} then uses these estimates in Duhamel's formula to prove nonlinear stability.

\section{Existence of the eigenmodes}
The goal of this section is to construct global solutions to the eigenvalue problem $\L_\beta p=\lambda p$. We will first derive the dispersal relation to the nonlocal problem. Next, we list some properties of the
spatial modes of the local reference problem $\L_0p=\lambda p$. We use these modes to construct nonlocal eigenmodes that has behaviour agrees with the dispersal relation.
\subsection{The dispersal relation}
In this subsection, we derive the dispersal relation on each end as $x\to \pm \infty$. For the eigenmodes, we are mainly interested in its behaviour near $\lambda=0$. Thus, we define the low frequency region
\begin{align*}
    \Omega_{M_{\txts}}
    :=
    \left\{
        \lambda\in\mathbb C\setminus(-\infty,0]:
        |\lambda|<M_{\txts}
    \right\},
\end{align*}
where $M_{\txts}>0$ is small. We also emphasise that $\lambda=0$ is not an element in $\Omega_{M_{\txts}}$.

Now, we find the dispersal relation at the left end. Since $W(x)=e^x$ and $U_\beta(x),U_0(x)\to 0$ as $x\to -\infty$. The limiting equation is $p_{xx}=\lambda p$, so the spatial exponents
are $\pm\sqrt{\lambda}$. This suggests that we find eigenmodes that behave similarly to $e^{\pm \sqrt{\lambda}x}$ as $x\to -\infty$.\\
\\
At the right end, the convolution remains. To find the solution to the right freezing operator in the form $p(x)=e^{\mu x}$, we first define
\begin{align*}
    \mathcal M(\nu)
    :=
    \int_{\R}e^{\nu z}\,d\K'(z),
    \qquad |\Real\nu|<\sigma_0.
\end{align*}
Here, the moment condition \eqref{kernel-exp-moment} makes $\mathcal M$ analytic in $|\Real\nu|<\sigma_0$. Since $\K'$ is an even measure, $\mathcal M(\nu)$ is also even.\\
\\
For fixed $z$, the ratio $W(x-z)/W(x)$ tends to $e^{\gamma z}$ as
$x\to+\infty$ and is bounded by $Ce^{\gamma z}$ for $x\ge1$.
Thus, for $|\Real(\mu-\gamma)|<\sigma_0$, dominated convergence
gives the multiplier $\mathcal M(\gamma-\mu)=\mathcal M(\mu-\gamma)$.
Since $\zeta_1(x)\to-2(\gamma+1)$ and $\zeta_0(x)\to\gamma^2+2\gamma-1$,
the dispersion relation at the right end is
\begin{equation}
\label{eq:dispersal}
    d_+(\mu,\lambda,\beta)
    :=
    \mu^2-2(\gamma+1)\mu
    +\gamma^2+2\gamma-1
    +\beta\mathcal M(\mu-\gamma)-\lambda
    =0.
\end{equation}
At $\beta=0$, the roots to the polynomial \eqref{eq:dispersal} are simple near $\lambda=0$
\begin{align*}
    \mu_s(\lambda,0)=\gamma+1-\sqrt{2+\lambda},\qquad
    \mu_u(\lambda,0)=\gamma+1+\sqrt{2+\lambda}.
\end{align*}
Notice that $\mu_s(\lambda,0)-\gamma$
and $\mu_u(\lambda,0)-\gamma$ are close to $1-\sqrt{2}$ and $1+\sqrt{2}$,
respectively. Thus, for sufficiently small $M_{\txts}$, both shifted exponents $\mu_s(\lambda,0)-\gamma$ and $\mu_u(\lambda,0)-\gamma$ lie in the strip of analyticity of $\mathcal M$.

The implicit function theorem now gives roots $\mu_s(\lambda,\beta)$ and
$\mu_u(\lambda,\beta)$ to the dispersal relation \eqref{eq:dispersal} for all small $|\beta|$. Write
\begin{align*}
    \delta_s(\lambda,\beta)=\mu_s(\lambda,\beta)-\mu_s(\lambda,0),\qquad
    \delta_u(\lambda,\beta)=\mu_u(\lambda,\beta)-\mu_u(\lambda,0).
\end{align*}
Since $0<\gamma<\sqrt{2}-1$, the real parts of the two roots have opposite
signs at $(\lambda,\beta)=(0,0)$. After shrinking $M_{\txts}$ and
$\beta_1$ if necessary, we also have the same property
\begin{align*}
    |\delta_s(\lambda,\beta)|+|\delta_u(\lambda,\beta)|\le C|\beta|,
    \qquad
    \Real\mu_s(\lambda,\beta)<0<\Real\mu_u(\lambda,\beta)
\end{align*}
uniformly for $\lambda\in\Omega_{M_{\txts}}$ and $|\beta|\le\beta_1$. Here, for fixed $\lambda$ all of $\delta_s(\lambda,\beta),\delta_u(\lambda,\beta),\mu_s(\lambda,\beta)$ and $\mu_u(\lambda,\beta)$ are continuous with respect to $\beta$ as a consequence of the implicit function theorem argument.

The roots $\sqrt{\lambda},-\sqrt{\lambda},\mu_s(\lambda,\beta)$ and $\mu_u(\lambda,\beta)$ suggest the asymptotic behaviours of eigenmodes on each ends
    \begin{align*}
        \phi^-_{\lambda,\beta}(x)
    \sim e^{\sqrt{\lambda}\,x},
    \space
    \psi^-_{\lambda,\beta}(x)
    \sim e^{-\sqrt{\lambda}\,x},
    \space x\to-\infty,\\
    \phi^+_{\lambda,\beta}(x)
    \sim e^{\mu_s(\lambda,\beta)x},
    \space
    \psi^+_{\lambda,\beta}(x)
    \sim e^{\mu_u(\lambda,\beta)x},
    \space
    x\to+\infty.
    \end{align*}
At each end, the $\phi^\pm_{\lambda,\beta}(x)$ denotes the decaying/stable modes, $\psi^\pm_{\lambda,\beta}(x)$ denotes the growing/unstable modes. For the rest of this section, we construct these eigenmodes.

\subsection{Properties of the local reference modes}
Before showing the eigenmodes exists, we first list some properties Of the eigenmodes of $\L_0 p=\lambda p$. This will be our reference whe applying perturbation arguments for nonzero $\beta$.
    \begin{lemma}[Local reference modes]
    \label{lem:local-reference-modes-summary}
    Fix $0<\alpha<a$. After possibly shrinking $M_{\txts}>0$, for each
    $|\lambda|\le M_{\txts}$, off $(-\infty,0]$, the ODE eigenvalue problem $\L_0 p=\lambda p$ admits global solutions
    \begin{align*}
    \phi^-_{\lambda,0}(x),\ \psi^-_{\lambda,0}(x),
    \qquad
    \phi^+_{\lambda,0}(x),\ \psi^+_{\lambda,0}(x),
    \end{align*}
    normalised according to their asymptotic behaviour at the corresponding far
    fields.
    \begin{enumerate}[label=\textup{(\roman*)},wide=0pt]
    \item For $x<0$,
    \begin{align*}
        \phi^-_{\lambda,0}(x)
    =
    e^{\sqrt{\lambda}x}
    \left(1+O(e^{\alpha x})\right),&
    \quad
    \psi^-_{\lambda,0}(x)
    =
    e^{-\sqrt{\lambda}x}
    \left(1+O(e^{\alpha x})\right)\\
    \partial_x\phi^-_{\lambda,0}(x)
    =
    e^{\sqrt{\lambda}x}
    \left(\sqrt{\lambda}+O(e^{\alpha x})
    \right),&\quad\partial_x\psi^-_{\lambda,0}(x)
    =
    -e^{-\sqrt{\lambda}x}
    \left(\sqrt{\lambda}+O(e^{\alpha x})
    \right).
    \end{align*}
    \item For $x>0$,
    \begin{align*}
    \phi^+_{\lambda,0}(x)
    =
    e^{\mu_s(\lambda,0)x}
    \left(1+O(e^{-\alpha x})\right),
    &\quad
    \psi^+_{\lambda,0}(x)
    =
    e^{\mu_u(\lambda,0)x}
    \left(1+O(e^{-\alpha x})\right).\\
    \partial_x\phi^+_{\lambda,0}(x)
    =
    e^{\mu_s(\lambda,0)x}
    \left(
    \mu_s(\lambda,0)+O(e^{-\alpha x})
    \right),&\quad\partial_x\psi^+_{\lambda,0}(x)
    =
    e^{\mu_u(\lambda,0)x}
    \left(
    \mu_u(\lambda,0)+O(e^{-\alpha x})
    \right).
    \end{align*}
    \item At the opposite ends, the modes satisfy
    \begin{align*}
    \begin{aligned}
    |\phi^-_{\lambda,0}(x)|
    +|\partial_x\phi^-_{\lambda,0}(x)|
    +|\psi^-_{\lambda,0}(x)|
    +|\partial_x\psi^-_{\lambda,0}(x)|
    \le
    C e^{\Real\mu_u(\lambda,0)x},
    \qquad x\ge0,\\
    |\phi^+_{\lambda,0}(x)|
    +|\partial_x\phi^+_{\lambda,0}(x)|
    +|\psi^+_{\lambda,0}(x)|
    +|\partial_x\psi^+_{\lambda,0}(x)|
    \le
    C(1+|x|)e^{-\Real\sqrt{\lambda}\,x},
    \qquad x\le0,
    \end{aligned}
    \end{align*}
    \end{enumerate}
    All the $O(\cdot)$ terms and estimates are uniform for all $|\lambda|\leq M_{\txts}$ and off the negative real axis.
    \end{lemma}
    \begin{proof}
    For the proof of (i) and (ii), we refer readers to \cite{faye2019asymptotic} (Lemma 2.2), with the direction of the wave being reversed.

    Next, we prove \textup{(iii)}. Since $\L_0p=\lambda p$ is a second-order ODE, each of $\phi^-_{\lambda,0}$ and $\psi^-_{\lambda,0}$ can be expressed as a linear combination of $\phi^+_{\lambda,0}$ and $\psi^+_{\lambda,0}$. By \textup{(ii)} and $\mu_u(\lambda,0)-\mu_s(\lambda,0)=2\sqrt{2+\lambda}$, the Wronskian of the right modes at a sufficiently large fixed point is bounded away from zero uniformly for small $\lambda$. By \textup{(i)}, the left modes and their derivatives are uniformly bounded there. Using Cramer's rule shows that the coefficients in the linear combination are uniformly bounded. Then, \textup{(ii)} yields the first estimate in \textup{(iii)}.

    Next, for $x\leq 0$, let $p$ be $\phi^+_{\lambda,0}$ or $\psi^+_{\lambda,0}$. Fix $R\geq 1$ sufficiently large that (i) gives
$|\phi^-_{\lambda,0}(x)|\ge \frac{1}{2} e^{\Real\sqrt\lambda\,x}$ for $x\le-R$. By (ii), $p$ and $p'$ are uniformly bounded on $[-R,0]$. Since $\zeta_1=0$ on $x\le-R$, the Wronskian generated by $\{\phi^-_{\lambda,0},p\}$ is $(\phi^-_{\lambda,0})^2(p/\phi^-_{\lambda,0})'$ and a uniformly bounded constant. Integrating $(p/\phi^-_{\lambda,0})'$ and using (i)
\begin{align*}
    \begin{aligned}
|p(x)|+|p'(x)|
&\le C e^{-\Real\sqrt\lambda\,x}
 + C e^{\Real\sqrt\lambda\,x}
      \int_x^{-R} e^{-2\Real\sqrt\lambda\,s}\,ds\\
&\le C(1+|x|)e^{-\Real\sqrt\lambda\,x},
\qquad x\le-R .
\end{aligned}
\end{align*}
Together with the bound on $[-R,0]$, this proves (iii).
    \end{proof}
    For the local reference modes, write
    \begin{align*}
        \mathcal D_{\lambda,0}(y)
        =\phi^+_{\lambda,0}(y)\partial_y\phi^-_{\lambda,0}(y)
        -\partial_y\phi^+_{\lambda,0}(y)\phi^-_{\lambda,0}(y).
    \end{align*}
    \begin{lemma}[Nonvanishing property of the Wronskian]
    \label{lem:local-wronskian-inverse}
    After possibly shrinking $M_{\txts}>0$, there exists a constant
    $C>0$ such that
    \begin{align*}
        \left|\frac{1}{\mathcal D_{\lambda,0}(y)}\right|\le C,
        \qquad y\in\R,
    \end{align*}
    uniformly for $\lambda=0$ and for $0<|\lambda|\le M_{\txts}$
    with $\lambda\notin(-\infty,0]$.
    \end{lemma}
    \begin{proof}
        See Lemma 2.1 of \cite{faye2019asymptotic}.
    \end{proof}
    \subsection{Existence of the left eigenmodes}
    Fix $0<\alpha<a$ and choose the rough growth exponent $\bar{\mu}$
    \begin{align*}
    \gamma+1+\sqrt{2}<\bar\mu<\gamma+\sigma_0.
    \end{align*}
    Recall
    \begin{align*}
    \Omega_{M_{\txts}}:=
    \{\lambda\in\mathbb C:0<|\lambda|<M_{\txts},
    \ \lambda\notin(-\infty,0]\},
    \end{align*}
    with the branch of $\sqrt\lambda$ fixed above. After shrinking $M_{\txts}>0$,
    we may choose $\omega$ such that
    \begin{equation*}
    2\sqrt{M_{\txts}}<\alpha,\qquad \sqrt{M_{\txts}}<1,\qquad
    \sup_{\lambda\in\Omega_{M_{\txts}}}\Real\mu_u(\lambda,0)
    <\omega<\bar\mu.
    \end{equation*}Fix $R\ge1$ sufficiently large that both $\phi^-_{\lambda,0},\psi^-_{\lambda,0}$ are nonzero
    on $(-\infty,-R]$, uniformly in $\lambda\in\Omega_{M_{\txts}}$ (using Lemma \ref{lem:local-reference-modes-summary}). All constants that we will use are
    uniform in $\lambda\in\Omega_{M_{\txts}}$ and in sufficiently small $|\beta|$. They may depend on the fixed choices of $\alpha$, $\bar\mu$, and $R$.
    \label{subsec:left-eigenmodes}

    We construct the two global solutions normalised at $x=-\infty$,
    $\phi^-_{\lambda,\beta}$ and $\psi^-_{\lambda,\beta}$. Since the convolution
    couples the two half-lines, we solve simultaneously for a relative correction
    on the left and an additive correction on the right. For $j=0,1$, let $\sup$ denote the essential supremum and define the norms
    \begin{align*}
    \|r\|_{X^-_{\alpha,j}}:=
    \sup_{x\le-R}e^{-\alpha x}
    \sum_{\ell=0}^j|\partial_x^\ell r(x)|,\quad
    \|h\|_{Y^+_{\bar\mu,j}}:=
    \sup_{x\ge-R}e^{-\bar\mu x}
    \sum_{\ell=0}^j|\partial_x^\ell h(x)|.
    \end{align*}
    For $j=1$, define the following spaces of continuously differentiable functions
    \begin{align*}
    X^-_{\alpha,1}:=
    \left\{
    r\in C^1((-\infty,-R];\mathbb C):
    \|r\|_{X^-_{\alpha,1}}<\infty
    \right\},\quad Y^+_{\bar\mu,1}:=
    \left\{
    h\in C^1([-R,\infty);\mathbb C):
    \|h\|_{Y^+_{\bar\mu,1}}<\infty
    \right\}.
    \end{align*}
    For $j=0$, define the following weighted $L^\infty$ spaces. Elements of the spaces with $j=0$ are identified up to
Lebesgue-almost-everywhere equality.\begin{align*}
    X^-_{\alpha,0}:=
    \left\{
    r\in L^\infty_{loc}((-\infty,-R];\mathbb C):
    \|r\|_{X^-_{\alpha,0}}<\infty
    \right\},\quad Y^+_{\bar\mu,0}:=
    \left\{
    h\in L^\infty_{loc}([-R,\infty);\mathbb C):
    \|h\|_{Y^+_{\bar\mu,0}}<\infty
    \right\}.
    \end{align*}
    These are Banach spaces. We equip
    $X^-_{\alpha,1}\times Y^+_{\bar\mu,1}$ with the norm
    \begin{align*}
    \|(r,h)\|_{X^-_{\alpha,1}\times Y^+_{\bar\mu,1}}
    :=
    \|r\|_{X^-_{\alpha,1}}+\|h\|_{Y^+_{\bar\mu,1}}.
    \end{align*}
    For the rest of the subsection, we will begin by showing the existence of the stable left eigenmode $\phi^-_{\lambda,\beta}$, and then indicate the modifications needed for the unstable mode $\psi^-_{\lambda,\beta}$ at the end.
    \subsubsection{The coupled integral equations for $\phi^-_{\lambda,\beta}$}

    We first derive the equations for $\phi^-_{\lambda,\beta}$. Write
    \begin{equation}
    \label{eq:left-piecewise-ansatz}
    p(x)=
    \begin{cases}
    \phi^-_{\lambda,0}(x)(1+r(x)),&x<-R,\\
    \phi^-_{\lambda,0}(x)+h(x),&x\ge-R.
    \end{cases}
    \end{equation}
    For a general pair of $(r,h)\in X^-_{\alpha,1}\times Y^+_{\bar\mu,1}$, the two corrections at $-R$ may not be equal, so we will need to impose a compatibility condition.
    The coupled equations will impose agreement of both the values and the
    first derivatives. Changing the value assigned to $p$ at $-R$ can affect
    $(\K'*(Wp))(x)$ only when $x+R$ is an Dirac's delta of $\K'$.
    There are at most countably many such $x$, so this choice does not
    affect the subsequent Lebesgue integrals in the coupled equations.

    Since $\L_0\phi^-_{\lambda,0}=\lambda\phi^-_{\lambda,0}$, the
    eigenvalue equation is equivalent to
    \begin{equation*}
    (\L_0-\lambda)p
    =-\beta\frac{U_\beta}{W}
    \left(\K'*(Wp)\right).
    \end{equation*}
    Substituting the left-hand expression for $p$ in \eqref{eq:left-piecewise-ansatz} gives
    \begin{equation*}
    r''(x)+
    \left(
    2\frac{\partial_x\phi^-_{\lambda,0}(x)}{\phi^-_{\lambda,0}(x)}
    +\zeta_1(x)
    \right)r'(x)
    =-\beta U_\beta(x)
    \frac{(\K'*(Wp))(x)}
    {W(x)\phi^-_{\lambda,0}(x)}.
    \end{equation*}
    Define
    \begin{equation*}
    E_{\phi,-}(x,\eta,\lambda)
    :=
    \exp\left(
    -\int_\eta^x
    \left[
    2\frac{\partial_s\phi^-_{\lambda,0}(s)}{\phi^-_{\lambda,0}(s)}
    +\zeta_1(s)
    \right]\,ds
    \right),
    \qquad \eta\le x\le-R.
    \end{equation*}
    Since $|r(x)|+|r'(x)|=O(e^{\alpha x})$ as $x\to-\infty$,
    the integrating-factor method yields
    \begin{align*}
    r'(x)
    =-\beta\int_{-\infty}^x
    E_{\phi,-}(x,\eta,\lambda)U_\beta(\eta)
    \frac{(\K'*(Wp))(\eta)}
    {W(\eta)\phi^-_{\lambda,0}(\eta)}\,d\eta,
    \end{align*}
    and hence
    \begin{equation*}
    r(x)
    =-\beta\int_{-\infty}^x\int_{-\infty}^{\xi}
    E_{\phi,-}(\xi,\eta,\lambda)U_\beta(\eta)
    \frac{(\K'*(Wp))(\eta)}
    {W(\eta)\phi^-_{\lambda,0}(\eta)}\,d\eta\,d\xi.
    \end{equation*}
    On $x\ge-R$, the equation for $h$ is
    \begin{align*}
    (\L_0-\lambda)h
    =-\beta\frac{U_\beta}{W}
    \left(\K'*(Wp)\right),
    \end{align*}
    with matching conditions
    \begin{equation}
    \label{eq:left-matching-data}
    \begin{aligned}
    h(-R)&=\phi^-_{\lambda,0}(-R)r(-R),\\
    h'(-R)&=\partial_x\phi^-_{\lambda,0}(-R)r(-R)
    +\phi^-_{\lambda,0}(-R)r'(-R).
    \end{aligned}
    \end{equation}
    For $-R\le\eta\le x$, define the right Duhamel kernel
    \begin{equation}
    \label{eq:left-G-kernel}
    G_+^0(x,\eta,\lambda)
    :=
    \frac{
    \phi^+_{\lambda,0}(\eta)\psi^+_{\lambda,0}(x)
    -\psi^+_{\lambda,0}(\eta)\phi^+_{\lambda,0}(x)}
    {
    \phi^+_{\lambda,0}(\eta)\partial_\eta\psi^+_{\lambda,0}(\eta)
    -\partial_\eta\phi^+_{\lambda,0}(\eta)\psi^+_{\lambda,0}(\eta)
    }.
    \end{equation}
    The denominator is the Wronskian of the two right reference modes.
    It is nonzero uniformly for all $\lambda\in \Omega_{M_{\txts}}$, because these modes have distinct far-field exponents $\mu_s$ and $\mu_u$ as $\lambda\to 0$.
    In particular,
    \begin{align*}
    G_+^0(\eta,\eta,\lambda)=0,
    \qquad
    \partial_xG_+^0(\eta,\eta,\lambda)=1.
    \end{align*}
    Let $H_{\phi,-}(r)$ be the unique homogeneous local solution on
    $[-R,\infty)$ with matching data from the left. It satisfies:
    \begin{equation*}
    \begin{aligned}
    (\L_0-\lambda)H_{\phi,-}(r)&=0,\\
    H_{\phi,-}(r)(-R)&=\phi^-_{\lambda,0}(-R)r(-R),\\
    \partial_xH_{\phi,-}(r)(-R)
    &=\partial_x\phi^-_{\lambda,0}(-R)r(-R)
    +\phi^-_{\lambda,0}(-R)r'(-R).
    \end{aligned}
    \end{equation*}
    The dependence of $H_{\phi,-}$ on the fixed parameter $\lambda$ is
    suppressed. Duhamel's formula gives
    \begin{align*}
    h(x)=H_{\phi,-}(r)(x)
    -\beta\int_{-R}^xG_+^0(x,\eta,\lambda)U_\beta(\eta)
    \frac{(\K'*(Wp))(\eta)}{W(\eta)}\,d\eta.
    \end{align*}
    Thus the desired coupled system, with the first equation on $x\le-R$
    and the second on $x\ge-R$, is
    \begin{equation}
    \label{eq:left-coupled-system}
    \begin{cases}
    \displaystyle
    r(x)=-\beta\int_{-\infty}^x\int_{-\infty}^{\xi}
    E_{\phi,-}(\xi,\eta,\lambda)U_\beta(\eta)
    \frac{(\K'*(Wp))(\eta)}
    {W(\eta)\phi^-_{\lambda,0}(\eta)}\,d\eta\,d\xi,\\[3ex]
    \displaystyle
    h(x)=H_{\phi,-}(r)(x)
    -\beta\int_{-R}^xG_+^0(x,\eta,\lambda)U_\beta(\eta)
    \frac{(\K'*(Wp))(\eta)}{W(\eta)}\,d\eta.
    \end{cases}
    \end{equation}
    Now, we can use \eqref{eq:left-coupled-system} to construct the solution.
    \subsubsection{Operator estimates}
    Here, we estimate the integral operators in \eqref{eq:left-coupled-system}. We begin with the estimates of the forcing term. The spaces with $j=0$ are used for the forcing terms, so their estimates
    require only measurability. We also show the operators are continuous with respect to $\beta$ as continuity is required for implicit function theorem argument.
    \begin{lemma}[Weighted convolution estimates]
    \label{lem:left-convolution}
    For $(r,h)\in X^-_{\alpha,1}\times Y^+_{\bar\mu,1}$, let $p$ be defined by
    \eqref{eq:left-piecewise-ansatz}. Then
    \begin{equation}
    \label{eq:left-forcing-bound}
    \begin{aligned}
    \left\|
    U_\beta
    \frac{\K'*(Wp)}
    {W\phi^-_{\lambda,0}}
    \right\|_{X^-_{\alpha,0}}+
    \left\|
    \frac{U_\beta}{W}\left(\K'*(Wp)\right)
    \right\|_{Y^+_{\bar\mu,0}}
    \le C\left(1+\|(r,h)\|_{X^-_{\alpha,1}\times Y^+_{\bar\mu,1}}\right).
    \end{aligned}
    \end{equation}
    For two pairs $(r_1,h_1),(r_2,h_2)
    \in X^-_{\alpha,1}\times Y^+_{\bar\mu,1}$,
    let $p_1,p_2$ be the corresponding functions defined by
    \eqref{eq:left-piecewise-ansatz}. Then
    \begin{equation}
    \label{eq:left-forcing-difference}
    \begin{aligned}
    \left\|
    U_\beta
    \frac{\K'*(W(p_1-p_2))}
    {W\phi^-_{\lambda,0}}
    \right\|_{X^-_{\alpha,0}}+
    \left\|
    \frac{U_\beta}{W}
    \left(\K'*(W(p_1-p_2))\right)
    \right\|_{Y^+_{\bar\mu,0}}
    \le C\|(r_1-r_2,h_1-h_2)\|_{X^-_{\alpha,1}\times Y^+_{\bar\mu,1}}.
    \end{aligned}
    \end{equation}
    All estimates above are uniform for $\lambda\in\Omega_{M_{\txts}}$ and
    $|\beta|\le\beta_1$.
    For each fixed $\lambda\in\Omega_{M_{\txts}}$, the pure linear part
    \begin{align*}
    (r,h)\longmapsto
    \left(
    U_\beta
    \frac{\K'*
    \left(W(p-\phi^-_{\lambda,0})\right)}
    {W\phi^-_{\lambda,0}},
    \;
    \frac{U_\beta}{W}
    \left(\K'*
    \left(W(p-\phi^-_{\lambda,0})\right)\right)
    \right)
    \end{align*}
    depends continuously on $\beta\in[-\beta_1,\beta_1]$ in the operator norm $\L(
    X^-_{\alpha,1}\times Y^+_{\bar\mu,1},
    X^-_{\alpha,0}\times Y^+_{\bar\mu,0})$, and the pure constant part
    \begin{align*}
    \left(
    U_\beta
    \frac{\K'*(W\phi^-_{\lambda,0})}
    {W\phi^-_{\lambda,0}},
    \;
    \frac{U_\beta}{W}
    \left(\K'*(W\phi^-_{\lambda,0})\right)
    \right)
    \end{align*}
    depends continuously on $\beta\in [-\beta_1,\beta_1]$ in the function norm
    $X^-_{\alpha,0}\times Y^+_{\bar\mu,0}$.
    \end{lemma}

    \begin{proof}
    We first show the estimate \eqref{eq:left-forcing-difference}. By the definition of $p$, Lemma \ref{lem:local-reference-modes-summary} and the space definition:
    \begin{align*}
    |W(y)p(y)|
    \le &C(1+\|(r,h)\|_{X^-_{\alpha,1}\times Y^+_{\bar\mu,1}})
    \begin{cases}
    e^{(1+\Real\sqrt\lambda)y},&y\le-R\\
    e^{(\bar\mu-\gamma)y},&y\ge-R
    \end{cases}
    \end{align*}
    Since $0<1+\Real\sqrt\lambda, \bar\mu-\gamma<\sigma_0$, the convolution is finite by Assumption \ref{ass:kernel} and
\begin{align*}
&|(\mathcal K'*(Wp))(x)|\\
\le &\int_{[x+R,\infty)} |W(x-z)p(x-z)|\,d|\mathcal K'|(z)+\int_{(-\infty,x+R)} |W(x-z)p(x-z)|\,d|\mathcal K'|(z)\\
\le &C\left(1+\|(r,h)\|_{X^-_{\alpha,1}\times Y^+_{\bar\mu,1}}\right)
\Bigg[
e^{(1+\Real\sqrt\lambda)x}
\int_\R e^{-(1+\Real\sqrt\lambda)z}\,d|\mathcal K'|(z)+e^{(\bar\mu-\gamma)x}\int_\R e^{-(\bar\mu-\gamma)z}\,d|\mathcal K'|(z)
\Bigg]\\
\le &C\left(1+\|(r,h)\|_{X^-_{\alpha,1}\times Y^+_{\bar\mu,1}}\right)
\Bigg[
e^{(1+\Real\sqrt\lambda)x}
\int_\R e^{-(1+\Real\sqrt M_{\txts})z}\,d|\mathcal K'|(z)+e^{(\bar\mu-\gamma)x}\int_\R e^{-(\bar\mu-\gamma)z}\,d|\mathcal K'|(z)
\Bigg]\\
\le &C\left(1+\|(r,h)\|_{X^-_{\alpha,1}\times Y^+_{\bar\mu,1}}\right)
\left[
e^{(1+\Real\sqrt\lambda)x}+e^{(\bar\mu-\gamma)x}\right].
\end{align*}
Since $1+\Real\sqrt\lambda<\bar\mu-\gamma$, it follows that
\begin{align}
    \label{eq: lem1 convolution estimated}
    |(\mathcal K'*(Wp))(x)|\leq C\left(1+\|(r,h)\|_{X^-_{\alpha,1}\times Y^+_{\bar\mu,1}}\right)\begin{cases}
    e^{(1+\Real\sqrt\lambda)x},&x\le-R\\
    e^{(\bar\mu-\gamma)x},&x\ge-R
    \end{cases}
\end{align}
    Next, Lemma \ref{ass:profiles} gives the following estimate uniform in $|\beta|\leq \beta_1$:
    \begin{align*}
    |U_\beta(x)|\le Ce^{ax}\le Ce^{\alpha x}
    \quad x\le-R,
    \qquad
    |U_\beta(x)|\le C
    \quad x\ge-R.
    \end{align*}
    Therefore, multiply \eqref{eq: lem1 convolution estimated} by\begin{align*}
        \left|\dfrac{U_\beta(x)}{W\phi^-_{\lambda,0}(x)}\right|\leq Ce^{(a-1-\Real \sqrt{\lambda})x},\,\, x\leq -R\qquad \left|\dfrac{U_\beta(x)}{W(x)}\right|\leq Ce^{\gamma x},\,\,x\geq -R
    \end{align*}
    on each halflines prove \eqref{eq:left-forcing-bound}. Applying the same calculation
    to $p_1-p_2$ proves \eqref{eq:left-forcing-difference}.\\
    \\
The output from $(r,h)$ is well-defined in $X^-_{\alpha,0}$ and $Y^+_{\bar\mu,0}$, since $\mathcal{K}'$ contains no singular continuous parts. All the above estimates are uniform for all $\lambda\in \Omega_{M_{\txts}}$, so we complete the proof for \eqref{eq:left-forcing-bound} and \eqref{eq:left-forcing-difference}.

    Finally, the continuity of $U_\beta$ in the weighted norm follows from
    \eqref{continuous dependency of TW profile with exponential decay}.
    The same estimates, with $U_\beta$ replaced by
    $U_{\tilde{\beta}}-U_{\beta}$, give continuity of the constant part
    in function norm and the linear part in operator norm.
    \end{proof}

    \begin{lemma}[Estimates for the left integral operator]
    \label{lem:left-E-estimate}
    For $\eta\le x\le-R$,
    \begin{equation}
    \label{eq:left-E-bound}
    |E_{\phi,-}(x,\eta,\lambda)|
    \le Ce^{-2\Real\sqrt\lambda(x-\eta)}.
    \end{equation}
    Moreover, for every $f\in X^-_{\alpha,0}$,
    \begin{equation}
    \label{eq:left-E-mapping}
    \left\|
    \int_{-\infty}^x\int_{-\infty}^{\xi}
    E_{\phi,-}(\xi,\eta,\lambda)f(\eta)\,d\eta\,d\xi
    \right\|_{X^-_{\alpha,1}}
    \le C\|f\|_{X^-_{\alpha,0}}.
    \end{equation}
    All the estimates are uniform for all $\lambda\in \Omega_{M_{\txts}}$.
    \end{lemma}

    \begin{proof}
    The local reference estimates imply
    \begin{align*}
    2\frac{\partial_x\phi^-_{\lambda,0}(x)}
    {\phi^-_{\lambda,0}(x)}+\zeta_1(x)
    =2\sqrt\lambda+O(e^{\alpha x}).
    \end{align*}
    Substitute it into $E_{\phi,-}(x,\eta,\lambda)$:\begin{align*}
        E_{\phi,-}(x,\eta,\lambda)=\exp\left\{\int^x_\eta -2\sqrt{\lambda}+O(e^{\alpha s})\,ds\right\}=e^{-2\sqrt{\lambda}(x-\eta)}e^{\int_\eta^xO(e^{\alpha s})\,ds}= C e^{-2\sqrt{\lambda}(x-\eta)}O(1),
    \end{align*}
    uniformly for all $\lambda\in \Omega_{M_{\txts}}$. This proves \eqref{eq:left-E-bound}.

    For the double integral in \eqref{eq:left-E-mapping}, differentiation
    with respect to $x$ gives a single integral
    \begin{align*}
    \left|\int_{-\infty}^{x}
    E_{\phi,-}(x,\eta,\lambda)f(\eta)\,d\eta\right| \leq C\|f\|_{X^-_{\alpha,0}}
    \int_{-\infty}^x
    e^{2\sqrt{M_{\txts}}(x-\eta)}e^{\alpha\eta}\,d\eta
    =
    \frac{C}{\alpha-2\sqrt{M_{\txts}}}
    \|f\|_{X^-_{\alpha,0}}e^{\alpha x}.
    \end{align*}
    Integrating once more gives the same estimate for the double integral with an additional $1/\alpha$ coefficient. Finally, the double integral has $C^1$ output, which completes the proof of \eqref{eq:left-E-mapping}.
    \end{proof}

    \begin{lemma}[Estimates for the right Duhamel and matching operators]
    \label{lem:left-G-estimate}
    For $-R\le\eta\le x$,
    \begin{equation*}
    |G_+^0(x,\eta,\lambda)|
    +|\partial_xG_+^0(x,\eta,\lambda)|
    \le Ce^{\omega(x-\eta)}.
    \end{equation*}
    Define
    \begin{align*}
    (\mathcal T_\lambda g)(x)
    :=\int_{-R}^xG_+^0(x,\eta,\lambda)g(\eta)\,d\eta,
    \qquad x\ge-R.
    \end{align*}
    Then, the following linear operators are bounded
    \begin{equation*}
    \begin{aligned}
    \|\mathcal T_\lambda g\|_{Y^+_{\bar\mu,1}}
    &\le C\|g\|_{Y^+_{\bar\mu,0}},\\
    \|H_{\phi,-}(r)\|_{Y^+_{\bar\mu,1}}
    &\le C\|r\|_{X^-_{\alpha,1}}.
    \end{aligned}
    \end{equation*}
    All the estimates are uniform for all $\lambda\in \Omega_{M_{\txts}}$.
    \end{lemma}

    \begin{proof}
    Lemma \ref{lem:local-reference-modes-summary},
    for $\eta\ge R$,
    \begin{align*}
    \left|
    \phi^+_{\lambda,0}(\eta)\partial_\eta\psi^+_{\lambda,0}(\eta)
    -\partial_\eta\phi^+_{\lambda,0}(\eta)\psi^+_{\lambda,0}(\eta)
    \right|
    \ge c_0e^{2(\gamma+1)\eta},
    \end{align*}
    with $c_0>0$ independent of $\lambda$. This follows directly from
    \begin{align*}
    \mu_u(\lambda,0)+\mu_s(\lambda,0)=2(\gamma+1),
    \qquad
    \mu_u(\lambda,0)-\mu_s(\lambda,0)=2\sqrt{2+\lambda},
    \end{align*}
    Substitute it into \eqref{eq:left-G-kernel} shows that, for
    $x\ge\eta\ge R$ and $j=0,1$,
    \begin{align*}
    |\partial_x^jG_+^0(x,\eta,\lambda)|
    \le C\left(
    e^{\Real\mu_u(\lambda,0)(x-\eta)}
    +e^{\Real\mu_s(\lambda,0)(x-\eta)}
    \right)
    \le Ce^{\omega(x-\eta)}.
    \end{align*}
    Abel's identity allows us to extend this estimate to $-R\le\eta\le x$.
    They also show that the Wronskian of $\phi^+_{\lambda,0}$ and $\psi^+_{\lambda,0}$ at $-R$ is uniformly bounded
    away from zero with respect to $\lambda$.

    For $g\in Y^+_{\bar\mu,0}$,
    \begin{align*}
    |\mathcal T_\lambda g(x)|
    \le C\|g\|_{Y^+_{\bar\mu,0}}
    \int_{-R}^xe^{\omega(x-\eta)}e^{\bar\mu\eta}\,d\eta
    \le
    \frac{C}{\bar\mu-\omega}
    \|g\|_{Y^+_{\bar\mu,0}}e^{\bar\mu x}
    \end{align*}
    Since $G_+^0(x,x,\lambda)=0$,
    \begin{align*}
    \partial_x\mathcal T_\lambda g(x)
    =
    \int_{-R}^x\partial_xG_+^0(x,\eta,\lambda)g(\eta)\,d\eta.
    \end{align*}
    The same estimate therefore holds for the first derivative. The output $\mathcal T_\lambda g(x)$ is continuously differentiable by the integral formula. Thus, $\mathcal T_\lambda$ is uniformly bounded and well-defined.\\
    \\
    Finally, express $H_{\phi,-}(r)$ as linear combination of
    $\phi^+_{\lambda,0}$ and $\psi^+_{\lambda,0}$. Using Cramer's rule:
    \begin{align}
    \begin{aligned}
    H_{\phi,-}(r)(x)
    ={}&
    \frac{
    H_{\phi,-}(r)(-R)\,\partial_x\psi^+_{\lambda,0}(-R)
    -
    \partial_xH_{\phi,-}(r)(-R)\,\psi^+_{\lambda,0}(-R)
    }{
    \phi^+_{\lambda,0}(-R)\,\partial_x\psi^+_{\lambda,0}(-R)
    -
    \partial_x\phi^+_{\lambda,0}(-R)\,\psi^+_{\lambda,0}(-R)
    }
    \,\phi^+_{\lambda,0}(x)
    \\
    &+
    \frac{
    \phi^+_{\lambda,0}(-R)\,\partial_xH_{\phi,-}(r)(-R)
    -
    \partial_x\phi^+_{\lambda,0}(-R)\,H_{\phi,-}(r)(-R)
    }{
    \phi^+_{\lambda,0}(-R)\,\partial_x\psi^+_{\lambda,0}(-R)
    -
    \partial_x\phi^+_{\lambda,0}(-R)\,\psi^+_{\lambda,0}(-R)
    }
    \,\psi^+_{\lambda,0}(x).
    \end{aligned}
    \label{eq: new lemma H phi -definition}
    \end{align}
    The matching conditions give
    \begin{align*}
    |H_{\phi,-}(r)(-R)|
    +
    |\partial_xH_{\phi,-}(r)(-R)|
    \le C\|r\|_{X^-_{\alpha,1}}.
    \end{align*}
    Since $\phi^+_{\lambda,0}(-R),\partial_x\phi^+_{\lambda,0}(-R),\psi^+_{\lambda,0}(-R),\partial_x\psi^+_{\lambda,0}(-R)$ are
    uniformly bounded at $-R$, and
    \begin{align*}
    \left|
    \phi^+_{\lambda,0}(-R)\,\partial_x\psi^+_{\lambda,0}(-R)
    -
    \partial_x\phi^+_{\lambda,0}(-R)\,\psi^+_{\lambda,0}(-R)
    \right|
    \ge c>0,
    \end{align*}
    both coefficients in \eqref{eq: new lemma H phi -definition} are controlled by
    $\|r\|_{X^-_{\alpha,1}}$. By Lemma \ref{lem:local-reference-modes-summary}, $\norm{\phi^+_{\lambda,0}}_{Y^+_{\bar\mu,1}}
    +
    \norm{\psi^+_{\lambda,0}}_{Y^+_{\bar\mu,1}}
    \le C$, so
    \begin{align*}
    \norm{H_{\phi,-}(r)}_{Y^+_{\bar\mu,1}}
    \le C\norm{r}_{X^-_{\alpha,1}}.
    \end{align*}
    Notice that $H_{\phi,-}$ linear in $r$, so it is a bounded linear operator from
    $X^-_{\alpha,1}$ into $Y^+_{\bar\mu,1}$.
    \end{proof}

    These lemmas and estimates show that the coupled system is well-defined on $X^-_{\alpha,1}\times Y^+_{\bar\mu,1}$.

    \subsubsection{Existence and uniform bounds}

    \begin{proposition}[Existence of the decaying left mode]
    \label{prop:left-eigenmodes}
    Under the Assumption \ref{ass:kernel}. Fix $0<\alpha<a$ and
    $\gamma+1+\sqrt2<\bar\mu<\gamma+\sigma_0$. After possibly shrinking $M_{\txts}>0$ and $\beta_1>0$, for every
    $\lambda\in\Omega_{M_{\txts}}$ and $|\beta|\le\beta_1$, there exists a global
    classical solution $\phi^-_{\lambda,\beta}$ of
    \begin{align*}
    \L_\beta p=\lambda p.
    \end{align*}
    In particular,
    \begin{equation}
    \label{eq:left-constructed-phi}
    \phi^-_{\lambda,\beta}(x)
    =
    \begin{cases}
    \phi^-_{\lambda,0}(x)(1+r_{\phi,-}(x,\lambda,\beta)),&x\le-R,\\
    \phi^-_{\lambda,0}(x)+h_{\phi,-}(x,\lambda,\beta),&x\ge-R,
    \end{cases}
    \end{equation}
    The solution is for $(r_{\phi,-},h_{\phi,-})\in X^-_{\alpha,1}\times Y^+_{\bar\mu,1}$.
    The correction pair satisfies
    \begin{equation*}
    \begin{aligned}
    &\|r_{\phi,-}\|_{X^-_{\alpha,1}}
    +\|h_{\phi,-}\|_{Y^+_{\bar\mu,1}}\le C|\beta|.
    \end{aligned}
    \end{equation*}
    Moreover,
    \begin{equation*}
    \begin{aligned}
    &|\phi^-_{\lambda,\beta}(x)|
    +|\partial_x\phi^-_{\lambda,\beta}(x)|\le Ce^{\bar\mu x},\qquad x\ge-R.
    \end{aligned}
    \end{equation*}
    For each fixed $\lambda$, the correction pair depends continuously on
    $\beta$ in $X^-_{\alpha,1}\times Y^+_{\bar\mu,1}$.
    Consequently, the mode depends continuously on $\beta$ in
    $C^1_{\mathrm{loc}}(\R)$.
    All estimates are uniform for $\lambda\in\Omega_{M_{\txts}}$ and
    $|\beta|\le\beta_1$.
    \end{proposition}

    \begin{proof}
    The proof has 2 steps:\begin{enumerate}
        \item[Step 1.] For each $\lambda\in \Omega_{M_{\txts}}$, apply the parameter-dependent version of the implicit function theorem to conclude the existence of the correction pair $(r_{\phi,-},h_{\phi,-})$. This also shows that the global solution $\phi^-_{\lambda,\beta}$ exists. This also proves continuous dependence on $\beta$.
        \item[Step 2.] We show that the selection of $\beta_1$ and the estimates can be made uniform in $\lambda\in \Omega_{M_{\txts}}$
    \end{enumerate}
    We first construct $\phi^-_{\lambda,\beta}$.
    For fixed $\lambda\in\Omega_{M_{\txts}}$, define
    \begin{align*}
    \mathcal F_{\phi,-}(r,h,\beta)
    :=
    \begin{pmatrix}
    \mathcal F_{\phi,-}^{(1)}(r,h,\beta)\\
    \mathcal F_{\phi,-}^{(2)}(r,h,\beta)
    \end{pmatrix},
    \end{align*}
    where, with $p$ given by \eqref{eq:left-piecewise-ansatz},
    \begin{equation*}
    \begin{aligned}
    &\mathcal F_{\phi,-}^{(1)}(r,h,\beta)(x)
    :=r(x)+\beta\int_{-\infty}^x\int_{-\infty}^{\xi}
    E_{\phi,-}(\xi,\eta,\lambda)U_\beta(\eta)
    \frac{(\K'*(Wp))(\eta)}
    {W(\eta)\phi^-_{\lambda,0}(\eta)}\,d\eta\,d\xi,\\[1ex]
    &\mathcal F_{\phi,-}^{(2)}(r,h,\beta)(x)
    :=h(x)-H_{\phi,-}(r)(x)+\beta\int_{-R}^x
    G_+^0(x,\eta,\lambda)U_\beta(\eta)
    \frac{(\K'*(Wp))(\eta)}{W(\eta)}\,d\eta.
    \end{aligned}
    \end{equation*}
    The dependence of $\mathcal F_{\phi,-}$ on $\lambda$ is suppressed since all of our estimates are uniform in $\Omega_{M_{\txts}}$.
    Solving $\mathcal F_{\phi,-}(r,h,\beta)=0$ is equivalent to
    \eqref{eq:left-coupled-system}. At $\beta=0$, $\mathcal F_{\phi,-}(r_0,h_0,0)=0\implies (r_0,h_0)=(0,0)$

    To apply the implicit function theorem with a continuous parameter, we need to check:\begin{enumerate}
        \item $\mathcal{F}_{\phi,-}:(X^-_{\alpha,1}\times Y^+_{\bar\mu,1})\times [-\beta_1,\beta_1]\to X^-_{\alpha,1}\times Y^+_{\bar\mu,1}$ is jointly continuous in the function norm.
        \item the Fr\'echet derivative with respect to $(r,h)$ exists, and $D_{(r,h)}\mathcal{F}_{\phi,-}$ is jointly continuous in the operator norm.
        \item $D_{(r,h)}\mathcal{F}_{\phi,-}(0,0,0)$ is bounded with a bounded inverse
    \end{enumerate}
    Lemmas \ref{lem:left-convolution}--\ref{lem:left-G-estimate} show that for each fixed $\lambda\in\Omega_{M_{\txts}},$
    $\mathcal F_{\phi,-}$ maps
    $(X^-_{\alpha,1}\times Y^+_{\bar\mu,1})\times [-\beta_1,\beta_1]$ into $(X^-_{\alpha,1}\times Y^+_{\bar\mu,1})$, and is a bounded affine map in $(r,h)$. Together with the continuity of the function norm and the operator norm stated in Lemma \ref{lem:left-convolution}, we can show that $\mathcal{F}_{\phi,-}$ is jointly continuous.

    Since $\mathcal{F}_{\phi,-}$ is a bounded affine map, it is continuously Fr\'echet differentiable
    in $(r,h)$, and its derivative in $(r,h)$ depends continuously on
    $\beta$ in the operator norm.

    At $\beta=0$,
    \begin{align*}
    \mathcal F_{\phi,-}(0,0,0)=0,
    \qquad
    D_{(r,h)}\mathcal F_{\phi,-}(0,0,0)
    =
    \begin{pmatrix}
    I&0\\
    -H_{\phi,-}(\cdot)&I
    \end{pmatrix}.
    \end{align*}
    The inverse is
    \begin{align*}
    \left[D_{(r,h)}\mathcal F_{\phi,-}(0,0,0)\right]^{-1}
    =
    \begin{pmatrix}
    I&0\\
    H_{\phi,-}(\cdot)&I
    \end{pmatrix},
    \end{align*}
    and is bounded uniformly in $\lambda$ by
    Lemma \ref{lem:left-G-estimate}.

    For each fixed $\lambda\in\Omega_{M_{\txts}}$, the implicit function theorem with a continuous parameter yields a unique correction pair $(r_{\phi,-},h_{\phi,-})$ near $(0,0)$ for sufficiently small $|\beta|$, depending continuously on $\beta$. This completes the existence part.

    Next, we want to show that the bound is uniform in $\lambda$ and uniformly controlled by $\beta$.
    By \eqref{eq:left-forcing-bound} and \eqref{eq:left-forcing-difference} in Lemma \ref{lem:left-convolution},
    \begin{align*}
    &\norm{
    D_{(r,h)}\mathcal F_{\phi,-}(0,0,\beta)
    -
    D_{(r,h)}\mathcal F_{\phi,-}(0,0,0)}_{\L(
    X^-_{\alpha,1}\times Y^+_{\bar\mu,1},
    X^-_{\alpha,1}\times Y^+_{\bar\mu,1})}
    \le C|\beta|,\\
    &\norm{\mathcal F_{\phi,-}(0,0,\beta)}_{X^-_{\alpha,1}\times Y^+_{\bar\mu,1}}\le C|\beta|,
    \end{align*}
    uniformly for all $\lambda\in \Omega_{M_{\txts}}$.
    Since $D_{(r,h)}\mathcal F_{\phi,-}(0,0,0)$ is invertible with an inverse bounded uniformly in $\lambda$, after possibly shrinking $\beta_1$ we obtain, for some $C_1,C_2>0$,\begin{align*}
    \left\|[
    D_{(r,h)}\mathcal F_{\phi,-}(0,0,\beta)]^{-1}
    \right\|_{\L(
    X^-_{\alpha,1}\times Y^+_{\bar\mu,1},
    X^-_{\alpha,1}\times Y^+_{\bar\mu,1})}\leq C_1\dfrac{1}{1-C_2|\beta|}\leq C,
    \end{align*}where all the constants in the above estimate are uniform for all $\lambda$ and $|\beta|\leq \beta_1$. Since $\mathcal F_{\phi,-}$ is affine in $(r,h)$,
    its solution can be expressed as
    \begin{align*}
    \begin{pmatrix}r_{\phi,-}\\h_{\phi,-}\end{pmatrix}
    =
    -\left[D_{(r,h)}\mathcal F_{\phi,-}(0,0,\beta)\right]^{-1}
    \mathcal F_{\phi,-}(0,0,\beta).
    \end{align*}
    The constant term $\mathcal F_{\phi,-}(0,0,\beta)$ is controlled by $|\beta|$, 
    \begin{align*}
    \norm{r_{\phi,-}}_{X^-_{\alpha,1}}
    +\norm{h_{\phi,-}}_{Y^+_{\bar\mu,1}}
    \le C|\beta|.
    \end{align*}
    Finally, we show that \eqref{eq:left-constructed-phi} defines a global classical solution.
The integral equations define $C^1$ functions on both half-lines with matching data at $-R$. Thus, \eqref{eq:left-piecewise-ansatz} is continuously differentiable on the whole real line.

The exponential moment assumption and the growth
bounds imply that
$\K'*(Wp)$ is continuous by dominated convergence. Then, the second derivative is defined and continuous by the definition of the integral equation
\begin{align*}
p''=(\lambda-\zeta_0)p-\zeta_1p'
-\beta\frac{U_\beta}{W}\left(\K'*(Wp)\right)
\end{align*}
Thus, $\phi^-_{\lambda,\beta}\in C^2(\R)$ is a global
classical solution.
\end{proof}
    \subsubsection{Construction of the growing left mode
    $\psi^-_{\lambda,\beta}$}

    The construction is the same for $\psi^-_{\lambda,\beta}$. For $(r,h)\in X^-_{\alpha,1}\times Y^+_{\bar\mu,1}$, set
    \begin{equation}
    \label{eq:left-psi-ansatz}
    p(x)=
    \begin{cases}
    \psi^-_{\lambda,0}(x)(1+r(x)),&x<-R,\\
    \psi^-_{\lambda,0}(x)+h(x),&x\ge-R.
    \end{cases}
    \end{equation}Define
    \begin{equation*}
    E_{\psi,-}(x,\eta,\lambda)
    :=
    \exp\left(
    -\int_\eta^x
    \left[
    2\frac{\partial_s\psi^-_{\lambda,0}(s)}
    {\psi^-_{\lambda,0}(s)}
    +\zeta_1(s)
    \right]\,ds
    \right),
    \qquad \eta\le x\le-R.
    \end{equation*}
    Let $H_{\psi,-}(r)$ be the homogeneous local solution on
    $[-R,\infty)$ satisfying
    \begin{equation*}
    \begin{aligned}
    (\L_0-\lambda)H_{\psi,-}(r)&=0,\\
    H_{\psi,-}(r)(-R)
    &=\psi^-_{\lambda,0}(-R)r(-R),\\
    \partial_xH_{\psi,-}(r)(-R)
    &=\partial_x\psi^-_{\lambda,0}(-R)r(-R)
    +\psi^-_{\lambda,0}(-R)r'(-R).
    \end{aligned}
    \end{equation*}
    The right Duhamel kernel $G_+^0$ is unchanged.
    The coupled integral equations are
    \begin{equation}
    \label{eq:left-psi-coupled}
    \begin{cases}
    \displaystyle
    r(x)=-\beta\int_{-\infty}^x\int_{-\infty}^{\xi}
    E_{\psi,-}(\xi,\eta,\lambda)U_\beta(\eta)
    \frac{(\K'*(Wp))(\eta)}
    {W(\eta)\psi^-_{\lambda,0}(\eta)}
    \,d\eta\,d\xi,\\[3ex]
    \displaystyle
    h(x)=H_{\psi,-}(r)(x)
    -\beta\int_{-R}^x
    G_+^0(x,\eta,\lambda)U_\beta(\eta)
    \frac{(\K'*(Wp))(\eta)}
    {W(\eta)}\,d\eta,
    \end{cases}
    \end{equation}
    where the first equation holds on $x\le-R$ and the second
    on $x\ge-R$. Now, we state the existence of
    $\psi^-_{\lambda,\beta}$ and modifications needed.\begin{corollary}[Existence of the growing left mode]
    \label{cor:left-growing-mode}Under Assumption \ref{ass:kernel}. Fix $0<\alpha<a$ and
    $\gamma+1+\sqrt2<\bar\mu<\gamma+\sigma_0$. After possibly shrinking $\beta_1>0$ and $M_{\txts}$, for every
    $\lambda\in\Omega_{M_{\txts}}$ and $|\beta|\le\beta_1$,
    the system \eqref{eq:left-psi-coupled} admits a unique
    correction pair $(r_{\psi,-},h_{\psi,-})
    \in X^-_{\alpha,1}\times Y^+_{\bar\mu,1}$ depends continuously on $\beta$. Moreover,
    \begin{align*}
    \|r_{\psi,-}\|_{X^-_{\alpha,1}}
    +\|h_{\psi,-}\|_{Y^+_{\bar\mu,1}}
    \le C|\beta|,
    \end{align*}
    uniformly for every $|\beta|\leq \beta_1$ and $\lambda\in \Omega_{M_{\txts}}$.
    \end{corollary}
    \begin{proof}
We apply the same proof in Proposition \ref{prop:left-eigenmodes} with $\phi^-_{\lambda,0}$ replaced by $\psi^-_{\lambda,0}$. By Lemma 3.1,
\begin{align*}
|E_{\psi,-}(x,\eta,\lambda)|
\le C e^{2\Real\sqrt\lambda\,(x-\eta)},
\qquad \eta\le x\le -R.
\end{align*}
Since $2\sqrt{M_{\mathrm{small}}}<\alpha$, the integral operator is still uniformly bounded from $X^-_{\alpha,0}$ to $X^-_{\alpha,1}$. The convolution estimate remains the same since $0<1-\Real\sqrt\lambda<\bar\mu-\gamma<\sigma_0$. The rest of the proof is identical to that of Proposition \ref{prop:left-eigenmodes}.
    \end{proof}
    \subsection{Existence of the right eigenmodes}
    \label{subsec:right-eigenmodes}

    We now construct $\phi^+_{\lambda,\beta}$ and $\psi^+_{\lambda,\beta}$. In this case, the right far-field exponents depend on $\beta$, so we incorporate their
    shifts $\delta_s(\lambda,\beta)$ and $\delta_u(\lambda,\beta)$ into the
    reference modes before solving for the relative corrections.
    As in the left construction, the correction on the opposite half-line is
    determined simultaneously.

    Before deriving the equations, we fix some constants. Choose the exponent $\alpha$ sufficiently small that
    \begin{equation}
    \label{eq:right-alpha-choice}
    0<\alpha<\min\{a,\,2\sqrt2,\,\sigma_0+1-\sqrt2\}.
    \end{equation}
    This is compatible with the preceding construction after decreasing
    $\alpha$ and shrinking $M_{\txts}$, if necessary.
    There exists $\kappa$ with $\alpha<\kappa<2\sqrt2$ such that, after shrinking $M_{\txts}>0$ and $\beta_1>0$
    \begin{align}
    \label{eq:right-exponent-gaps}
    2\Real\mu_s(\lambda,\beta)-2(\gamma+1)<-\kappa,\quad 2\Real\mu_u(\lambda,\beta)-2(\gamma+1)>\kappa,
    \end{align}
    and, for both $\mu=\mu_s(\lambda,\beta)$ or
    $\mu=\mu_u(\lambda,\beta)$,
    \begin{equation}
    \label{eq:right-moment-gaps}
    |\Real\mu-\gamma|<\sigma_0,
    \qquad
    |\Real\mu-\gamma-\alpha|<\sigma_0.
    \end{equation}
    All these inequalities are strict for all
    $\lambda\in\Omega_{M_{\txts}}$ and $|\beta|\le\beta_1$.

    Next, fix $R\ge1$ sufficiently large that
    $\phi^+_{\lambda,0}$ and $\psi^+_{\lambda,0}$ are nonzero on $[R,\infty)$,
    uniformly in $\lambda\in\Omega_{M_{\txts}}$.
    All constants below are independent of $\lambda$ and $\beta$ in these
    ranges; they may depend on the fixed choices of $\alpha$, $\bar\mu$,
    $\kappa$, and $R$.

We next define the spaces for the coupled integral equations.
For $j=0,1$, introduce the weighted norms
\begin{align*}
\|r\|_{X^+_{\alpha,j}}
:=\sup_{x\ge R}
e^{\alpha x}\sum_{\ell=0}^j|\partial_x^\ell r(x)|,\quad
\|h\|_{Y^-_{\Real\sqrt\lambda,j}}
:=
\sup_{x\le R}
\frac{e^{\Real\sqrt\lambda\,x}}{1+|x|}
\sum_{\ell=0}^j|\partial_x^\ell h(x)|.
\end{align*}

For $j=0$, define the weighted $L^\infty$ spaces
\begin{align*}
X^+_{\alpha,0}
:=
\left\{
r\in L^\infty_{\mathrm{loc}}([R,\infty);\mathbb C):
\|r\|_{X^+_{\alpha,0}}<\infty
\right\},\quad
Y^-_{\Real\sqrt\lambda,0}
:=
\left\{
h\in L^\infty_{\mathrm{loc}}((-\infty,R];\mathbb C):
\|h\|_{Y^-_{\Real\sqrt\lambda,0}}<\infty
\right\}.
\end{align*}
For $j=1$, define
\begin{align*}
X^+_{\alpha,1}
:=
\left\{
r\in C^1([R,\infty);\mathbb C):
\|r\|_{X^+_{\alpha,1}}<\infty
\right\},\quad
Y^-_{\Real\sqrt\lambda,1}
:=
\left\{
h\in C^1((-\infty,R];\mathbb C):
\|h\|_{Y^-_{\Real\sqrt\lambda,1}}<\infty
\right\}.
\end{align*}

These are Banach spaces. The correction pair belongs to
$X^+_{\alpha,1}\times Y^-_{\Real\sqrt\lambda,1}$, equipped with
\begin{align*}
\|(r,h)\|_{X^+_{\alpha,1}\times Y^-_{\Real\sqrt\lambda,1}}
:=
\|r\|_{X^+_{\alpha,1}}
+\|h\|_{Y^-_{\Real\sqrt\lambda,1}}.
\end{align*}
The spaces with $j=0$ are again used for the forcing terms.

    We first construct the decaying right mode $\phi^+_{\lambda,\beta}$.
    The modifications for $\psi^+_{\lambda,\beta}$ are given at the end.

    \subsubsection{The coupled integral equations for $\phi^+_{\lambda,\beta}$}

    We first consider $\phi^+_{\lambda,\beta}$ and write
    \begin{equation}
    \label{eq:right-phi-ansatz}
    p(x)=
    \begin{cases}
    \phi^+_{\lambda,0}(x)+h(x),&x<R,\\
    e^{\delta_s(\lambda,\beta)x}\phi^+_{\lambda,0}(x)(1+r(x)),&x\ge R.
    \end{cases}
    \end{equation}
    The arguments $(\lambda,\beta)$ of $\delta_s$ and $\delta_u$
are omitted when there is no confusion. A general trial pair may not have matching values and
first derivatives at $R$. We similarly incorperate this matching condition on $x<R$.

Changing the value assigned to $p$ at $R$ can affect
$(\K'*(Wp))(x)$ only when $x-R$ is an Dirac's delta of $\K'$.
There are at most countably many such $x$, so this choice does not
affect the subsequent integrals in the coupled equations.

    The eigenvalue equation is
    \begin{equation*}
    (\L_0-\lambda)p
    =-\beta\frac{U_\beta}{W}
    \left(\K'*(Wp)\right).
    \end{equation*}
    On $x\ge R$, substitution of \eqref{eq:right-phi-ansatz} gives
    \begin{equation*}
    r''+
    \left(
    2\frac{\partial_x\phi^+_{\lambda,0}}{\phi^+_{\lambda,0}}
    +2\delta_s+\zeta_1
    \right)r'
    =F_{\phi,+}(x,r,h,\beta),
    \end{equation*}
    where
    \begin{equation*}
    \begin{aligned}
    F_{\phi,+}(x,r,h,\beta)
    :={}&-\delta_s
    \left(
    \delta_s+
    2\frac{\partial_x\phi^+_{\lambda,0}(x)}{\phi^+_{\lambda,0}(x)}
    +\zeta_1(x)
    \right)(1+r(x))-\beta U_\beta(x)
    \frac{(\K'*(Wp))(x)}
    {W(x)e^{\delta_s x}\phi^+_{\lambda,0}(x)}.
    \end{aligned}
    \end{equation*}
    Define, for $R\le x\le\eta$,
    \begin{equation*}
    E_{\phi,+}(x,\eta,\lambda,\beta)
    :=
    \exp\left(
    \int_x^\eta
    \left[
    2\frac{\partial_s\phi^+_{\lambda,0}(s)}{\phi^+_{\lambda,0}(s)}
    +2\delta_s+\zeta_1(s)
    \right]\,ds
    \right).
    \end{equation*}
    With $|r(x)|+|r'(x)|=O(e^{-\alpha x})$ as $x\to+\infty$,
    variation of constants gives
    \begin{align*}
    r'(x)=-\int_x^\infty
    E_{\phi,+}(x,\eta,\lambda,\beta)
    F_{\phi,+}(\eta,r,h,\beta)\,d\eta,
    \end{align*}
    and hence
    \begin{equation*}
    r(x)=\int_x^\infty\int_\xi^\infty
    E_{\phi,+}(\xi,\eta,\lambda,\beta)
    F_{\phi,+}(\eta,r,h,\beta)\,d\eta\,d\xi.
    \end{equation*}
    On $x\le R$,
    \begin{align*}
    (\L_0-\lambda)h
    =-\beta\frac{U_\beta}{W}
    \left(\K'*(Wp)\right).
    \end{align*}
    Matching the two expressions for $p$ and $p'$ at $R$ requires
    \begin{equation}
    \label{eq:right-phi-matching}
    \begin{aligned}
    h(R)
    ={}&e^{\delta_sR}\phi^+_{\lambda,0}(R)(1+r(R))
    -\phi^+_{\lambda,0}(R),\\
    h'(R)
    ={}&e^{\delta_sR}
    \left[
    \left(\delta_s\phi^+_{\lambda,0}(R)
    +\partial_x\phi^+_{\lambda,0}(R)\right)(1+r(R))
    +\phi^+_{\lambda,0}(R)r'(R)
    \right]\\
    &-\partial_x\phi^+_{\lambda,0}(R).
    \end{aligned}
    \end{equation}
    Let $H_{\phi,+}(r,\beta)$ be the homogeneous local solution, $(\L_0-\lambda)H_{\phi,+}(r,\beta)=0$ on
    $(-\infty,R]$ with the initial data \eqref{eq:right-phi-matching}.
    Here, $H_{\phi,+}(r,\beta)$ is affine in $r$, and its dependence on the fixed parameter
    $\lambda$ is suppressed.

    For $x\le\eta\le R$, define
    \begin{equation*}
    G_-^0(x,\eta,\lambda)
    :=
    \frac{
    \phi^+_{\lambda,0}(\eta)\phi^-_{\lambda,0}(x)
    -\phi^-_{\lambda,0}(\eta)\phi^+_{\lambda,0}(x)}
    {\mathcal D_{\lambda,0}(\eta)}.
    \end{equation*}
    Here $\mathcal D_{\lambda,0}$ is the mixed local Wronskian. By Lemma \ref{lem:local-wronskian-inverse}, $\dfrac{1}{\mathcal D_{\lambda,0}}$ bounded. Using Duhamel's formula, integrated from $R$ to $x$, yields
    \begin{align*}
    h(x)=H_{\phi,+}(r,\beta)(x)
    +\beta\int_x^R G_-^0(x,\eta,\lambda)U_\beta(\eta)
    \frac{(\K'*(Wp))(\eta)}{W(\eta)}\,d\eta.
    \end{align*}
    Thus the coupled system for $\phi^+_{\lambda,\beta}$ is
    \begin{equation}
    \label{eq:right-phi-coupled}
    \begin{cases}
    \displaystyle
    r(x)=\int_x^\infty\int_\xi^\infty
    E_{\phi,+}(\xi,\eta,\lambda,\beta)
    F_{\phi,+}(\eta,r,h,\beta)\,d\eta\,d\xi,\\
    \displaystyle
    h(x)=H_{\phi,+}(r,\beta)(x)
    +\beta\int_x^R G_-^0(x,\eta,\lambda)U_\beta(\eta)
    \frac{(\K'*(Wp))(\eta)}{W(\eta)}\,d\eta.
    \end{cases}
    \end{equation}

    The first equation holds on $[R,\infty)$ and the second on
    $(-\infty,R]$.

    \subsubsection{Operator estimates}

    \begin{lemma}[Convolution estimates and right far-field cancellation]
    \label{lem:right-convolution}
    Let $p$ be given by \eqref{eq:right-phi-ansatz}, with
    $(r,h)\in X^+_{\alpha,1}\times Y^-_{\Real\sqrt\lambda,1}$.
    Then
    \begin{equation}
    \label{eq:right-left-convolution-bound}
    \left\|\frac{\K'*(Wp)}{W}
    \right\|_{Y^-_{\Real\sqrt\lambda,0}}
    \le C\left(1+\|(r,h)\|_{X^+_{\alpha,1}\times Y^-_{\Real\sqrt\lambda,1}}\right),
    \end{equation}
    and
    \begin{equation}
    \label{eq:right-forcing-bound}
    \|F_{\phi,+}(\cdot,r,h,\beta)\|_{X^+_{\alpha,0}}
    \le C|\beta|\left(1+\|(r,h)\|_{X^+_{\alpha,1}\times Y^-_{\Real\sqrt\lambda,1}}\right).
    \end{equation}
    For two pairs and their corresponding functions $p_1,p_2$,
    \begin{equation}
    \label{eq:right-convolution-difference}
    \left\|\frac{\K'*(W(p_1-p_2))}{W}
    \right\|_{Y^-_{\Real\sqrt\lambda,0}}
    \le C\|(r_1-r_2,h_1-h_2)\|_{X^+_{\alpha,1}\times Y^-_{\Real\sqrt\lambda,1}},
    \end{equation}
    and
    \begin{equation}
    \label{eq:right-forcing-difference}
    \|F_{\phi,+}(\cdot,r_1,h_1,\beta)
    -F_{\phi,+}(\cdot,r_2,h_2,\beta)\|_{X^+_{\alpha,0}}
    \le C|\beta|\|(r_1-r_2,h_1-h_2)\|_{X^+_{\alpha,1}\times Y^-_{\Real\sqrt\lambda,1}}.
    \end{equation}
    All estimates above are uniform for $\lambda\in\Omega_{M_{\txts}}$
and $|\beta|\le\beta_1$.
For each fixed $\lambda\in\Omega_{M_{\txts}}$, consider the affine map
\begin{align*}
(r,h)\longmapsto
\left(
F_{\phi,+}(\cdot,r,h,\beta),
\frac{\K'*(Wp)}{W}
\right)
\end{align*}
from $X^+_{\alpha,1}\times Y^-_{\Real\sqrt\lambda,1}$
to $X^+_{\alpha,0}\times Y^-_{\Real\sqrt\lambda,0}$.
Its constant part depends continuously on $\beta$ in the
target-space norm, and its linear part depends continuously
on $\beta$ in the corresponding operator norm
    $\L(X^+_{\alpha,1}\times Y^-_{\Real\sqrt\lambda,1},X^+_{\alpha,0}\times Y^-_{\Real\sqrt\lambda,0})$.
    \end{lemma}

    \begin{proof}

    Using \eqref{eq:right-phi-ansatz}, Lemma \ref{lem:local-reference-modes-summary},
    and the definitions of the weighted norms, we obtain
    \begin{equation}
    \label{eq: new lemma 2side Wp}
    W(y)p(y)=
    \begin{cases}
    O(1+\|h\|_{Y^-_{\Real\sqrt\lambda,1}})
    (1+|y|)e^{(1-\Real\sqrt\lambda)y}, & y<R,\\[4pt]
    e^{(\mu_s(\lambda,\beta)-\gamma)y}
    \left[1+e^{-\alpha y}O\left(1+\|r\|_{X^+_{\alpha,1}}\right)\right],
    & y\ge R.
    \end{cases}
    \end{equation}
    We first prove \eqref{eq:right-left-convolution-bound}. Since
    $\Real\mu_s(\lambda,\beta)-\gamma<\bar\mu-\gamma$, taking the absolute
    value of \eqref{eq: new lemma 2side Wp} gives for $x\le R$,
\begin{align*}
&|(\K'*(Wp))(x)|\\
\le &C\left(1+\|(r,h)\|_{X^+_{\alpha,1}\times Y^-_{\Real\sqrt\lambda,1}}\right)\Bigg[
\int_{z>x-R}(1+|x-z|)e^{(1-\Real\sqrt\lambda)(x-z)}\,d|\K'|(z)\\
&\quad+\int_{z\le x-R}e^{(\bar\mu-\gamma)(x-z)}\,d|\K'|(z)
\Bigg]\\
\le & C\left(1+\|(r,h)\|_{X^+_{\alpha,1}\times Y^-_{\Real\sqrt\lambda,1}}\right)
\left[(1+|x|)e^{(1-\Real\sqrt\lambda)x}+e^{(\bar\mu-\gamma)x}\right]\int_{\R}(1+|z|)e^{(\bar\mu-\gamma)|z|}\,d|\K'|(z)\\
\le &C\left(1+\|(r,h)\|_{X^+_{\alpha,1}\times Y^-_{\Real\sqrt\lambda,1}}\right)
(1+|x|)e^{(1-\Real\sqrt\lambda)x}.
\end{align*}
In the second inequality, we used $1+|x-z|\le(1+|x|)(1+|z|)$ and $0<1-\Real\sqrt\lambda<\bar\mu-\gamma<\sigma_0$. In the last inequality, we used the exponential moment. Since $W(x)\ge C^{-1}e^x$ on $x\le R$, divide by $W(x)$ gives \eqref{eq:right-left-convolution-bound}. Apply the same calculation to $p_1-p_2$ gives \eqref{eq:right-convolution-difference} by the same calculation.

Next, we show \eqref{eq:right-forcing-bound}. We first use the dispersion relation \eqref{eq:dispersal} to isolate the decaying
terms in the right-hand forcing. The identity
    \begin{equation*}
    d_+(\mu_s(\lambda,\beta),\lambda,\beta)-d_+(\mu_s(\lambda,0),\lambda,0)=\delta_s
    \left(\delta_s+2\mu_s(\lambda,0)-2(\gamma+1)\right)
    +
    \beta\mathcal M
    \left(\mu_s(\lambda,\beta)-\gamma\right)
    =0,
    \end{equation*}
    suggests the decomposition
    \begin{align*}
    F_{\phi,+}
    ={}&-\delta_s
    \left[
    2\frac{\partial_x\phi^+_{\lambda,0}}{\phi^+_{\lambda,0}}
    +\zeta_1-2\mu_s(\lambda,0)+2(\gamma+1)
    \right](1+r)\\
    &-\beta(U_\beta-1)
    \mathcal M
    \left(\mu_s(\lambda,\beta)-\gamma\right)(1+r)\\
    &-\beta U_\beta
    \left[
    \frac{\K'*(Wp)}
    {We^{\delta_s x}\phi^+_{\lambda,0}}
    -
    \mathcal M
    \left(\mu_s(\lambda,\beta)-\gamma\right)(1+r)
    \right].
    \end{align*}
    For the first two terms, notice $\delta_s=O(|\beta|),\,\,
    2\frac{\partial_x\phi^+_{\lambda,0}}{\phi^+_{\lambda,0}}
    +\zeta_1-2\mu_s(\lambda,0)+2(\gamma+1)
    =O(e^{-\alpha x}),$ and $U_\beta-1=O(e^{-ax})$, with $\alpha\le a$. One can conclude\begin{align}
    \label{eq: new lem F third term estimate}
        F_{\phi,+}
    =O(|\beta|)O(e^{-\alpha x})(1+r)-\beta U_\beta
    \left[
    \frac{\K'*(Wp)}
    {We^{\delta_s x}\phi^+_{\lambda,0}}
    -
    \mathcal M
    \left(\mu_s(\lambda,\beta)-\gamma\right)(1+r)
    \right].
    \end{align}
For the last term in \eqref{eq: new lem F third term estimate}, we use
\eqref{eq: new lemma 2side Wp}. For $x\ge R$, \begin{align*}
&(\K'*(Wp))(x)\\
&=\int_{z\le x-R} W(x-z)p(x-z)\,d\K'(z)
  +\int_{z>x-R} W(x-z)p(x-z)\,d\K'(z)\\
&=\int_{z\le x-R} e^{(\mu_s(\lambda,\beta)-\gamma)(x-z)}
  \left[1+
  e^{-\alpha(x-z)}O\left(1+\|r\|_{X^+_{\alpha,1}}\right)\right]\,d\K'(z)\\
&\quad+O\left(1+\|h\|_{Y^-_{\Real\sqrt\lambda,1}}\right)
  \int_{z>x-R}(1+|x-z|)e^{(1-\Real\sqrt\lambda)(x-z)}d|\K'|(z)\\
&=\int_{z\le x-R} e^{(\mu_s(\lambda,\beta)-\gamma)(x-z)}
  \left[1+
  e^{-\alpha(x-z)}O\left(1+\|r\|_{X^+_{\alpha,1}}\right)\right]\,d\K'(z)+O\left(1+\|h\|_{Y^-_{\Real\sqrt\lambda,1}}\right)
  \int_{z>x-R}d|\K'|(z)\\
&=e^{(\mu_s(\lambda,\beta)-\gamma)x}
  \int_{z\le x-R}e^{-(\mu_s(\lambda,\beta)-\gamma)z}\,d\K'(z)\\
&\quad+O\left(1+\|r\|_{X^+_{\alpha,1}}\right)
  e^{(\Real\mu_s(\lambda,\beta)-\gamma-\alpha)x}
  \int_{z\le x-R}e^{-(\Real\mu_s(\lambda,\beta)-\gamma-\alpha)z}
  \,d|\K'|(z)+O\left(1+\|h\|_{Y^-_{\Real\sqrt\lambda,1}}\right)e^{-\sigma_0 x}\\
&=e^{(\mu_s(\lambda,\beta)-\gamma)x}
  \int_{z\le x-R}e^{-(\mu_s(\lambda,\beta)-\gamma)z}\,d\K'(z)+O\left((1+\|r\|_{X^+_{\alpha,1}})
  e^{(\Real\mu_s(\lambda,\beta)-\gamma-\alpha)x}
  +(1+\|h\|_{Y^-_{\Real\sqrt\lambda,1}} )e^{-\sigma_0x}\right)\\
&=e^{(\mu_s(\lambda,\beta)-\gamma)x}
  \int_{z\le x-R}e^{-(\mu_s(\lambda,\beta)-\gamma)z}\,d\K'(z)+O\left(1+\|(r,h)\|_{X^+_{\alpha,1}\times Y^-_{\Real\sqrt\lambda,1}}\right)
  e^{(\Real\mu_s(\lambda,\beta)-\gamma-\alpha)x}.
\end{align*}
The third equality uses $1-\Real\sqrt\lambda\ge 1-\sqrt{M_{\txts}}>0$, and the fourth one used exponential moment. The last equality comes from the uniform inequality $\sigma_0+\Real\mu_s(\lambda,\beta)-\gamma>\alpha$ in \eqref{eq:right-moment-gaps}.\\
\\
Dividing by $W(x)e^{\delta_s x}\phi^+_{\lambda,0}(x)$ and using $\left|W(x)e^{\delta_s x}\phi^+_{\lambda,0}(x)\right|\ge C^{-1}e^{(\Real\mu_s(\lambda,\beta)-\gamma)x}$, we obtain\begin{align*}
    \frac{\K'*(Wp)}
    {We^{\delta_s x}\phi^+_{\lambda,0}}(x)&=\int_{z\le x-R}e^{-(\mu_s(\lambda,\beta)-\gamma)z}\,d\K'(z)+O\left(1+\|(r,h)\|_{X^+_{\alpha,1}\times Y^-_{\Real\sqrt\lambda,1}}\right)e^{-\alpha x}\\
    &=\mathcal{M}(\mu_s(\lambda,\beta)-\gamma)+O(e^{-(\mu_s(\lambda,\beta)-\gamma+\sigma_0)x})+O\left(1+\|(r,h)\|_{X^+_{\alpha,1}\times Y^-_{\Real\sqrt\lambda,1}}\right)e^{-\alpha x}\\
    &=\mathcal{M}(\mu_s(\lambda,\beta)-\gamma)+O(e^{-\alpha x})+O\left(1+\|(r,h)\|_{X^+_{\alpha,1}\times Y^-_{\Real\sqrt\lambda,1}}\right)e^{-\alpha x}
\end{align*}
The last equality comes $\sigma_0+\Real\mu_s(\lambda,\beta)-\gamma>\alpha$ in \eqref{eq:right-moment-gaps} again.\\
\\
Returning to the \eqref{eq: new lem F third term estimate} and using the uniform boundedness of $U_\beta$, we conclude that
\begin{align*}
    |F_{\phi,+}(x)|
    \le
    C|\beta|e^{-\alpha x}
\left(1+\|(r,h)\|_{X^+_{\alpha,1}\times Y^-_{\Real\sqrt\lambda,1}}\right),
    \end{align*}
    which is \eqref{eq:right-forcing-bound}.
    Applying the same estimates to the difference $p_1-p_2$ removes the constant reference terms and gives \eqref{eq:right-forcing-difference}.
Since $\mathcal{K}'$ contains no singular continuous parts, for any input $(r,h)\in {X^+_{\alpha,1}\times Y^-_{\Real\sqrt\lambda,1}}$, the output in \eqref{eq:right-left-convolution-bound}-\eqref{eq:right-forcing-bound} is well defined on ${X^+_{\alpha,0}\times Y^-_{\Real\sqrt\lambda,0}}$.\\
\\
Finally, we show the continuity. Fixed $\lambda$, then pick $(r,h)\in X^+_{\alpha,1}\times Y^-_{\Real\sqrt\lambda,1}$ in the unit ball. Let $p_\beta$ for the function defined by \eqref{eq:right-phi-ansatz} with parameter $\beta$. For $x\ge R$, splitting the convolution at $z=x-R$ gives
\begin{align*}
&\frac{(\K'*(Wp_{\widetilde\beta}))(x)}
       {W(x)e^{\delta_s(\lambda,\widetilde\beta)x}\phi^+_{\lambda,0}(x)}
 -\frac{(\K'*(Wp_\beta))(x)}
       {W(x)e^{\delta_s(\lambda,\beta)x}\phi^+_{\lambda,0}(x)}-\left[
  \mathcal M(\mu_s(\lambda,\widetilde\beta)-\gamma)
  -\mathcal M(\mu_s(\lambda,\beta)-\gamma)
  \right](1+r(x))\\
=&\int_{z\le x-R}
  \left[
  e^{-(\mu_s(\lambda,\widetilde\beta)-\gamma)z}
  -e^{-(\mu_s(\lambda,\beta)-\gamma)z}
  \right]
  \left[
  \frac{e^{\mu_s(\lambda,0)z}\phi^+_{\lambda,0}(x-z)}
       {\phi^+_{\lambda,0}(x)}(1+r(x-z))-(1+r(x))
  \right]\,d\K'(z)\\
&\quad+
  \frac{e^{-\delta_s(\lambda,\widetilde\beta)x}
       -e^{-\delta_s(\lambda,\beta)x}}
       {W(x)\phi^+_{\lambda,0}(x)}
  \int_{z>x-R}W(x-z)(\phi^+_{\lambda,0}+h)(x-z)\,d\K'(z)\\
&\quad-(1+r(x))\int_{z>x-R}
  \left[
  e^{-(\mu_s(\lambda,\widetilde\beta)-\gamma)z}
  -e^{-(\mu_s(\lambda,\beta)-\gamma)z}
  \right]\,d\K'(z)\\
=&O\left(
  e^{-\alpha x}\int_{\R}(1+e^{\alpha z})
  \left|e^{-(\mu_s(\lambda,\widetilde\beta)-\gamma)z}
       -e^{-(\mu_s(\lambda,\beta)-\gamma)z}\right|
  \,d|\K'|(z)\right)+O\left(
  e^{-\sigma_0x}
  \frac{\left|e^{-\delta_s(\lambda,\widetilde\beta)x}
             -e^{-\delta_s(\lambda,\beta)x}\right|}
       {W(x)|\phi^+_{\lambda,0}(x)|}\right)\\
=&O\left(
  |\delta_s(\lambda,\widetilde\beta)-\delta_s(\lambda,\beta)|
  e^{-\alpha x}\right).
\end{align*}
In the first identity, we used the evenness of $\mathcal M$ to write both multipliers with the same exponential as the convolution, and the second one used $(r,h)$ in the unite ball.\\
\\
For $x\le R$, the two trial functions are the same on $x-z<R$, so
\begin{align*}
\left|\frac{(\K'*(W(p_{\widetilde\beta}-p_\beta)))(x)}{W(x)}\right|
&\le
  \frac{C|\delta_s(\lambda,\widetilde\beta)-\delta_s(\lambda,\beta)|}
       {W(x)}
  \int_{z\le x-R}e^{(\bar\mu-\gamma)(x-z)}\,d|\K'|(z)\\
&\le C|\delta_s(\lambda,\widetilde\beta)-\delta_s(\lambda,\beta)|
       e^{(\bar\mu-\gamma-1)x}.
\end{align*}
Substituting these estimates into the decomposition of
$F_{\phi,+}$ gives
\begin{align*}
&\|F_{\phi,+}(\cdot,r,h,\widetilde\beta)
       -F_{\phi,+}(\cdot,r,h,\beta)\|_{X^+_{\alpha,0}}
 +\left\|\frac{\K'*(W(p_{\widetilde\beta}-p_\beta))}{W}
  \right\|_{Y^-_{\Real\sqrt\lambda,0}}\\
&\qquad\le C\left(
  |\widetilde\beta-\beta|
  +|\delta_s(\lambda,\widetilde\beta)-\delta_s(\lambda,\beta)|
  +\|e^{a|\cdot|}(U_{\widetilde\beta}-U_\beta)\|_{L^\infty}
  \right)
  \longrightarrow 0
  \qquad\text{as }\widetilde\beta\to\beta .
\end{align*}
The convergence is uniform on the unit ball. Taking $(r,h)=(0,0)$
gives continuity of the constant part. Subtracting the value at
$(0,0)$ and taking the supremum over the unit ball gives continuity
of the linear part in operator norm.
\end{proof}

    \begin{lemma}[The right integral operator]
    \label{lem:right-E-estimate}
    For every $R\le x\le\eta$,
    \begin{equation}
    \label{eq:right-E-bounds}
    |E_{\phi,+}(x,\eta,\lambda,\beta)|
    \le Ce^{-\kappa(\eta-x)}.
    \end{equation}
    For every $f\in X^+_{\alpha,0}$,
    \begin{equation}
    \label{eq:right-E-mapping}
    \norm{\int_x^\infty\int_\xi^\infty
    E_{\phi,+}(\xi,\eta,\lambda,\beta)f(\eta)\,d\eta\,d\xi
    }_{X^+_{\alpha,1}}
    \le C
    \norm{f}_{X^+_{\alpha,0}}.
    \end{equation}
    All the estimates are uniform for all $\lambda\in \Omega_{M_{\txts}}$. For any fixed $\lambda\in\Omega_{M_{\txts}}$, the operator \eqref{eq:right-E-mapping} is continuous with respect to $\beta$ in $\L(X^+_{\alpha,0},X^+_{\alpha,1})$.
    \end{lemma}

    \begin{proof} The proof is similar to Lemma \ref{lem:left-E-estimate}. Lemma \ref{lem:local-reference-modes-summary} gives
    \begin{align*}
    2\frac{\partial_x\phi^+_{\lambda,0}}{\phi^+_{\lambda,0}}
    +2\delta_s+\zeta_1
    =2\mu_s(\lambda,\beta)-2(\gamma+1)+O(e^{-\alpha x}).
    \end{align*}
    Notice $2\Real\mu_s(\lambda,\beta)-2(\gamma+1)<-\kappa$. Then, integrate over $[R,\infty)$ proves \eqref{eq:right-E-bounds}.
    Consequently,
    \begin{align*}
    \int_x^\infty
    |E_{\phi,+}(x,\eta,\lambda,\beta)f(\eta)|\,d\eta
    \le\frac{C}{\kappa+\alpha}
    \|f\|_{X^+_{\alpha,0}}e^{-\alpha x}.
    \end{align*}
    Integrate once more gives $C^1$ output and proves
    \eqref{eq:right-E-mapping}.
    
    Finally, the continuity. Since $\beta$ enters $E_{\phi,+}$ only through the factor
$e^{2\delta_s(\lambda,\beta)(\eta-x)}$, the difference at
$\tilde\beta$ and $\beta$ is bounded by
$C|\delta_s(\lambda,\tilde\beta)-\delta_s(\lambda,\beta)|
(\eta-x)e^{-\kappa(\eta-x)}$, so the same estimate gives continuity.
    \end{proof}

    \begin{lemma}[The left Duhamel and matching estimates]
    \label{lem:right-G-estimate}
    For $x\le\eta\le R$,
    \begin{equation}
    \label{eq:right-G-bound}
    \frac{e^{\Real\sqrt\lambda\,x}}{1+|x|}
    \left(
    |G_-^0(x,\eta,\lambda)|
    +|\partial_xG_-^0(x,\eta,\lambda)|
    \right)
    \le Ce^{\Real\sqrt\lambda\,\eta}.
    \end{equation}
    For $f\in Y^-_{\Real\sqrt\lambda,0}$,
    \begin{equation}
    \label{eq:right-G-mapping}
    \left\|
    \int_x^R
    G_-^0(x,\eta,\lambda)U_\beta(\eta)f(\eta)\,d\eta
    \right\|_{Y^-_{\Real\sqrt\lambda,1}}
    \le C\|f\|_{Y^-_{\Real\sqrt\lambda,0}},
    \end{equation}
    Moreover, for each fixed $\lambda$, the linear operator
    \begin{align*}
    f\longmapsto
    \int_x^R
    G_-^0(x,\eta,\lambda)U_\beta(\eta)f(\eta)\,d\eta
    \end{align*}
    depends continuously on $\beta$ in
    $\L(Y^-_{\Real\sqrt\lambda,0},
    Y^-_{\Real\sqrt\lambda,1})$.

    The affine mapping $r\mapsto H_{\phi,+}(r,\beta):X^+_{\alpha,1}\to Y^-_{\Real\sqrt\lambda,1}$ satisfies:
    \begin{align}
    \label{eq: new lem H phi esitmate}
    \|H_{\phi,+}(r,\beta)\|_{Y^-_{\Real\sqrt\lambda,1}}
    \le C\left(\|r\|_{X^+_{\alpha,1}}+|\beta|\right),\\
    \label{eq: new lem H phi esitmate affine}
    \|H_{\phi,+}(r_1,\beta)-H_{\phi,+}(r_2,\beta)\|_{Y^-_{\Real\sqrt\lambda,1}}
    \le C\|r_1-r_2\|_{X^+_{\alpha,1}}.
    \end{align}
    All the estimates above are uniform for
    $\lambda\in\Omega_{M_{\txts}}$ and $|\beta|\le\beta_1$.
    For each fixed $\lambda$, the constant part
    $H_{\phi,+}(0,\beta)$ depends continuously on $\beta$
    in $Y^-_{\Real\sqrt\lambda,1}$, and in particular\begin{align*}
        \|H_{\phi,+}(0,\beta)\|_{Y^-_{\Real\sqrt\lambda,1}}
    \le C|\beta|,
    \end{align*}
    uniformly in $\lambda$.

    The linear part (or Fr\'echet derivative) $D_rH_{\phi,+}(0,\beta)$ depends
    continuously on $\beta$ in
    $\L(X^+_{\alpha,1},Y^-_{\Real\sqrt\lambda,1})$.
    Moreover,
    \begin{align}
    \label{eq:new lemma beta control of derivative of H}
    \left\|
    D_rH_{\phi,+}(0,\beta)-D_rH_{\phi,+}(0,0)
    \right\|_{\L(X^+_{\alpha,1},Y^-_{\Real\sqrt\lambda,1})}
    \le C|\beta|,
    \end{align}
    uniformly in $\lambda$.
    \end{lemma}

    \begin{proof}
    The local reference bounds on $x\le R$ give
    \begin{align*}
    |\phi^-_{\lambda,0}(x)|+|\partial_x\phi^-_{\lambda,0}(x)|
    \le Ce^{\Real\sqrt\lambda\,x},\quad
    |\phi^+_{\lambda,0}(x)|+|\partial_x\phi^+_{\lambda,0}(x)|
    \le C(1+|x|)e^{-\Real\sqrt\lambda\,x}.
    \end{align*}
    Together with the uniform bound on $1/\mathcal D_{\lambda,0}$ (Lemma \ref{lem:local-wronskian-inverse}),
    these imply
    \begin{align*}
    |G_-^0(x,\eta,\lambda)|
    +|\partial_xG_-^0(x,\eta,\lambda)|
    \le C\bigl(
    (1+|\eta|)e^{-\Real\sqrt\lambda\,\eta}
    e^{\Real\sqrt\lambda\,x}+
    e^{\Real\sqrt\lambda\,\eta}
    (1+|x|)e^{-\Real\sqrt\lambda\,x}
    \bigr).
    \end{align*}
    For $x\le\eta\le R$, we have
    $1+|\eta|\le C(1+|x|)$ and $2x-\eta\le\eta$.
    Multiplying $\frac{e^{\Real\sqrt\lambda\,x}}{1+|x|}$ proves \eqref{eq:right-G-bound}. Then, apply \eqref{eq:right-G-bound}, Lemma \ref{ass:profiles} and $G_-^0(x,x,\lambda)=0$ prove \eqref{eq:right-G-mapping}. For any input $f\in Y^-_{\Real\sqrt\lambda,0}$, the output $\int_x^R
    G_-^0(x,\eta,\lambda)U_\beta(\eta)f(\eta)\,d\eta$ is well-defined in $Y^-_{\Real\sqrt\lambda,1}$ (integration provides continuity).

    Next, continuity in operator norm follows by applying the same
    estimate to $U_{\widetilde\beta}-U_\beta$ and using dominated
    convergence, together with the continuity in $\beta$
    and the uniform exponential decay of $U_\beta$ at $-\infty$.

    Now, we estimate $H_{\phi,+}(r,\beta)$. Rewrite using the basis $\phi^{\pm}_{\lambda,0}$:
    \begin{align*}
    \begin{aligned}
    H_{\phi,+}(r,\beta)(x)
    =&
    \frac{
    H_{\phi,+}(r,\beta)(R)\,\partial_x\phi^+_{\lambda,0}(R)
    -
    \partial_xH_{\phi,+}(r,\beta)(R)\,\phi^+_{\lambda,0}(R)
    }{
    -\mathcal{D}_{\lambda,0}(R)
    }
    \phi^-_{\lambda,0}(x)
    \\
    &+
    \frac{
    \phi^-_{\lambda,0}(R)\,\partial_xH_{\phi,+}(r,\beta)(R)
    -
    \partial_x\phi^-_{\lambda,0}(R)\,H_{\phi,+}(r,\beta)(R)
    }{
    -\mathcal{D}_{\lambda,0}(R)
    }
    \phi^+_{\lambda,0}(x).
    \end{aligned}
    \end{align*}
    Since $\delta_s=O(|\beta|)$ and $R$ is fixed, the matching
    conditions \eqref{eq:right-phi-matching} give
    \begin{align*}
    |H_{\phi,+}(r,\beta)(R)|
    +
    |\partial_xH_{\phi,+}(r,\beta)(R)|
    \le C\left(\|r\|_{X^+_{\alpha,1}}+|\beta|\right).
    \end{align*}
    Lemma \ref{lem:local-wronskian-inverse} gives the uniform bound $\left|\frac{1}{\mathcal{D}_{\lambda,0}(R)}\right|<C$, and by Lemma \ref{lem:local-reference-modes-summary} the rest of the terms in the coefficients are uniformly bounded at $R$. Thus, both coefficients in $H_{\phi,+}(r,\beta)$ are bounded uniformly by $C(\|r\|_{X^+_{\alpha,1}}+|\beta|)$. Notice $\|\phi^-_{\lambda,0}\|_{Y^-_{\Real\sqrt\lambda,1}}
    +
    \|\phi^+_{\lambda,0}\|_{Y^-_{\Real\sqrt\lambda,1}}
    \le C$ by Lemma \ref{lem:local-reference-modes-summary}. Thus, we can conclude \eqref{eq: new lem H phi esitmate}. Repeat the same estimate to the difference $p_1-p_2$ gives \eqref{eq: new lem H phi esitmate affine}.\\
    \\
    Next, we show the continuity of $H_{\phi,+}$. Since $G_-^0(R,R,\lambda)=0$ and $\partial_xG_-^0(R,R,\lambda)=1$, \eqref{eq:right-phi-matching} give, for $x\le R$,
\begin{align}
\label{eq:new explicit H}
\begin{aligned}
H_{\phi,+}(0,\beta)(x)
&=(e^{\delta_s R}-1)\phi^+_{\lambda,0}(x)
  +\delta_s e^{\delta_s R}\phi^+_{\lambda,0}(R)G_-^0(x,R,\lambda).\\
D_rH_{\phi,+}(0,\beta)[r](x)
&=e^{\delta_s R}r(R)\phi^+_{\lambda,0}(x)+e^{\delta_s R}\phi^+_{\lambda,0}(R)
  \bigl(r'(R)+\delta_s r(R)\bigr)G_-^0(x,R,\lambda).
  \end{aligned}
\end{align}
The evaluation maps $r\mapsto r(R)$ and $r\mapsto r'(R)$ are bounded on
$X^+_{\alpha,1}$, and the preceding estimates bound
$\phi^+_{\lambda,0}$ and $G_-^0(\cdot,R,\lambda)$ uniformly in
$Y^-_{\Real\sqrt\lambda,1}$.
For each fixed $\lambda$, the continuity of $\delta_s$ in $\beta$
gives continuity of $H_{\phi,+}(0,\beta)$ in $Y^-_{\Real\sqrt\lambda,1}$
and of $D_rH_{\phi,+}(0,\beta)$ in operator norm.
Finally, since $\delta_s(\lambda,0)=0$ and notice that\begin{equation*}
    |e^{\delta_s R}-1|+|\delta_s e^{\delta_s R}|\le C|\beta|
\end{equation*}
uniformly in $\lambda$, the first formula in \eqref{eq:new explicit H} gives
$\|H_{\phi,+}(0,\beta)\|_{Y^-_{\Real\sqrt\lambda,1}}\le C|\beta|$,
and subtracting the second formula in \eqref{eq:new explicit H} at $\beta=0$ gives
\eqref{eq:new lemma beta control of derivative of H}.
    \end{proof}
    \subsubsection{Existence and uniform bounds}

    \begin{proposition}[Existence of the decaying right mode]
    \label{prop:right-eigenmodes} Under Assumption \ref{ass:kernel}, and fix $\alpha$ as in \eqref{eq:right-alpha-choice}. After possibly shrinking $M_{\txts}>0$ and $\beta_1>0$, for every
    $\lambda\in\Omega_{M_{\txts}}$ and $|\beta|\le\beta_1$, the system
    \eqref{eq:right-phi-coupled} admits a unique correction pair $(r_{\phi,+},h_{\phi,+})
    \in X^+_{\alpha,1}\times Y^-_{\Real\sqrt\lambda,1}$ such that
    \begin{equation*}
    \phi^+_{\lambda,\beta}(x)=
    \begin{cases}
    \phi^+_{\lambda,0}(x)+h_{\phi,+}(x,\lambda,\beta),&x\le R,\\
    e^{\delta_s(\lambda,\beta)x}\phi^+_{\lambda,0}(x)
    (1+r_{\phi,+}(x,\lambda,\beta)),&x\ge R
    \end{cases}
    \end{equation*}
    is a global classical solution to $\L_\beta p=\lambda p$. Moreover,
    \begin{equation}
    \label{eq:right-mode-correction-bound}
    \|r_{\phi,+}\|_{X^+_{\alpha,1}}
    +\|h_{\phi,+}\|_{Y^-_{\Real\sqrt\lambda,1}}
    \le C|\beta|,
    \end{equation}
    and
    \begin{equation*}
    |\phi^+_{\lambda,\beta}(x)|
    +|\partial_x\phi^+_{\lambda,\beta}(x)|
    \le C(1+|x|)e^{-\Real\sqrt\lambda\,x},\qquad x\le R.
    \end{equation*}
    For fixed $\lambda$, the $(r_{\phi,+},h_{\phi,+})$ depends continuously in $X^+_{\alpha,1}\times Y^-_{\Real\sqrt\lambda,1}$ with respect to $\beta$, and the $\phi^+_{\lambda,\beta}(x)$ depends continuously on
    $\beta$ in $C^1_{\mathrm{loc}}(\R)$.
    All estimates and the choice of $\beta_1$ are uniform in
    $\lambda\in\Omega_{M_{\txts}}$.
    \end{proposition}

    \begin{proof}
The argument of Proposition \ref{prop:left-eigenmodes} applies to
\eqref{eq:right-phi-coupled} using the estimates of
Lemmas \ref{lem:right-convolution}--\ref{lem:right-G-estimate}.
\end{proof}

    \subsubsection{Construction of the growing right mode
    $\psi^+_{\lambda,\beta}$}

    We use the same spaces
    $(r,h)\in X^+_{\alpha,1}\times Y^-_{\Real\sqrt\lambda,1}$.
    Write
    \begin{equation*}
    p(x)=
    \begin{cases}
    \psi^+_{\lambda,0}(x)+h(x),&x<R,\\
    e^{\delta_u(\lambda,\beta)x}\psi^+_{\lambda,0}(x)(1+r(x)),&x\ge R.
    \end{cases}
    \end{equation*}
    Then, the correction $r$ satisfies
    \begin{align*}
    r''+
    \left(
    2\frac{\partial_x\psi^+_{\lambda,0}}{\psi^+_{\lambda,0}}
    +2\delta_u+\zeta_1
    \right)r'
    =F_{\psi,+}(x,r,h,\beta),
    \end{align*}
    where
    \begin{equation*}
    \begin{aligned}
    F_{\psi,+}(x,r,h,\beta)
    :=&-\delta_u
    \left(
    \delta_u+
    2\frac{\partial_x\psi^+_{\lambda,0}(x)}{\psi^+_{\lambda,0}(x)}
    +\zeta_1(x)
    \right)(1+r(x))-\beta U_\beta(x)
    \frac{(\K'*(Wp))(x)}
    {W(x)e^{\delta_u x}\psi^+_{\lambda,0}(x)}.
    \end{aligned}
    \end{equation*}
    Notice the coefficient of $r'$ has positive real part at
    $+\infty$. Thus, the solution may not be unique as in the $\psi^-_{\lambda,\beta}$ case. We fix this freedom by $r'(R)=0$. Similarly, define the integrating factor for $R\le\eta\le x$, by
    \begin{equation*}
    E_{\psi,+}(x,\eta,\lambda,\beta)
    :=
    \exp\left(
    -\int_\eta^x
    \left[
    2\frac{\partial_s\psi^+_{\lambda,0}(s)}{\psi^+_{\lambda,0}(s)}
    +2\delta_u+\zeta_1(s)
    \right]\,ds
    \right).
    \end{equation*}This gives the integral equation for $r$
    \begin{align*}
    r(x)=-\int_x^\infty\int_R^\xi
    E_{\psi,+}(\xi,\eta,\lambda,\beta)
    F_{\psi,+}(\eta,r,h,\beta)\,d\eta\,d\xi.
    \end{align*}
    Next, define $H_{\psi,+}(r,\beta)$ by replacing the initial date $\phi^+_{\lambda,0}$ and
    $\delta_s$ in \eqref{eq:right-phi-matching} by $\psi^+_{\lambda,0}$ and
    $\delta_u$. We arrive
    \begin{equation}
    \label{eq:right-psi-coupled}
    \begin{cases}
    \displaystyle
    r(x)=-\int_x^\infty\int_R^\xi
    E_{\psi,+}(\xi,\eta,\lambda,\beta)
    F_{\psi,+}(\eta,r,h,\beta)\,d\eta\,d\xi,\\[3ex]
    \displaystyle
    h(x)=H_{\psi,+}(r,\beta)(x)
    +\beta\int_x^R G_-^0(x,\eta,\lambda)U_\beta(\eta)
    \frac{(\K'*(Wp))(\eta)}{W(\eta)}\,d\eta.
    \end{cases}
    \end{equation}
    The first equation is imposed on $[R,\infty)$
    and the second on $(-\infty,R]$.

    \begin{corollary}[Existence of the growing right mode]
    \label{cor:right-growing-mode}
    With the parameter choices of Proposition \ref{prop:right-eigenmodes}, after possibly shrinking $\beta_1>0$, for every $\lambda\in\Omega_{M_{\txts}}$ and $|\beta|\le\beta_1$, the system \eqref{eq:right-psi-coupled} admits a
    unique correction pair $(r_{\psi,+},h_{\psi,+})
    \in X^+_{\alpha,1}\times Y^-_{\Real\sqrt\lambda,1}$ with $r'_{\psi,+}(R)=0$.
    \begin{equation*}
    \psi^+_{\lambda,\beta}(x)=
    \begin{cases}
    \psi^+_{\lambda,0}(x)+h_{\psi,+}(x,\lambda,\beta),&x\le R,\\
    e^{\delta_u(\lambda,\beta)x}\psi^+_{\lambda,0}(x)
    (1+r_{\psi,+}(x,\lambda,\beta)),&x\ge R
    \end{cases}
    \end{equation*}
    is a global classical solution of $\L_\beta p=\lambda p$. Moreover,
    \begin{align*}
    \|r_{\psi,+}\|_{X^+_{\alpha,1}}
    +\|h_{\psi,+}\|_{Y^-_{\Real\sqrt\lambda,1}}\le C|\beta|,
    \end{align*}
    and
    \begin{align*}
    |\psi^+_{\lambda,\beta}(x)|
    +|\partial_x\psi^+_{\lambda,\beta}(x)|
    \le C(1+|x|)e^{-\Real\sqrt\lambda\,x},\qquad x\le R.
    \end{align*}
    For each fixed $\lambda$, the correction pair depends continuously on
    $\beta$ in the product space, and the mode depends continuously on
    $\beta$ in $C^1_{\mathrm{loc}}(\R)$.
    All estimates are uniform in $\lambda\in\Omega_{M_{\txts}}$ and
    $|\beta|\le\beta_1$.
    \end{corollary}
\begin{proof}
By \eqref{eq:right-exponent-gaps} and Lemma \ref{lem:local-reference-modes-summary},
\begin{align*}
    |E_{\psi,+}(x,\eta,\lambda,\beta)|
  \le Ce^{-\kappa(x-\eta)}, \qquad R\le\eta\le x.
\end{align*}
Since $\kappa>\alpha$, the double integral in \eqref{eq:right-psi-coupled} is a bounded mapping from $X^+_{\alpha,0}$ to $X^+_{\alpha,1}$, and this bound is uniform in
$\lambda$ and $\beta$. The derivative of $r$ also vanishes at $R$ from the definition of the integral equation.\\
\\
The dispersion relation \eqref{eq:dispersal} and \eqref{eq:right-moment-gaps} hold for $\mu_u$,
so the proof of Lemma \ref{lem:right-convolution} gives the same estimate on the convolution and $F_{\psi,+}$ for $\psi^+_{\lambda,\beta}$.
The matching data of Lemma \ref{lem:right-G-estimate} follow
with $\psi^+_{\lambda,0}$ and $\delta_u$ in place of
$\phi^+_{\lambda,0}$ and $\delta_s$.
The argument of Proposition \ref{prop:right-eigenmodes} now applies
to \eqref{eq:right-psi-coupled}.
\end{proof}
    \section{Construction of the parametrix}

    In this section, we construct a parametrix from the eigenmodes
    obtained in the previous section and establish uniform bounds
    on its kernel. For $\lambda\in\Omega_{M_{\txts}}$ and
    $|\beta|\le\beta_1$, recall
    \begin{align}
    \label{eq: definition of the parametrix}
        G^{\app}_{\lambda,\beta}(x,y)
    =
    \begin{cases}
    \dfrac{
    \phi^-_{\lambda,\beta}(x)\phi^+_{\lambda,\beta}(y)}
    {\mathcal D_{\lambda,\beta}(y)},
    &x\le y,\\[2ex]
    \dfrac{
    \phi^+_{\lambda,\beta}(x)\phi^-_{\lambda,\beta}(y)}
    {\mathcal D_{\lambda,\beta}(y)},
    &x\ge y,
    \end{cases}
    \end{align}
    where
    \begin{align}
    \label{pointwise determinant}
    \mathcal D_{\lambda,\beta}(y)
    =
    \phi^+_{\lambda,\beta}(y)
    \partial_y\phi^-_{\lambda,\beta}(y)
    -
    \partial_y\phi^+_{\lambda,\beta}(y)
    \phi^-_{\lambda,\beta}(y).
    \end{align}

    We first refine the right-hand growth bound for
    $\phi^-_{\lambda,\beta}$. We then use this refined growth bound to determine the asymptotic
    behaviour of $\mathcal D_{\lambda,\beta}(y)$ as $y\to\pm\infty$
    and establish its nonvanishing property on $\R$. Together, these estimates yield sharp bounds on
    $G^{\app}_{\lambda,\beta}(x,y)$ that are uniform in
    $\lambda\in\Omega_{M_{\txts}}$ and $|\beta|\le\beta_1$. We first give the following uniqueness result.

    Fix $x_0\in\R$. For $j=0,1$, define the space
    \begin{align*}
    X_{\lambda,j}
    :=
    \left\{
    f\in C^j(\R;\mathbb C):
    \norm{f}_{X_{\lambda,j}}<\infty
    \right\},
    \end{align*}
    where
    \begin{align*}
    \norm{f}_{X_{\lambda,j}}
    :=
    \sup_{x\le x_0}
    \frac{e^{\Real\sqrt\lambda\,x}}{1+|x|}
    \sum_{\ell=0}^j|\partial_x^\ell f(x)|
    +
    \sup_{x\ge x_0}
    e^{-\bar\mu x}
    \sum_{\ell=0}^j|\partial_x^\ell f(x)|.
    \end{align*}
    Different choices of $x_0$ give equivalent norms. The equivalence constants may depend on different choices of $x_0$, but can be chosen uniformly in $\lambda\in\Omega_{M_{\txts}}$ once different $x_0$ are fixed. So, we will omit the fixed parameter $x_0$ in the notation. We also omit the parameter $\bar \mu$ as it is fixed in advance.

\begin{lemma}[Uniqueness for zero Cauchy data]
\label{lem:zero-cauchy-data}
Fix $x_0\in\R$. After possibly shrinking $\beta_1>0$, for every
$\lambda\in\Omega_{M_{\txts}}$ and $|\beta|\le\beta_1$, if $w\in X_{\lambda,1}$ and satisfies $\L_\beta w=\lambda w$ with $w(x_0)=w'(x_0)=0$, then $w\equiv0$.
\end{lemma}

\begin{proof}
The convolution estimates in the proofs of
Lemmas \ref{lem:left-convolution} and \ref{lem:right-convolution} give
\begin{align*}
  \norm{\frac{\K'*(Ww)}{W}}_{X_{\lambda,0}}
  \le C_{x_0}\norm{w}_{X_{\lambda,0}}.
\end{align*}
Since $w(x_0)=w'(x_0)=0$, Duhamel's formula gives
\begin{align*}
  w(x)=
  \begin{cases}
    \beta\int_x^{x_0} G_-^0(x,\eta,\lambda)U_\beta(\eta)
    \frac{(\K'*(Ww))(\eta)}{W(\eta)}\,d\eta,
    & x\le x_0,\\
    -\beta\int_{x_0}^x G_+^0(x,\eta,\lambda)U_\beta(\eta)
    \frac{(\K'*(Ww))(\eta)}{W(\eta)}\,d\eta,
    & x\ge x_0.
  \end{cases}
\end{align*}
The proofs in Lemma \ref{lem:right-G-estimate} and Lemma \ref{lem:left-G-estimate}
give the same Duhamel estimates with initial point $x_0$, since $G_{\pm}^0(x,\eta,\lambda)$ is uniformly bounded in $\lambda$ on fixed compact intervals.
Combining these estimates with the convolution bound gives
\begin{align*}
  \|w\|_{X_{\lambda,1}}
  \le C_{x_0}|\beta|\,\|w\|_{X_{\lambda,0}}
  \le C_{x_0}|\beta|\,\|w\|_{X_{\lambda,1}},
\end{align*}
uniformly for $\lambda\in\Omega_{M_{\txts}}$.
Choosing $\beta_1$ so that $C_{x_0}\beta_1<1$ yields $w\equiv0$.
\end{proof}
\begin{remark}
    In Lemma \ref{lem:zero-cauchy-data}, the choice of  $\beta_1$ may depend on the selection $x_0$ (but not on $\lambda$). However, that will still allows us to select a uniform $\beta_1$ in the end because we will only apply this lemma finitely many times.
\end{remark}
    \begin{lemma}[Refined right-hand growth of the left-normalised mode]
    \label{lem:phi-minus-right-growth}
    Fix sufficiently large $x_0>0$. After possibly shrinking $\beta_1>0$, there exists $C>0$ such that
    \begin{align*}
    |\phi^-_{\lambda,\beta}(x)|
    +
    |\partial_x\phi^-_{\lambda,\beta}(x)|
    \le
    Ce^{\Real\mu_u(\lambda,\beta)x},
    \qquad x\ge x_0,
    \end{align*}
    uniformly for $\lambda\in\Omega_{M_{\txts}}$ and $|\beta|\le\beta_1$.
    \end{lemma}
\begin{proof}
By Proposition \ref{prop:right-eigenmodes} and
Corollary \ref{cor:right-growing-mode},
\begin{align}
    \label{eq: new  a differenti wronskian}
  \phi^+_{\lambda,\beta}(x_0)\partial_x\psi^+_{\lambda,\beta}(x_0)
  -\partial_x\phi^+_{\lambda,\beta}(x_0)\psi^+_{\lambda,\beta}(x_0)
  =e^{(\mu_s+\mu_u)x_0}\left(\mu_u-\mu_s+O(e^{-\alpha x_0})\right),
\end{align}
where the error $O(\cdot)$ is uniform in $\lambda$ and $\beta$. Since $|\mu_u-\mu_s|$ is uniformly bounded away from zero, by selecting $x_0>R$ large, $\left(\mu_u-\mu_s+O(e^{-\alpha x_0})\right)$ is bounded away from 0 uniformly in $\beta$ and $\lambda$. Thus, the wronskian \eqref{eq: new  a differenti wronskian} is uniformly non-vanishing.

By Cremer's rule, there exists coefficients $A(\lambda,\beta)$ and
$B(\lambda,\beta)$ such that, for $j=0,1$,
\begin{align*}
  \partial_x^j\phi^-_{\lambda,\beta}(x_0)
  = A(\lambda,\beta)\partial_x^j\phi^+_{\lambda,\beta}(x_0)
  + B(\lambda,\beta)\partial_x^j\psi^+_{\lambda,\beta}(x_0).
\end{align*}
By Proposition \ref{prop:right-eigenmodes},
Corollary \ref{cor:right-growing-mode} and nonvanishing property of \eqref{eq: new  a differenti wronskian}, we have $|A(\lambda,\beta)|,|B(\lambda,\beta)|<C$ uniformly in $(\lambda,\beta)$.

Define $w=\phi^-_{\lambda,\beta}
    -A(\lambda,\beta)\phi^+_{\lambda,\beta}
    -B(\lambda,\beta)\psi^+_{\lambda,\beta}.$

Proposition \ref{prop:left-eigenmodes}, Proposition \ref{prop:right-eigenmodes} and Corollary \ref{cor:right-growing-mode} show that $w\in X_{\lambda,1}$. By linearity, $\L_\beta w=\lambda w$, and the matching conditions give
$w(x_0)=w'(x_0)=0$. After shrinking $\beta_1$ if necessary,
Lemma \ref{lem:zero-cauchy-data} yields $w\equiv0$ on $\R$. Thus, the linear combination gives
\begin{align*}
  |\phi^-_{\lambda,\beta}(x)|+|\partial_x\phi^-_{\lambda,\beta}(x)|\leq C\left(e^{\Real\mu_s\,x}+e^{\Real\mu_u\,x}\right)\leq Ce^{\Real\mu_u\,x},\qquad x\ge x_0,
\end{align*}
uniformly in $\lambda$ and $\beta$.
\end{proof}
    Now, we show that $\mathcal{D}_{\lambda,\beta}$ is non-vanishing.
    \begin{lemma}[Uniform lower bound for the denominator]
    \label{lem:denominator-lower-bound}
    After possibly shrinking $\beta_1>0$ and $M_{\txts}>0$, there exists $C>0$ such that
    \begin{align*}
    \left|\frac{1}{\mathcal D_{\lambda,\beta}(y)}\right|
    \leq C,
    \quad y\in\R,
    \end{align*}
    and,
    \begin{align*}
    \frac{1}{\mathcal D_{\lambda,\beta}(y)}
    =
    e^{-(\mu_s(\lambda,\beta)+\mu_u(\lambda,\beta))y}O(1),
    \quad y\ge R,
    \end{align*}
    Here, all the estimates and $O(\cdot)$ term are uniform for all $\lambda\in\Omega_{M_{\txts}}$ and $|\beta|\le\beta_1$.
    \end{lemma}

\begin{proof}
Fix $x_0>R$ as in the proof of Lemma \ref{lem:phi-minus-right-growth}.

On $[-R,x_0]$, Propositions \ref{prop:left-eigenmodes} and \ref{prop:right-eigenmodes} show that the corrections $(r_{\phi,-},h_{\phi,-})$ and $(r_{\phi,+},h_{\phi,+})$ are continuous and uniformly controlled by $\beta$. Thus, $\mathcal D_{\lambda,\beta}(y)
  =\mathcal D_{\lambda,0}(y)+O(|\beta|).$ Since Lemma \ref{lem:local-wronskian-inverse} gives a uniform bound
on $1/\mathcal D_{\lambda,0}$, shrinking $\beta_1$ yields
$|\mathcal D_{\lambda,\beta}(y)|\ge c>0$ on $[-R,x_0]$.

For $y\le -R$, we have $\zeta_1(y)=0$. Take the derivative of $\mathcal D_{\lambda,\beta}$ and use $\L_\beta\phi^{\pm}_{\lambda,\beta}=\lambda\phi^{\pm}_{\lambda,\beta}$
\begin{align}
  \label{eq:D-beta-ode}
  \partial_y\mathcal D_{\lambda,\beta}
  =-\beta\frac{U_\beta}{W}
  \left[
    \phi^+_{\lambda,\beta}\bigl(\K'*(W\phi^-_{\lambda,\beta})\bigr)
    -\phi^-_{\lambda,\beta}\bigl(\K'*(W\phi^+_{\lambda,\beta})\bigr)
  \right],\qquad y\le -R.
\end{align}
By the left-hand mode bounds, the convolution estimates in the proofs
of Lemmas \ref{lem:left-convolution} and \ref{lem:right-convolution},
and $|U_\beta(y)|\le Ce^{ay}$, we obtain
\begin{align*}
  |\mathcal D_{\lambda,\beta}(y)-\mathcal D_{\lambda,\beta}(-R)|
  \le C|\beta|\int_y^{-R}(1+|\eta|)e^{a\eta}\,d\eta
  \le C|\beta|.
\end{align*}
The lower bound at $-R$ therefore gives, after shrinking $\beta_1$
if necessary,
\begin{align}
  \label{eq:D-beta-left-lower-bound}
  |\mathcal D_{\lambda,\beta}(y)|\ge c>0,\qquad y\le x_0.
\end{align}

For $y\ge x_0$, from the proof of Lemma \ref{lem:phi-minus-right-growth}, $\phi^-_{\lambda,\beta}=A(\lambda,\beta)\phi^+_{\lambda,\beta}+B(\lambda,\beta)\psi^+_{\lambda,\beta}$. Substitute this linear combination into the
definition of $\mathcal D_{\lambda,\beta}(y)$ gives
\begin{align*}
  \mathcal D_{\lambda,\beta}(y)
  &= \phi^+_{\lambda,\beta}(y)
     \bigl(A\partial_y\phi^+_{\lambda,\beta}(y)
          +B\partial_y\psi^+_{\lambda,\beta}(y)\bigr)
     -\partial_y\phi^+_{\lambda,\beta}(y)
     \bigl(A\phi^+_{\lambda,\beta}(y)+B\psi^+_{\lambda,\beta}(y)\bigr)\\
  &= B\bigl(
     \phi^+_{\lambda,\beta}(y)\partial_y\psi^+_{\lambda,\beta}(y)
     -\partial_y\phi^+_{\lambda,\beta}(y)\psi^+_{\lambda,\beta}(y)
     \bigr).\\
     &=B e^{(\mu_s+\mu_u)y}\bigl(\mu_u-\mu_s+O(e^{-\alpha y})\bigr).
\end{align*} Since $\mathcal D_{\lambda,\beta}(x_0)\ne0$,
\begin{align}
  \label{eq:D-beta-right-asymptotics}
  \frac{\mathcal D_{\lambda,\beta}(y)}
       {\mathcal D_{\lambda,\beta}(x_0)}
  =e^{(\mu_s+\mu_u)(y-x_0)}
   \frac{\mu_u-\mu_s+O(e^{-\alpha y})}
        {\mu_u-\mu_s+O(e^{-\alpha x_0})}.
\end{align}
By the choice of $x_0$, the numerator in \eqref{eq:D-beta-right-asymptotics} is uniformly bounded away
from zero for $y\ge x_0$. Using the lower bound at $x_0$, we conclude
\begin{align*}
  \frac{1}{\mathcal D_{\lambda,\beta}(y)}
  =e^{-(\mu_s+\mu_u)y}O(1),\qquad y\ge x_0.
\end{align*}
This estimate extends to the compact interval $[R,x_0]$.
Finally, $\Real(\mu_s+\mu_u)=2(\gamma+1)+O(|\beta|)>0$, so the
right-hand estimate and \eqref{eq:D-beta-left-lower-bound} give
the uniform bound on $\R$.
\end{proof}
    
    \begin{proposition}[Six-region estimate for the approximate Green's function]
    \label{lem:Gapp-six-region}
    After possibly shrinking $M_{\txts}>0$ and $\beta_1>0$, the approximate
    Green's function satisfies
    \begin{align*}
    \partial_x^jG^{\app}_{\lambda,\beta}(x,y)
    =
    \begin{cases}
    (1+|y|)e^{\sqrt{\lambda}(x-y)}O(1),
    & x\le y\le0,\\[1mm]
    (1+|x|)e^{\sqrt{\lambda}(y-x)}O(1),
    & y\le x\le0,\\[1mm]
    e^{\sqrt{\lambda}(x-y)}
    e^{-(\mu_u(\lambda,\beta)-\sqrt{\lambda})y}O(1),
    & x\le0\le y,\\[1mm]
    e^{-\sqrt{\lambda}(x-y)}
    e^{(\mu_s(\lambda,\beta)+\sqrt{\lambda})x}O(1),
    & y\le0\le x,\\[1mm]
    e^{\mu_u(\lambda,\beta)(x-y)}O(1),
    & 0\le x\le y,\\[1mm]
    e^{\mu_s(\lambda,\beta)(x-y)}O(1),
    & 0\le y\le x,
    \end{cases}
    \end{align*}
    Here $j=0,1$, with $x\ne y$ when $j=1$. All $O(1)$ bounds are uniform for $\lambda\in\Omega_{M_{\txts}}$,
    $|\beta|\le\beta_1$, and $(x,y)$ in the corresponding regions.
    \end{proposition}

    \begin{proof}
    By Propositions \ref{prop:left-eigenmodes}
    and \ref{prop:right-eigenmodes}, together with
    Lemma \ref{lem:phi-minus-right-growth}, we have for $j=0,1$
    \begin{align*}
    \partial_x^j\phi^-_{\lambda,\beta}(z)
    =
    \begin{cases}
    e^{\sqrt{\lambda}z}O(1),& z\le0,\\
    e^{\mu_u(\lambda,\beta)z}O(1),& z\ge0,
    \end{cases}\qquad
    \partial_x^j\phi^+_{\lambda,\beta}(z)
    =
    \begin{cases}
    (1+|z|)e^{-\sqrt{\lambda}z}O(1),& z\le0,\\
    e^{\mu_s(\lambda,\beta)z}O(1),& z\ge0.
    \end{cases}
    \end{align*}
    Similarly, Lemma \ref{lem:denominator-lower-bound} gives
    \begin{align*}
    \frac{1}{\mathcal D_{\lambda,\beta}(y)}
    =
    \begin{cases}
    O(1),& y\le0,\\
    e^{-(\mu_s(\lambda,\beta)+\mu_u(\lambda,\beta))y}O(1),
    & y\ge0.
    \end{cases}
    \end{align*}
    All these estimates are uniform in the stated parameter range.

    We substitute these bounds into the definition of $G^{\app}_{\lambda,\beta}(x,y)$ in \eqref{eq: definition of the parametrix}. For the following calculations, we suppress the arguments
    $(\lambda,\beta)$ in $\mu_s$ and $\mu_u$. We illustrate the argument in two of the six regions; the remaining cases are analogous.

    If $x\le y\le0$, then
    \begin{align*}
    \begin{aligned}
    G^{\app}_{\lambda,\beta}(x,y)
    &=(1+|y|)e^{\sqrt{\lambda}x}
    e^{-\sqrt{\lambda}y}O(1)\\
    &=(1+|y|)e^{\sqrt{\lambda}(x-y)}O(1).
    \end{aligned}
    \end{align*}
    If $x\le0\le y$, the denominator is evaluated on the right,
    and hence
    \begin{align*}
    \begin{aligned}
    G^{\app}_{\lambda,\beta}(x,y)
    &=e^{\sqrt{\lambda}x}
    e^{\mu_s y}
    e^{-(\mu_s+\mu_u)y}O(1)\\
    &=e^{\sqrt{\lambda}x-\mu_u y}O(1)\\
    &=e^{\sqrt{\lambda}(x-y)}
    e^{-(\mu_u-\sqrt{\lambda})y}O(1).
    \end{aligned}
    \end{align*}
    Applying the same calculation to the remaining four regions completes the proof.
    \end{proof}

    \begin{remark}
    The six-region estimate implies the global bound
    \begin{align*}
    \partial_x^jG^{\app}_{\lambda,\beta}(x,y)
    =
    \left(1+\min\{|x|,|y|\}\right)
    e^{-\sqrt{\lambda}|x-y|}O(1),
    \qquad x,y\in\R,
    \end{align*}
    with $j=0,1$ and $x\ne y$ when $j=1$, uniformly for $\lambda\in\Omega_{M_{\txts}}$ and $|\beta|\le\beta_1$.
    \end{remark}
    This completes the construction of the parametrix.
We conclude this section by recording some fixed-frequency
estimates that will be used in the resolvent construction.

\begin{corollary}[Fixed-frequency estimates]
\label{cor:fixed-frequency-parametrix}
For each fixed $\lambda\in\Omega_{M_{\txts}}$, there exists
$C_\lambda>0$, independent of $|\beta|\le\beta_1$, such that,
for $j=0,1,2$,
\begin{align*}
\begin{aligned}
|\partial_x^j\phi^-_{\lambda,\beta}(x)|
&\le C_\lambda e^{\Real\sqrt\lambda x},
\\
|\partial_x^j\psi^-_{\lambda,\beta}(x)|
+
|\partial_x^j\phi^+_{\lambda,\beta}(x)|
+
|\partial_x^j\psi^+_{\lambda,\beta}(x)|
&\le C_\lambda e^{-\Real\sqrt\lambda x},
\qquad x\le0,
\end{aligned}
\end{align*}
and
\begin{align*}
\begin{aligned}
|\partial_x^j\phi^+_{\lambda,\beta}(x)|
&\le C_\lambda e^{\Real\mu_s(\lambda,\beta)x},
\\
|\partial_x^j\phi^-_{\lambda,\beta}(x)|
+
|\partial_x^j\psi^-_{\lambda,\beta}(x)|
+
|\partial_x^j\psi^+_{\lambda,\beta}(x)|
&\le C_\lambda e^{\Real\mu_u(\lambda,\beta)x},
\qquad x\ge0.
\end{aligned}
\end{align*}
Consequently,
\begin{equation}
\label{eq:Gapp-fixed-frequency-derivatives}
|\partial_x^jG^{\app}_{\lambda,\beta}(x,y)|
\le
C_\lambda e^{-\Real\sqrt\lambda|x-y|},
\qquad j=0,1,2,\quad x\ne y.
\end{equation}
For $j=1$, we assign $\partial_xG^{\app}_{\lambda,\beta}(y,y)=0$.
\end{corollary}

\begin{proof}
For each fixed $\lambda$, Lemma \ref{lem:zero-cauchy-data} shows
that evaluation of $w$ and $w'$ at $R$ is injective on the space of
solutions $\L_\beta w=\lambda w$ and $w\in X_{\lambda,1}$.
This space therefore has dimension at most two. The four constructed
modes belong to $X_{\lambda,1}$ by their growth bounds, and each native
pair is linearly independent by its distinct asymptotics at that end.
Thus each pair is a basis. For fixed $\lambda$, the traces at $R$
depend continuously on $\beta$, so the coefficients in these bases
are bounded on $[-\beta_1,\beta_1]$ by a constant depending on $\lambda$.
The native estimates now give the stated bounds for $j=0,1$. For $j=2$, this follows directly from the definition of the eigenvalue problem and the exponential moment assumption on $\K$.

Finally, substituting these bounds and the denominator
estimates of Lemma \ref{lem:denominator-lower-bound} into
the definition for $G^{\app}_{\lambda,\beta}$
gives \eqref{eq:Gapp-fixed-frequency-derivatives}. Since $G^{\app}_{\lambda,\beta}(x,y)$ is continuous, $\partial_xG^{\app}_{\lambda,\beta}(x,y)$ does not contain a Dirac delta. Thus, we can assign $\partial_xG^{\app}_{\lambda,\beta}(y,y)=0$ as a single value does not affect the integral operator.
\end{proof}
    \section{Estimates for the pointwise Green's function}
    For $\lambda\in\Omega_{M_{\txts}}$, we estimate the resolvent kernel $G_{\lambda,\beta}$ using the parametrix from Section 4 and the bounds of Proposition \ref{lem:Gapp-six-region}.

    Away from the origin, we use a direct perturbation argument.

    \subsection{Low-frequency estimates}
    For the low-frequency estimates, we first need to find the error term by applying $\lambda-\L_\beta$ to the approximate Green's function.
    Recall that
    \begin{align*}
    \L_\beta p(x)
    =
    \L_0p(x)
    +
    \beta\frac{U_\beta(x)}{W(x)}
    \left(\K'*(Wp)\right)(x).
    \end{align*}
    Since the constructed modes satisfy
    $\L_\beta\phi^\pm_{\lambda,\beta}
    =\lambda\phi^\pm_{\lambda,\beta}$, we have
    \begin{equation}
    \label{eq:mode-local-inhom}
    (\lambda-\L_0)\phi^\pm_{\lambda,\beta}(x)
    =
    \beta\frac{U_\beta(x)}{W(x)}
    \left(\K'*
    (W\phi^\pm_{\lambda,\beta})\right)(x).
    \end{equation}
    Evaluating \eqref{eq: definition of the parametrix} at $x=y$ gives
    \begin{align*}
    G^{\app}_{\lambda,\beta}(y,y)
    =
    \frac{
    \phi^-_{\lambda,\beta}(y)\phi^+_{\lambda,\beta}(y)}
    {\mathcal D_{\lambda,\beta}(y)}.
    \end{align*}
    Thus $G^{\app}_{\lambda,\beta}(\cdot,y)$ is continuous.
    Its first derivative has jump
    \begin{align*}
    \begin{aligned}
    \partial_xG^{\app}_{\lambda,\beta}(y^+,y)
    -\partial_xG^{\app}_{\lambda,\beta}(y^-,y)=
    \frac{
    \phi^-_{\lambda,\beta}(y)\partial_y\phi^+_{\lambda,\beta}(y)
    -
    \phi^+_{\lambda,\beta}(y)\partial_y\phi^-_{\lambda,\beta}(y)}
    {\mathcal D_{\lambda,\beta}(y)}
    =-1.
    \end{aligned}
    \end{align*}
    Since the coefficient of $\partial_x^2$ in $\L_0$
    is $1$, continuity and this derivative jump imply
    \begin{equation*}
    \begin{aligned}
    &(\lambda-\L_0)_x
    G^{\app}_{\lambda,\beta}(x,y)=
    \delta(x-y)
    +
    \begin{cases}
    \dfrac{\phi^+_{\lambda,\beta}(y)}
    {\mathcal D_{\lambda,\beta}(y)}
    (\lambda-\L_0)\phi^-_{\lambda,\beta}(x),
    & x<y,\\[2ex]
    \dfrac{\phi^-_{\lambda,\beta}(y)}
    {\mathcal D_{\lambda,\beta}(y)}
    (\lambda-\L_0)\phi^+_{\lambda,\beta}(x),
    & x>y,
    \end{cases}
    \end{aligned}
    \end{equation*}
    in the distributional sense in $x$.

    Substituting \eqref{eq:mode-local-inhom} gives
    \begin{equation}
    \label{eq:Gapp-error-identity}
    (\lambda-\L_\beta)_x
    G^{\app}_{\lambda,\beta}(x,y)
    =
    \delta(x-y)+\beta E_{\lambda,\beta}(x,y),
    \end{equation}
    where
    \begin{equation}
    \label{eq:E-explicit}
    E_{\lambda,\beta}(x,y)
    =
    \frac{U_\beta(x)}{W(x)}
    \begin{cases}
    \displaystyle
    \int_{s\le x-y}
    W(x-s)
    \frac{
    \phi^+_{\lambda,\beta}(y)\phi^-_{\lambda,\beta}(x-s)
    -
    \phi^-_{\lambda,\beta}(y)\phi^+_{\lambda,\beta}(x-s)}
    {\mathcal D_{\lambda,\beta}(y)}
    \,d\K'(s),
    & x<y,\\[4ex]
    \displaystyle
    \int_{s\ge x-y}
    W(x-s)
    \frac{
    \phi^-_{\lambda,\beta}(y)\phi^+_{\lambda,\beta}(x-s)
    -
    \phi^+_{\lambda,\beta}(y)\phi^-_{\lambda,\beta}(x-s)}
    {\mathcal D_{\lambda,\beta}(y)}
    \,d\K'(s),
    & x>y.
    \end{cases}
    \end{equation}
    The values on the diagonal $x=y$ do not affect the
    distributional identity \eqref{eq:Gapp-error-identity}
    or the associated integral operator and may be assigned
    arbitrarily. We now estimate the error term $E_{\lambda,\beta}(x,y)$.
    \begin{lemma}[Exponential estimate for the error kernel]
    \label{lem:error-kernel-estimate}
    After possibly shrinking $M_{\txts}>0$ and $\beta_1>0$, there exist
    constants $C_E>0$ and $\theta_0>0$ such that
    \begin{align*}
    |E_{\lambda,\beta}(x,y)|
    \le C_E e^{-\theta_0|x-y|},
    \qquad x,y\in\R,
    \end{align*}
    uniformly for $\lambda\in\Omega_{M_{\txts}}$ and $|\beta|\le\beta_1$.
    Here we assign $E_{\lambda,\beta}(y,y)=0$.
    \end{lemma}
    \begin{proof}
    All constants below are uniform for $\lambda\in\Omega_{M_{\txts}}$
    and $|\beta|\le\beta_1$. Define:
    \begin{align*}
    Q_{\lambda,\beta}(z,y)
    =
    \frac{
    \phi^+_{\lambda,\beta}(y)\phi^-_{\lambda,\beta}(z)
    -
    \phi^-_{\lambda,\beta}(y)\phi^+_{\lambda,\beta}(z)}
    {\mathcal D_{\lambda,\beta}(y)}.
    \end{align*}
    We first claim that:
    \begin{equation}
    \label{eq:Q-weighted-growth}
    \frac{W(z)}{W(y)}|Q_{\lambda,\beta}(z,y)|
    \le C e^{(\bar\mu-\gamma)|z-y|},
    \qquad z,y\in\R.
    \end{equation}
    Selecting $\omega<\bar\mu$ from the earlier
    constructions, we may shrink $M_{\txts}$ and $\beta_1$ so that
    \begin{align*}
    1+\sqrt{M_{\txts}}<\omega-\gamma,
    \end{align*}
    and
    \begin{align*}
    \left|\Real\mu_s(\lambda,\beta)-\gamma\right|
    <\omega-\gamma,
    \qquad
    \left|\Real\mu_u(\lambda,\beta)-\gamma\right|
    <\omega-\gamma.
    \end{align*}
    Recall also that $\bar\mu-\gamma<\sigma_0$. We first consider the most difficult case $z,y\le-R$.
    The native left asymptotics and the proof of
    Lemma \ref{lem:denominator-lower-bound} give
    \begin{align*}
    c e^{\Real\sqrt{\lambda}\,s}
    \le |\phi^-_{\lambda,\beta}(s)|
    \le C e^{\Real\sqrt{\lambda}\,s},
    \qquad
    c\le|\mathcal D_{\lambda,\beta}(s)|\le C,
    \qquad s\le-R.
    \end{align*}
    In particular, $\phi^-_{\lambda,\beta}$ does not vanish
    on this half-line. By the definition of the determinant
    \begin{align*}
    Q_{\lambda,\beta}(z,y)
    =
    -\frac{
    \phi^-_{\lambda,\beta}(z)\phi^-_{\lambda,\beta}(y)}
    {\mathcal D_{\lambda,\beta}(y)}
    \int_y^z
    \partial_s
    \left(
    \frac{\phi^+_{\lambda,\beta}(s)}
    {\phi^-_{\lambda,\beta}(s)}
    \right)\,ds=
    \frac{
    \phi^-_{\lambda,\beta}(z)\phi^-_{\lambda,\beta}(y)}
    {\mathcal D_{\lambda,\beta}(y)}
    \int_y^z
    \frac{\mathcal D_{\lambda,\beta}(s)}
    {\left(\phi^-_{\lambda,\beta}(s)\right)^2}\,ds.
    \end{align*}
    Taking absolute values yields
    \begin{align*}
    \begin{aligned}
    |Q_{\lambda,\beta}(z,y)|
    \le
    C e^{\Real\sqrt{\lambda}(z+y)}
    \int_{\min\{z,y\}}^{\max\{z,y\}}
    e^{-2\Real\sqrt{\lambda}\,s}\,ds\le
    C|z-y|e^{\Real\sqrt{\lambda}|z-y|}.
    \end{aligned}
    \end{align*}
    Since $W(s)=e^s$ for $s\le-R$, it follows that
    \begin{equation}
    \label{eq:Q-left-left-bound}
    \begin{aligned}
    \frac{W(z)}{W(y)}|Q_{\lambda,\beta}(z,y)|\le
    C|z-y|e^{(1+\Real\sqrt{\lambda})|z-y|}\le
    C(1+|z-y|)e^{(\omega-\gamma)|z-y|}.
    \end{aligned}
    \end{equation}
    On the remaining regions, direct substitution of the mode
    bounds and the denominator estimates gives
    \begin{align*}
    \begin{aligned}
    \frac{W(z)}{W(y)}|Q_{\lambda,\beta}(z,y)|
    \le
    C e^{(\omega-\gamma)|z-y|}
    \begin{cases}
    1+|z|+|y|,
    & z,y\le0,\quad \max\{z,y\}\ge-R,\\
    1,
    & z,y\ge0,\\
    1+|y|,
    & y\le0\le z,\\
    1+|z|,
    & z\le0\le y.
    \end{cases}
    \end{aligned}
    \end{align*}
    For example, when $z,y\ge0$, these bounds give
    \begin{align*}
    \begin{aligned}
    \frac{W(z)}{W(y)}|Q_{\lambda,\beta}(z,y)|
    \le C\left(e^{(\Real\mu_u(\lambda,\beta)-\gamma)(z-y)}+
    e^{(\Real\mu_s(\lambda,\beta)-\gamma)(z-y)}
    \right)
    \le C e^{(\omega-\gamma)|z-y|}.
    \end{aligned}
    \end{align*}
    The other cases follow in the same way from the left-hand
    mode bounds and the appropriate denominator estimate.

    If $z,y\le0$ and $\max\{z,y\}\ge-R$, then $|z|+|y|\le |z-y|+2R.$ Thus, together with \eqref{eq:Q-left-left-bound}, we can obtain the following bound for all $z,y\in\R$
    \begin{align*}
    \frac{W(z)}{W(y)}|Q_{\lambda,\beta}(z,y)|
    \le
    C(1+|z-y|)e^{(\omega-\gamma)|z-y|}\leq C e^{(\bar\mu-\gamma)|z-y|}
    \end{align*}
    The last inequality is from $\omega<\bar\mu$. This proves \eqref{eq:Q-weighted-growth}.

    We now estimate the error kernel.
    By \eqref{eq:E-explicit}, for $x\ne y$,
    \begin{align*}
    |E_{\lambda,\beta}(x,y)|
    \le
    \frac{|U_\beta(x)|}{W(x)}
    \int_{\{s:\,y\text{ lies between }x\text{ and }x-s\}}
    W(x-s)|Q_{\lambda,\beta}(x-s,y)|\,d|\K'|(s).
    \end{align*}
    The definition of $W$ and $0<\gamma<1$ imply $\frac{W(y)}{W(x)}\le C e^{|x-y|}$. With $z=x-s$, whenever $y$ lies between $x$ and $z$, we have $|x-z|=|x-y|+|z-y|.$ Thus, using \eqref{eq:Q-weighted-growth} and
    $\bar\mu-\gamma>1$,
    \begin{align*}
    \begin{aligned}
    \frac{W(z)}{W(x)}|Q_{\lambda,\beta}(z,y)|
    =
    \frac{W(y)}{W(x)}
    \frac{W(z)}{W(y)}|Q_{\lambda,\beta}(z,y)|\le
    C e^{|x-y|}e^{(\bar\mu-\gamma)|z-y|}\le
    C e^{(\bar\mu-\gamma)|x-z|}.
    \end{aligned}
    \end{align*}
    The uniform boundedness of $U_\beta$ therefore gives
    \begin{align*}
    \begin{aligned}
    |E_{\lambda,\beta}(x,y)|\le
    C\int_{\{|s|\ge|x-y|\}}
    e^{(\bar\mu-\gamma)|s|}\,d|\K'|(s)\le
    C e^{-(\sigma_0-\bar\mu+\gamma)|x-y|}
    \int_{\R}
    e^{\sigma_0|s|}\,d|\K'|(s).
    \end{aligned}
    \end{align*}
    The final integral is finite by \eqref{kernel-exp-moment}.
    Hence, define $\theta_0$ by
    \begin{align*}
    \theta_0:=\sigma_0-\bar\mu+\gamma>0
    \end{align*}
    proves the claim. Without loss of generality, let $E_{\lambda,\beta}(y,y)=0$, since the value at a single point does not effect the integral operator.
    \end{proof}
    We now use the error kernel $E_{\lambda,\beta}$ and the
    parametrix to find the
    resolvent of $\L_\beta$. We will work in a polynomially weighted space. For an integer $k\geq 0$, $1\le p\le\infty$, and $q\in\R$, define
    \begin{equation}
    \label{eq:polynomial-weighted-spaces}
    \begin{aligned}
    \mathcal W_q^{k,p}(\R)
    &:= \left\{
    u\in W_{\mathrm{loc}}^{k,p}(\R;\mathbb C):
    (1+|x|)^q\partial_x^j u\in L^p(\R),\quad 0\le j\le k
    \right\},\\
    \|u\|_{\mathcal W_q^{k,p}}
    &:= \sum_{j=0}^k\norm{(1+|x|)^q\partial_x^j u}_{L^p}.
    \end{aligned}
    \end{equation}
    We realise $\L_\beta$ on $\mathcal W_1^{0,1}$ with domain
    $\mathcal W_1^{2,1}$.
    Let $\G^{\app}_{\lambda,\beta}$ and
    $\E_{\lambda,\beta}$ denote the integral operators
    \begin{align*}
    (\G^{\app}_{\lambda,\beta}f)(x)
    :=
    \int_{\R}
    G^{\app}_{\lambda,\beta}(x,y)f(y)\,dy,
    \qquad
    (\E_{\lambda,\beta}f)(x)
    :=
    \int_{\R}
    E_{\lambda,\beta}(x,y)f(y)\,dy.
    \end{align*}
    The identity \eqref{eq:Gapp-error-identity} gives
    \begin{equation}
    \label{eq:parametrix-operator-identity}
    (\lambda-\L_\beta)
    \G^{\app}_{\lambda,\beta}
    =
    I+\beta\E_{\lambda,\beta}.
    \end{equation}
    For sufficiently small $|\beta|$, the next proposition will show that
    $I+\beta\E_{\lambda,\beta}$ is invertible on
    $\mathcal W_1^{0,1}$ using a Neumann series argument. We then define
    \begin{equation*}
    \G_{\lambda,\beta}
    :=
    \G^{\app}_{\lambda,\beta}
    (I+\beta\E_{\lambda,\beta})^{-1}.
    \end{equation*}
    This is our candidate resolvent.

    Next, to describe the corresponding kernel of $\G_{\lambda,\beta}$, define the iterated kernels by
    \begin{align*}
    E_{\lambda,\beta}^{1}(x,y)
    :=
    E_{\lambda,\beta}(x,y),\quad
    E_{\lambda,\beta}^{n+1}(x,y)
    :=
    \int_{\R}
    E_{\lambda,\beta}(x,z)
    E_{\lambda,\beta}^{n}(z,y)\,dz.
    \end{align*} Thus, the kernel of $\G_{\lambda,\beta}$ is
    \begin{equation*}
G_{\lambda,\beta}(x,y)
=
G^{\app}_{\lambda,\beta}(x,y)
+
\sum_{n=1}^{\infty}(-\beta)^n
\int_{\R}
G^{\app}_{\lambda,\beta}(x,z)
E_{\lambda,\beta}^{n}(z,y)\,dz,
\end{equation*}
    The convergence of these expressions and their mapping properties
    are established below. Since the operator $\L_{\beta}$ contains nonlocal parts, the well-definedness of $\G_{\lambda,\beta}$ is non-trivial. We first show that the candidate pointwise Green's function $G_{\lambda,\beta}(x,y)$ and the candidate resolvent operator $\G_{\lambda,\beta}$ are well defined, then show that $\G_{\lambda,\beta}$ is the resolvent.
\begin{proposition}[Low-frequency resolvent estimates]
\label{thm:low-frequency-resolvent}
The realisation
\begin{align*}
\L_\beta:
\mathcal W_1^{2,1}\subset\mathcal W_1^{0,1}
\longrightarrow\mathcal W_1^{0,1}
\end{align*}
is closed and densely defined. Then, after possibly decreasing $M_{\txts}>0$ and $\beta_1>0$, for every $|\beta|\le\beta_1$ The resolvent set satisfies
\begin{align*}
\Omega_{M_{\txts}}\subset\rho(\L_\beta),
\qquad
(\lambda-\L_\beta)^{-1}
=
\G_{\lambda,\beta}
=
\G^{\app}_{\lambda,\beta}
(I+\beta\E_{\lambda,\beta})^{-1}
\end{align*}.
The resolvent kernel has an explicit expression
\begin{equation*}
G_{\lambda,\beta}(x,y)
=
G^{\app}_{\lambda,\beta}(x,y)
+
\sum_{n=1}^{\infty}(-\beta)^n
\int_{\R}
G^{\app}_{\lambda,\beta}(x,z)
E_{\lambda,\beta}^{n}(z,y)\,dz,
\end{equation*}
which satisfies
\begin{equation}
\label{eq:exact-Green-low-frequency-bound}
|\partial_x^jG_{\lambda,\beta}(x,y)|
\leq
C(1+\min\{|x|,|y|\})
e^{-\Real\sqrt\lambda|x-y|},
\quad j=0,1,
\end{equation}
uniformly for $\lambda\in\Omega_{M_{\txts}}$,
$|\beta|\le\beta_1$, and $x,y\in\R$.
For $j=1$, we adopt the convention $\partial_xG_{\lambda,\beta}(y,y)=0$.
\end{proposition}

\begin{proof}
\noindent
\emph{Step 1: Kernel representation.}
By Lemma \ref{lem:error-kernel-estimate} and
$1+|x|\le(1+|y|)(1+|x-y|)$,
\begin{align*}
\norm{\E_{\lambda,\beta}}_{
\L(\mathcal W_1^{0,1},\mathcal W_1^{0,1})}
\le
C_E\int_{\R}(1+|z|)e^{-\theta_0|z|}\,dz.
\end{align*}
Thus, after possibly decreasing $\beta_1$,
the Neumann series for
$(I+\beta\E_{\lambda,\beta})^{-1}$ converges in
operator norm with a norm at most $2$.

Repeated convolution of the error-kernel estimate gives
\begin{align*}
|E_{\lambda,\beta}^{n}(x,y)|
\le
C_E\left(\frac{4C_E}{\theta_0}\right)^{n-1}
e^{-\theta_0|x-y|/2},
\qquad n\ge1.
\end{align*}
Decreasing $\beta_1$ further, we obtain
\begin{equation}
\label{eq:correction-kernel-bound}
\sum_{n=1}^{\infty}
|\beta|^n|E_{\lambda,\beta}^{n}(x,y)|
\le
2C_E|\beta|e^{-\theta_0|x-y|/2}.
\end{equation}
Together with
$|G^{\app}_{\lambda,\beta}(x,z)|\le C(1+|z|)$,
these bounds justify exchanging the sums and integrals
by Tonelli's and Fubini's theorems. Thus, for $f\in\mathcal W_1^{0,1}$
\begin{align*}
\G_{\lambda,\beta}f(x)
&=
\left[
\G_{\lambda,\beta}^{\app}
(I+\beta\E_{\lambda,\beta})^{-1}f
\right](x)=
\left[
\G_{\lambda,\beta}^{\app}
\left(I+\sum_{n=1}^{\infty}
(-\beta)^n\E_{\lambda,\beta}^{\,n}\right)f
\right](x)\\
&=
\int_{\R}
\left[
G^{\app}_{\lambda,\beta}(x,y)
+
\sum_{n=1}^{\infty}(-\beta)^n
\int_{\R}
G^{\app}_{\lambda,\beta}(x,z)
E_{\lambda,\beta}^{n}(z,y)\,dz
\right]f(y)\,dy\\
&=
\int_{\R}G_{\lambda,\beta}(x,y)f(y)\,dy.
\end{align*}

\smallskip
\noindent
\emph{Step 2: Surjectivity and injectivity.}
Fix $\lambda\in\Omega_{M_{\txts}}$.
For $f\in\mathcal W_1^{0,1}$, splitting the integral at $y=x$
and using continuity of $G^{\app}_{\lambda,\beta}$
and its first-derivative jump at $x=y$ gives, almost everywhere,
\begin{align*}
\partial_x
\left(\G^{\app}_{\lambda,\beta}f\right)(x)=
\int_{\R}
\partial_xG^{\app}_{\lambda,\beta}(x,y)f(y)\,dy,\quad
\partial_x^2
\left(\G^{\app}_{\lambda,\beta}f\right)(x)=
-f(x)+
\int_{\R\setminus\{x\}}
\partial_x^2G^{\app}_{\lambda,\beta}(x,y)f(y)\,dy.
\end{align*}
Corollary \ref{cor:fixed-frequency-parametrix} therefore implies
\begin{align*}
\|\G^{\app}_{\lambda,\beta}f\|_{
\mathcal W_1^{2,1}}
\le
C_\lambda\|f\|_{\mathcal W_1^{0,1}}.
\end{align*}
Since $(I+\beta\E_{\lambda,\beta})^{-1}$ is bounded on $\mathcal{W}^{0,1}_1$,
\begin{align*}
\|\G_{\lambda,\beta}f\|_{
\mathcal W_1^{2,1}}
\le
C_\lambda\|(I+\beta\E_{\lambda,\beta})^{-1}f\|_{\mathcal W_1^{0,1}}\le
2C_\lambda\|f\|_{\mathcal W_1^{0,1}}.
\end{align*}
Moreover, the parametrix identity
\eqref{eq:parametrix-operator-identity} gives
\begin{align*}
(\lambda-\L_\beta)\G_{\lambda,\beta}f
=
(I+\beta\E_{\lambda,\beta})
(I+\beta\E_{\lambda,\beta})^{-1}f
=
f.
\end{align*}
This proves surjectivity.

For injectivity, let $u\in\mathcal W_1^{2,1}$ satisfy
$(\lambda-\L_\beta)u=0$.
Since $u,u'$ are bounded and vanish at both ends, $u\in X_{\lambda,1}$. By Lemma \ref{lem:zero-cauchy-data}, one can rewrite $u$ as a linear combination of $\{\phi^-_{\lambda,\beta},\psi^-_{\lambda,\beta}\}$ or $\{\phi^+_{\lambda,\beta},\psi^+_{\lambda,\beta}\}$. Notice $u$ decays at both ends, so $\psi^\pm_{\lambda,\beta}$ must have zero coefficients. Thus, we must have
\begin{align*}
u\in
\text{span}\{\phi^-_{\lambda,\beta}\}
\cap
\text{span}\{\phi^+_{\lambda,\beta}\}
=\{0\}.
\end{align*}
Here, the last equality is from
$\mathcal D_{\lambda,\beta}(x)\ne0$.

Hence $\G_{\lambda,\beta}$ is the bounded inverse
of $\lambda-\L_\beta$.
The existence of this bounded inverse implies closedness,
and the domain is dense because it contains
$C_c^\infty(\R)$.
Therefore $\Omega_{M_{\txts}}\subset\rho(\L_\beta)$.

\smallskip
\noindent
\smallskip
\noindent
\emph{Step 3: Uniform kernel estimates.}
Decrease $M_{\txts}$ so that $\sqrt{M_{\txts}}\le\theta_0/4$.
The continuity of $G^{\app}_{\lambda,\beta}$ across
the diagonal, its first-derivative bound, and
\eqref{eq:correction-kernel-bound} justify differentiating
the correction series in $x$.
Thus, for $j=0,1$,
\begin{align*}
\partial_x^jG_{\lambda,\beta}(x,y)
-
\partial_x^jG^{\app}_{\lambda,\beta}(x,y)
=
\sum_{n=1}^{\infty}(-\beta)^n
\int_{\R}
\partial_x^jG^{\app}_{\lambda,\beta}(x,z)
E_{\lambda,\beta}^{n}(z,y)\,dz,
\end{align*}
where $x\ne y$ when $j=1$. We use $1+\min\{|x|,|z|\}
\le
\left(1+\min\{|x|,|y|\}\right)(1+|z-y|)$ and the triangle inequality
\begin{align*}
e^{-\Real\sqrt\lambda|x-z|}
\le
e^{-\Real\sqrt\lambda|x-y|}
e^{\Real\sqrt\lambda|z-y|}.
\end{align*}
By Proposition \ref{lem:Gapp-six-region} and
\eqref{eq:correction-kernel-bound}, it follows that
\begin{align*}
\begin{aligned}
&\left|
\partial_x^jG_{\lambda,\beta}(x,y)
-
\partial_x^jG^{\app}_{\lambda,\beta}(x,y)
\right|
\\
&\quad\le
\int_{\R}
|\partial_x^jG^{\app}_{\lambda,\beta}(x,z)|
\sum_{n=1}^{\infty}
|\beta|^n|E_{\lambda,\beta}^{n}(z,y)|\,dz
\\
&\quad\le
C|\beta|\int_{\R}
\left(1+\min\{|x|,|z|\}\right)
e^{-\Real\sqrt\lambda|x-z|}
e^{-\theta_0|z-y|/2}\,dz
\\
&\quad\le
C|\beta|
\left(1+\min\{|x|,|y|\}\right)
e^{-\Real\sqrt\lambda|x-y|}
\int_{\R}
(1+|z-y|)
e^{-(\theta_0/2-\Real\sqrt\lambda)|z-y|}\,dz\\
&\quad\le
C|\beta|
\left(1+\min\{|x|,|y|\}\right)
e^{-\Real\sqrt\lambda|x-y|}.
\end{aligned}
\end{align*}
Here we used
$\Real\sqrt\lambda\le\sqrt{M_{\txts}}\le\theta_0/4$, which is independent from $\lambda$ and $\beta$. This proves \eqref{eq:exact-Green-low-frequency-bound}.

For $j=1$, we adopt the convention $\partial_x G_{\lambda,\beta}(y,y)=0$.

Finally, the parametrix and the Neumann series give
$(\lambda-\L_\beta)_xG_{\lambda,\beta}(x,y)=\delta_y$
in distributional sense.
\end{proof}
Now, with the resolvent information, we can prove the $\sqrt{\lambda}$-Lipschitz property.
\begin{corollary}[Lipschitz continuity in $\sqrt\lambda$]
\label{cor:low-frequency-resolvent}
Fix $\delta\in(0,\pi/2)$ and let
\begin{align*}
\Omega_{M_{\txts},\delta}
:=
\{\lambda\in\Omega_{M_{\txts}}:|\arg\lambda|<\pi-\delta\}.
\end{align*}
Under the parameter choices of
Proposition \ref{thm:low-frequency-resolvent}, there exists
$C_\delta>0$ such that
\begin{align*}
\left|
\partial_x^jG_{\lambda_1,\beta}(x,y)
-
\partial_x^jG_{\lambda_2,\beta}(x,y)
\right|
\le
C_\delta|\sqrt{\lambda_1}-\sqrt{\lambda_2}|
(1+|x|)(1+|y|),
\qquad j=0,1,
\end{align*}
for all $\lambda_1,\lambda_2\in\Omega_{M_{\txts},\delta}$,
$|\beta|\le\beta_1$, and $x,y\in\R$.
\end{corollary}

\begin{proof}
It suffices to bound the derivative with respect to
$\sqrt\lambda$.
Fubini's theorem, the kernel bounds, and off-diagonal continuity justify passing the resolvent identity to kernels and differentiating it. By the resolvent differentiation formula
\cite[Chapter IV Proposition 1.3(ii)]{EngelNagel2000} and \eqref{eq:exact-Green-low-frequency-bound}, for $j=0,1$ (with $x\ne y$ when $j=1$),
\begin{align*}
\begin{aligned}
\left|
\pdv{}{\sqrt{\lambda}}
\partial_x^jG_{\lambda,\beta}(x,y)
\right|
&=
2|\sqrt\lambda|
\left|
\int_{\R}
\partial_x^jG_{\lambda,\beta}(x,z)
G_{\lambda,\beta}(z,y)\,dz
\right|
\\
&\le
C|\sqrt\lambda|(1+|x|)(1+|y|)
\int_{\R}
e^{-\Real\sqrt\lambda(|x-z|+|z-y|)}\,dz
\\
&\le
C\frac{|\sqrt\lambda|}{\Real\sqrt\lambda}
(1+|x|)(1+|y|)
\\
&\le
C_\delta(1+|x|)(1+|y|),
\end{aligned}
\end{align*}
where
$\Real\sqrt\lambda\ge\sin(\delta/2)|\sqrt\lambda|$. Finally, notice the set $\Omega_{M_{\txts},\delta}$ under square roots is convex, so we have Lipschitz. For $j=1$, the diagonal case follows from $\partial_x G_{\lambda,\beta}(y,y)=0$.
\end{proof}
Here, we obtain all the properties needed for the low frequency resolvent.
\subsection{Resolvent estimates away from the origin}

We now establish resolvent estimates away from the origin.
Fix $M_{\txts}>0$ as above and $0<\delta<\pi/2$, and define
\begin{align*}
\Sigma_{M_{\txts},\delta}
:=
\left\{
\lambda\in\mathbb C:
|\lambda|\ge M_{\txts},\quad
|\arg\lambda|\le\pi-\delta
\right\}.
\end{align*}
Throughout this subsection, the operators are realised on
$\mathcal W_1^{0,1}$ with domain $\mathcal W_1^{2,1}$.
We first recall the local estimates needed for the
perturbation argument.

\begin{lemma}[Local resolvent away from the origin]
\label{lem:local-resolvent-away-origin}
After possibly increasing $\delta<\pi/2$, the resolvent set of the local operator satisfies
\begin{align*}
\Sigma_{M_{\txts},\delta}\subset\rho(\L_0).
\end{align*}
Moreover, there exist constants $C,\eta_0>0$ such that
\begin{equation*}
|\partial_x^jG_{\lambda,0}(x,y)|
\le Ce^{-\eta_0|x-y|},
\qquad j=0,1,
\end{equation*}
uniformly for $\lambda\in\Sigma_{M_{\txts},\delta}$ and
$x,y\in\R$.
\end{lemma}

\begin{proof}
This follows directly from the construction of the local Green's function
and estimates in \cite[Sections 2--3]{faye2019asymptotic},
with the spatial orientation of the travelling wave solution reversed. The first-derivative estimate follows from the rescaled first-order system in the proof of \cite[Lemma 3.1]{faye2019asymptotic} sufficiently away from the origin. The remaining compact annular spectral region is covered by
continuous dependence and the nonvanishing Wronskian. The exponential bounds of the resolvent kernel give the stated realisation
on $\mathcal W_1^{0,1}$ with domain $\mathcal W_1^{2,1}$.
\end{proof}

\begin{proposition}[Nonlocal resolvent away from the origin]
\label{lem:nonlocal-resolvent-away-origin}
After possibly decreasing $\beta_1>0$,
\begin{align*}
\Sigma_{M_{\txts},\delta}\subset\rho(\L_\beta).
\end{align*}
The resolvent admits a Green kernel satisfying
\begin{equation}
\label{eq:resolvent-away-origin-bound}
|\partial_x^jG_{\lambda,\beta}(x,y)|
\le C(1+|x|)(1+|y|),
\qquad j=0,1,
\end{equation}
uniformly for $\lambda\in\Sigma_{M_{\txts},\delta}$,
$|\beta|\le\beta_1$, and $x,y\in\R$.
For $j=1$, the derivative is understood classically for
$x\ne y$, and we assign
$\partial_xG_{\lambda,\beta}(y,y)=0$.
\end{proposition}

\begin{proof}
Lemma \ref{lem:local-resolvent-away-origin} gives uniform bounds for
$(\lambda-\L_0)^{-1}$ from $\mathcal W_1^{0,1}$ into both
$\mathcal W_1^{0,1}$ and $W^{1,\infty}$. Moreover,
$W(x-z)/W(x)\le Ce^{|z|}$ and \eqref{kernel-exp-moment} give
\begin{align*}
  \norm{(\L_\beta-\L_0)f}_{\mathcal W_1^{0,1}}
  \le C|\beta|\norm{f}_{\mathcal W_1^{0,1}}.
\end{align*}
After decreasing $\beta_1$ independently from $\lambda$, the Neumann
series gives
\begin{align*}
  (\lambda-\L_\beta)^{-1}
  =(\lambda-\L_0)^{-1}
   [I-(\L_\beta-\L_0)(\lambda-\L_0)^{-1}]^{-1}
\end{align*}
throughout $\Sigma_{M_{\txts},\delta}$, with a uniform bound from
$\mathcal W_1^{0,1}$ to $W^{1,\infty}$.

By Lemma \ref{lem:local-resolvent-away-origin},
$\norm{G_{\lambda,0}(\cdot,y)}_{\mathcal W_1^{0,1}}\le C(1+|y|)$.
This allows us to integrate against $f\in\mathcal W_1^{0,1}$,
so the resolvent identity gives
\begin{align*}
  G_{\lambda,\beta}(\cdot,y)
  =G_{\lambda,0}(\cdot,y)
   +(\lambda-\L_\beta)^{-1}(\L_\beta-\L_0)G_{\lambda,0}(\cdot,y).
\end{align*}
The correction term $(\lambda-\L_\beta)^{-1}(\L_\beta-\L_0)G_{\lambda,0}(\cdot,y)\in \mathcal W_1^{2,1}\subset C^1$, and
\begin{align*}
  \norm{(\lambda-\L_\beta)^{-1}(\L_\beta-\L_0)G_{\lambda,0}(\cdot,y)}_{W^{1,\infty}}
  &\le C\|(\L_\beta-\L_0)G_{\lambda,0}(\cdot,y)\|_{\mathcal W_1^{0,1}}\\
  &\le C|\beta|(1+|y|).
\end{align*}
Adding this estimate with the bound $\partial_x^jG_{\lambda,0}(x,y)$ in
Lemma \ref{lem:local-resolvent-away-origin} gives
\eqref{eq:resolvent-away-origin-bound}.
\end{proof}
\section{Temporal Green's function and semigroup estimates}
\label{sec:temporal-Green-function}

We first derive the long-time temporal Green's function estimates using the
resolvent bounds in Section 5. Then, we establish short-time smoothing
and combine the two estimates into a semigroup estimate which will be used in the nonlinear argument later. Throughout this section, the parameters are chosen as in Section 5,
and all constants are uniform for $|\beta|\le\beta_1$. For intersections of normed spaces, we use the sum of the individual norms.

The realisation of $\L_\beta$ on $\mathcal W_1^{0,1}$ with
domain $\mathcal W_1^{2,1}$ generates an analytic semigroup by bounded perturbation of the analytic semigroup generator $\L_0$; see \cite[Chapter III Theorem 2.10]{EngelNagel2000}. We denote the temporal Green's function by $G_\beta(t,x,y)$, so the semigroup operator $e^{t\L_\beta}$ satisfies
\begin{align}
    \label{eq:inverse contour integral definition}
    (e^{t\L_\beta}f)(x)
=\int_{\R}G_\beta(t,x,y)f(y)\,dy,
\end{align}
for all $f\in\mathcal W_1^{0,1}$. We begin with the long-time estimates of the temporal Green's function.
\begin{lemma}[Long-time Green's function estimates]
\label{lem:temporal-Green-long-time}
There exists a constant $C>0$ such that, for $j=0,1$,
\begin{equation}
\label{eq:temporal-Green-long-time}
|\partial_x^jG_\beta(t,x,y)|
\le Ct^{-3/2}(1+|x|)(1+|y|),
\qquad t\ge1,
\end{equation}
uniformly for $|\beta|\le\beta_1$ and $x,y\in\R$. For $j=1$, the derivative is understood classically for
$x\ne y$, and we adopt the convention
$\partial_xG_\beta(t,y,y)=0$.
\end{lemma}
\begin{proof}
In this proof, we use the inverse Laplace transform along an
appropriate contour. Fix $\pi/2<\theta<\pi-\delta$.
For $\epsilon>0$, define
\begin{align*}
\Gamma_\epsilon
:=
\{\epsilon+re^{-i\theta}:r\ge0\}
\cup
\{\epsilon+re^{i\theta}:r\ge0\}.
\end{align*}
Thus, $\Gamma_\epsilon$ is a V-shaped contour opening to the
left, with its two rays making angles $\pm\theta$ with the
positive real axis. The vertex of the V is at $\epsilon$ on the real
axis. We will move the vertex toward the origin by letting
$\epsilon\to 0$.
The lower ray is traversed from infinity toward the vertex,
and the upper ray is traversed from the vertex toward infinity.
Since
\begin{align*}
|\arg(\epsilon+re^{\pm i\theta})|
\le\theta<\pi-\delta,
\end{align*}
the low-frequency and away-from-zero resolvent
results imply that
$\Gamma_\epsilon\subset\rho(\L_\beta)$.

The inverse Laplace transform gives
\begin{equation}
\label{eq:temporal-Green-inversion}
\partial_x^jG_\beta(t,x,y)
=
\frac{1}{2\pi i}
\int_{\Gamma_\epsilon}
e^{\lambda t}\partial_x^jG_{\lambda,\beta}(x,y)\,d\lambda,
\qquad j=0,1,
\end{equation}
initially for $j=0$.
The estimates
\eqref{eq:exact-Green-low-frequency-bound} and
\eqref{eq:resolvent-away-origin-bound}, together with
$|e^{(\epsilon+re^{\pm i\theta})t}|
\le e^t e^{rt\cos\theta}$ for $0<\epsilon\le1$,
provide an integrable bound locally uniform in $x$.
Hence, dominated convergence justifies differentiation
under the integral for $x\ne y$.

By Corollary \ref{cor:low-frequency-resolvent}, Lipschitz continuity in $\sqrt{\lambda}$ ensures that the limits
\begin{align*}
\partial_x^jG_{0,\beta}(x,y)
:=
\lim_{{\lambda\to0,\,
\lambda\in\Omega_{M_{\txts},\delta}}}
\partial_x^jG_{\lambda,\beta}(x,y),
\qquad j=0,1,
\end{align*}
exist pointwise in $x,y$. The low-frequency bound \eqref{eq:exact-Green-low-frequency-bound} shows that $|\partial_x^jG_{0,\beta}(x,y)|
\leq C\left(1+\min\{|x|,|y|\}\right).$ Thus, we can let $\epsilon\to 0$
in \eqref{eq:temporal-Green-inversion} by dominated convergence:
\begin{equation}
\label{eq:temporal-Green-fixed-contour}
\partial_x^jG_\beta(t,x,y)
=
\frac{1}{2\pi i}
\int_{\Gamma_0}
e^{\lambda t}\partial_x^jG_{\lambda,\beta}(x,y)\,d\lambda.
\end{equation}
Here $\Gamma_0$ is the V-shaped contour with vertex
at the origin. Next, we estimate this integral.

The contour integral of the zero-frequency
term is absolutely convergent for each fixed $x,y$:
\begin{align*}
\begin{aligned}
\int_{\Gamma_0}
\left|
e^{\lambda t}\partial_x^jG_{0,\beta}(x,y)
\right|\,|d\lambda|=
2|\partial_x^jG_{0,\beta}(x,y)|
\int_0^\infty e^{rt\cos\theta}\,dr<\infty.
\end{aligned}
\end{align*}
Thus, the fact $\int_{\Gamma_0}e^{\lambda t}\,d\lambda
=1/t-1/t=0$ shows that \begin{align*}
    \frac{1}{2\pi i}
\int_{\Gamma_0}e^{\lambda t}
\partial_x^jG_{0,\beta}(x,y)\,d\lambda=0.
\end{align*}
We may therefore subtract the zero-frequency term from
\eqref{eq:temporal-Green-fixed-contour} to obtain
\begin{align*}
\partial_x^jG_\beta(t,x,y)
=
\frac{1}{2\pi i}
\int_{\Gamma_0}e^{\lambda t}
\left[
\partial_x^jG_{\lambda,\beta}(x,y)
-
\partial_x^jG_{0,\beta}(x,y)
\right]\,d\lambda.
\end{align*}
Corollary \ref{cor:low-frequency-resolvent} gives
\begin{equation}
\label{eq:resolvent-zero-frequency-difference}
\left|
\partial_x^jG_{\lambda,\beta}(x,y)
-
\partial_x^jG_{0,\beta}(x,y)
\right|
\le
C|\lambda|^{1/2}(1+|x|)(1+|y|),
\qquad
\lambda\in\Omega_{M_{\txts},\delta}.
\end{equation}
For $0<r<M_{\txts}$, we use
\eqref{eq:resolvent-zero-frequency-difference}.
For $r\ge M_{\txts}$,
\eqref{eq:resolvent-away-origin-bound} and the bound on
$\partial_x^jG_{0,\beta}$ give
\begin{align*}
\left|
\partial_x^jG_{re^{\pm i\theta},\beta}(x,y)
-
\partial_x^jG_{0,\beta}(x,y)
\right|
\le C(1+|x|)(1+|y|).
\end{align*}
Consequently, for $t\ge1$,
\begin{align*}
\begin{aligned}
|\partial_x^jG_\beta(t,x,y)|
&\le
C(1+|x|)(1+|y|)
\left(
\int_0^{M_{\txts}}e^{rt\cos\theta}r^{1/2}\,dr
+
\int_{M_{\txts}}^\infty e^{rt\cos\theta}\,dr
\right)\\
&\le
C(1+|x|)(1+|y|)
\left(
t^{-3/2}+\frac{e^{M_{\txts}t\cos\theta}}{t}
\right)\\
&\le
Ct^{-3/2}(1+|x|)(1+|y|),
\end{aligned}
\end{align*}
where the first integral is estimated by the change of
variables $s=rt$.
This proves \eqref{eq:temporal-Green-long-time}. All constants are uniform for $|\beta|\le\beta_1$.

For $j=1$, the identities and estimates also hold at $x=y$
under our diagonal conventions.
For each fixed $x$, the value of the spatial derivative kernel at $y=x$ does not affect its integral against $f(y)$ in \eqref{eq:inverse contour integral definition}. Thus, these conventions leave the subsequent semigroup
estimates unchanged.
\end{proof}

\begin{lemma}[Short-time smoothing]
\label{lem:Green-short-time-smoothing}
There exists a constant $C>0$ such that, for every $|\beta|\le\beta_1$
and $f\in\mathcal W_1^{0,1}\cap\mathcal W_{-1}^{0,\infty}$,
\begin{equation}
\label{eq:short-time-weighted-smoothing}
  \|e^{t\L_\beta}f\|_{\mathcal W_{-1}^{0,\infty}}
  +\sqrt t\,\|\partial_x e^{t\L_\beta}f\|_{\mathcal W_{-1}^{0,\infty}}
  \le C\|f\|_{\mathcal W_{-1}^{0,\infty}},
  \qquad 0<t\le1.
\end{equation}
\end{lemma}

\begin{proof}
This is a standard result by perturbing a parabolic operator. Since $\L_\beta$ generates an analytic semigroup on $\mathcal W_1^{0,1}$, we only need to show the estimate. Since $(1+|y|)/(1+|x|)\le 1+|x-y|$, the standard short-time Gaussian bounds for the heat kernel of $\mathcal L_0$ and its first spatial derivative yield.
\begin{align}
\label{eq: new parabolic smoothing}
    \|\partial_x^j e^{t\L_0}f\|_{\mathcal W_{-1}^{0,\infty}}
  \le Ct^{-j/2}\|f\|_{\mathcal W_{-1}^{0,\infty}},
  \qquad j=0,1,\quad 0<t\le1.
\end{align}
Next, notice that
\begin{align}
\label{eq: new error term esitmate}
    \|(\L_\beta-\L_0)f\|_{\mathcal W_{-1}^{0,\infty}}
  \le C|\beta|\,\|f\|_{\mathcal W_{-1}^{0,\infty}}
      \int_{\R} e^{|z|}(1+|z|)\,d|\K'|(z)
  \le C|\beta|\,\|f\|_{\mathcal W_{-1}^{0,\infty}}.
\end{align}
Duhamel's formula gives
\begin{align*}
    e^{t\L_\beta}f
  = e^{t\L_0}f
    + \int_0^t e^{(t-s)\L_0}
      (\L_\beta-\L_0)e^{s\L_\beta}f\,ds.
\end{align*}
Iterating Duhamel's formula gives the expansion
\begin{align*}
  e^{t\L_\beta}f
  =& e^{t\L_0}f
    + \int_0^t e^{(t-s_1)\L_0}
      (\L_\beta-\L_0)e^{s_1\L_0}f\,ds_1 \\
   &+ \int_0^t\int_0^{s_2}
      e^{(t-s_2)\L_0}(\L_\beta-\L_0)
      e^{(s_2-s_1)\L_0}(\L_\beta-\L_0)
      e^{s_1\L_0}f\,ds_1\,ds_2
    + \cdots .
\end{align*}
Next, we estimate this series. By \eqref{eq: new parabolic smoothing}, \eqref{eq: new error term esitmate} and $0<t\le1$, the $\mathcal W_{-1}^{0,\infty}$ norm of each term in this series is bounded by
\begin{align*}
    C(C|\beta|)^n\|f\|_{\mathcal W_{-1}^{0,\infty}}
  \int_{0<s_1<\cdots<s_n<t} ds_1\cdots ds_n
  = C\frac{(C|\beta|t)^n}{n!}\|f\|_{\mathcal W_{-1}^{0,\infty}}.
\end{align*}
Taking the summation gives convergence and
\begin{align*}
    \|e^{t\L_\beta}f\|_{\mathcal W_{-1}^{0,\infty}}
  \le Ce^{C|\beta|t}\|f\|_{\mathcal W_{-1}^{0,\infty}}
  \le C\|f\|_{\mathcal W_{-1}^{0,\infty}},
  \qquad 0<t\le1,\quad |\beta|\le\beta_1.
\end{align*}
Differentiating Duhamel's formula in $x$ gives
\begin{align*}
    \partial_x e^{t\L_\beta}f
  = \partial_x e^{t\L_0}f
    + \int_0^t \partial_x e^{(t-s)\L_0}
      (\L_\beta-\L_0)e^{s\L_\beta}f\,ds.
\end{align*}
Applying \eqref{eq: new parabolic smoothing} for $j=1$, we find
\begin{align*}
  \|\partial_x e^{t\L_\beta}f\|_{\mathcal W_{-1}^{0,\infty}}
  &\le Ct^{-1/2}\|f\|_{\mathcal W_{-1}^{0,\infty}}
    + C|\beta|\int_0^t
      \frac{\|e^{s\L_\beta}f\|_{\mathcal W_{-1}^{0,\infty}}}
           {\sqrt{t-s}}\,ds \\
  &\le C\bigl(t^{-1/2}+|\beta|\sqrt t\bigr)
       \|f\|_{\mathcal W_{-1}^{0,\infty}}
   \le Ct^{-1/2}\|f\|_{\mathcal W_{-1}^{0,\infty}},
   \qquad 0<t\le1.
\end{align*}
This proves \eqref{eq:short-time-weighted-smoothing}.
\end{proof}

\begin{proposition}[Semigroup estimates]
\label{lem:Green-operator-stability}
There exists a constant $C>0$ such that for every $|\beta|\le\beta_1$, $t>0$ and $f\in\mathcal W_1^{1,1}$,
\begin{equation}
\label{eq:Green-initial-data-estimate}
\|e^{t\L_\beta}f\|_{\mathcal W_{-1}^{0,\infty}}
+\sqrt{\frac{t}{1+t}}\,
\|\partial_xe^{t\L_\beta}f\|_{\mathcal W_{-1}^{0,\infty}}
\le\frac{C}{(1+t)^{3/2}}\|f\|_{\mathcal W_1^{1,1}}.
\end{equation}
For every $f\in\mathcal W_1^{0,1}\cap\mathcal W_{-1}^{0,\infty}$,
\begin{equation}
\label{eq:Green-forcing-estimate}
\|e^{t\L_\beta}f\|_{\mathcal W_{-1}^{0,\infty}}
+\|\partial_xe^{t\L_\beta}f\|_{\mathcal W_{-1}^{0,\infty}}
\le\frac{C}{\sqrt t(1+t)}
\|f\|_{\mathcal W_1^{0,1}\cap\mathcal W_{-1}^{0,\infty}}.
\end{equation}
\end{proposition}

\begin{proof}
For $0<t\le1$, apply Lemma \ref{lem:Green-short-time-smoothing} and
the embedding
\begin{align*}
\|f\|_{\mathcal W_{-1}^{0,\infty}}\le\|f\|_{L^\infty}
\le C\|f\|_{\mathcal W_1^{1,1}}.
\end{align*}
For $t\ge1$, Lemma \ref{lem:temporal-Green-long-time} gives
\begin{align*}
\sum_{j=0,1}|\partial_x^je^{t\L_\beta}f(x)|
\le Ct^{-3/2}(1+|x|)
\int_{\R}(1+|y|)|f(y)|\,dy.
\end{align*}
Dividing by $1+|x|$ and taking the supremum completes the proof.
\end{proof}

\section{Nonlinear stability}
\label{sec:nonlinear-stability}
In this section, we give nonlinear stability proof, Theorem \ref{thm:main-stability}.
\begin{proof}[Proof of Theorem \ref{thm:main-stability}]
By definition $p_0=(u_0-U_\beta)/W$ and $p_0'=\frac{u_0'-U_\beta'}{W}-\frac{W'}{W}p_0$. The assumption on the initial data gives\begin{align*}
    \|p_0\|_{\mathcal W_1^{1,1}}
    \le \bigl(1+\|W'/W\|_{L^\infty}\bigr)E_0.
\end{align*}
Next, let $\Theta$ be the Banach space of functions
$p(x,t)$ such that $p(x,t)$ and $p_x(x,t)$ are continuous on $(0,\infty)\times\R$
and
\begin{align*}
    \|p\|_\Theta
    :=\sup_{t>0}
    \left\{
        (1+t)^{3/2}\|p(t)\|_{\mathcal W_{-1}^{0,\infty}}
        +\sqrt t(1+t)\|p_x(t)\|_{\mathcal W_{-1}^{0,\infty}}
    \right\}<\infty.
\end{align*}
Define $\Phi$ by
\begin{equation}
\label{eq:nonlinear-Duhamel-expanded}
\begin{aligned}
(\Phi p)(t)
=&e^{t\L_\beta}p_0
+\int_0^t e^{(t-s)\L_\beta}
\Bigl[
    -2(U_\beta-U_0)p
    +\beta(\K*U_\beta)p_x \\
&
    +\beta\left(\K*U_\beta'
          +\frac{W'}{W}(\K*U_\beta)\right)p
    +\beta\frac{U_\beta'}{W}\bigl(\K*(Wp)\bigr) \\
&
    +\beta p_x\bigl(\K*(Wp)\bigr)
    +\beta\frac{W'}{W}p\bigl(\K*(Wp)\bigr)
    +\beta p\bigl(\K'*(Wp)\bigr)-Wp^2
\Bigr]\,ds,
\end{aligned}
\end{equation}
where $p$ and $p_x$ in the integral are evaluated at time $s$. Then, the fixed point $p(t)=(\Phi p)(t)$ is a mild solution to \eqref{eq:principal-decomposition}. We will find this fixed point in $\Theta$ using Banach's fixed point theorem. We will follow a standard 3 step approach: First show $\Phi$ maps a small ball into itself. Then, show $\Phi$ is a contraction. Finally, conclude the mild solution is a classical solution.
\paragraph{Step 1. The map $\Phi$ preserves a small ball in $\Theta$.}
Let $p\in\Theta$. We first estimate Duhamel terms in \eqref{eq:nonlinear-Duhamel-expanded}. The weight ratio
$W(x-z)/W(x)\le Ce^{|z|}$ and \eqref{kernel-exp-moment} give
\begin{align*}
    |\K*(Wp)(x)|+|\K'*(Wp)(x)|
    \le CW(x)(1+|x|)\|p\|_{\mathcal W_{-1}^{0,\infty}}.
\end{align*}
By oddness of $\K$ and Lemma \ref{ass:profiles}, we also have
\begin{align*}
    |\K*U_\beta(x)|+|\K*U_\beta'(x)|+|U_\beta'(x)|
    \le Ce^{-a|x|}.
\end{align*}
Thus, the call the linear terms are bounded by
\begin{align*}
   \norm{-2(U_\beta-U_0)p
    +\beta(\K*U_\beta)p_x+\beta\left(\K*U_\beta'
          +\frac{W'}{W}(\K*U_\beta)\right)p
    +\beta\frac{U_\beta'}{W}\bigl(\K*(Wp)\bigr)}_{\mathcal W_1^{0,1}\cap\mathcal W_{-1}^{0,\infty}}\\ \leq
    C\left(
        |\beta|+\|e^{a|\cdot|}(U_\beta-U_0)\|_{L^\infty}
    \right)
    \left(
        \|p\|_{\mathcal W_{-1}^{0,\infty}}
        +\|p_x\|_{\mathcal W_{-1}^{0,\infty}}
    \right).
\end{align*}
For the quadratic terms, the convolution bound leaves a factor of
$W$. For example,
\begin{align*}
    \|p_x(\K*(Wp))\|_{\mathcal W_1^{0,1}\cap\mathcal W_{-1}^{0,\infty}}
    \le C\|p_x\|_{\mathcal W_{-1}^{0,\infty}}
         \|p\|_{\mathcal W_{-1}^{0,\infty}},
\end{align*}
since $\int_{\R}W(x)(1+|x|)^3\,dx<\infty$ and
$\sup_x W(x)(1+|x|)<\infty$. The rest of quadratic terms are
bounded in $\mathcal W_1^{0,1}\cap\mathcal W_{-1}^{0,\infty}$ by $C\|p\|_{\mathcal W_{-1}^{0,\infty}}^2$.

By the definition of $\Theta$,
\begin{align*}
    \norm{p(s)}_{\mathcal W_{-1}^{0,\infty}}
    \le \frac{\norm{p}_\Theta}{(1+s)^{3/2}},
    \quad
    \norm{p_x(s)}_{\mathcal W_{-1}^{0,\infty}}
    \le \frac{\norm{p}_\Theta}{\sqrt{s}(1+s)}.
\end{align*}
Since $(1+s)^{-3/2}\le [\sqrt{s}(1+s)]^{-1}$, all the linear terms and quadratic terms in \eqref{eq:nonlinear-Duhamel-expanded} are bounded in
$\mathcal W_1^{0,1}\cap\mathcal W_{-1}^{0,\infty}$ by
\begin{equation}
\label{eq:bootstrap-forcing-bound}
    \frac{C}{\sqrt{s}(1+s)}
    \left(
        |\beta|+\norm{e^{a|\cdot|}(U_\beta-U_0)}_{L^\infty}
        +\norm{p}_\Theta
    \right)\norm{p}_\Theta.
\end{equation}

For the initial term, Lemma \ref{lem:Green-short-time-smoothing}
for $0<t\le1$ and \eqref{eq:Green-forcing-estimate} for $t\ge1$,
together with the bound on $\|p_0\|_{\mathcal W_1^{1,1}}$, give
\begin{align}
    \label{eq: new first control}
    (1+t)^{3/2}\norm{e^{t\L_\beta}p_0}_{\mathcal W_{-1}^{0,\infty}}
    +\sqrt t(1+t)
      \norm{\partial_x e^{t\L_\beta}p_0}_{\mathcal W_{-1}^{0,\infty}}
    \le C_0E_0 .
\end{align}
For the Duhammel's term, applying \eqref{eq:Green-forcing-estimate}
and \eqref{eq:bootstrap-forcing-bound}:
\begin{equation}
\label{eq:nonlinear-time-convolution}
    \int_0^t
    \frac{ds}{\sqrt{t-s}(1+t-s)\sqrt{s}(1+s)}
    =\frac{2\pi}{(t+2)\sqrt{1+t}}
    \le \frac{C}{(1+t)^{3/2}}.
\end{equation}
Since $\sqrt t(1+t)\le(1+t)^{3/2}$, this controls \eqref{eq: new first control} in $\Theta$:
\begin{equation}
\label{eq:nonlinear-map-bound}
    \norm{\Phi p}_\Theta
    \le C_0E_0+
    C\left(
        |\beta|+\norm{e^{a|\cdot|}(U_\beta-U_0)}_{L^\infty}
        +\norm{p}_\Theta
    \right)\norm{p}_\Theta.
\end{equation}

By Lemma \ref{ass:profiles}, after possibly shrinking $\beta_1$ and choose
$\varepsilon>0$ so that
\begin{align*}
    C\left(
        |\beta|+\|e^{a|\cdot|}(U_\beta-U_0)\|_{L^\infty}
        +2C_0\varepsilon
    \right)\le\frac12
    \qquad\text{for }|\beta|\le\beta_1.
\end{align*}
If $E_0\le\varepsilon$ and $\norm{p}_\Theta\le2C_0E_0$, then
\eqref{eq:nonlinear-map-bound} gives
\begin{align*}
    \|\Phi p\|_\Theta
    \le C_0E_0+\tfrac12\|p\|_\Theta
    \le 2C_0E_0.
\end{align*}
Hence $\Phi$ maps the ball $\norm{p}_{\Theta}\leq 2C_0E_0$ into itself. $\Phi p,\partial_x\Phi p$ is continuous since $e^{\L_\beta t}$ an analytic semigroup.

\paragraph{Step 2. The map $\Phi$ is a contraction on this ball.}
For any input $p,q\in\Theta$, $\Phi p-\Phi q$ does not have any initial value terms. The linear terms in \eqref{eq:nonlinear-Duhamel-expanded} is obtained by replacing
$p$ by $p-q$, so the linear estimate in Step 1 applies directly.

For the quadratic term containing a spatial derivative, we write
\begin{align*}
    p_x(\K*(Wp))-q_x(\K*(Wq))
    =(p_x-q_x)(\K*(Wp))+q_x(\K*(W(p-q))).
\end{align*}
The convolution estimate in Step 1 gives
\begin{align*}
    &\|p_x(\K*(Wp))-q_x(\K*(Wq))\|
        _{\mathcal W_1^{0,1}\cap\mathcal W_{-1}^{0,\infty}}\le C\left(
        \|p_x-q_x\|_{\mathcal W_{-1}^{0,\infty}}
        \|p\|_{\mathcal W_{-1}^{0,\infty}}
        +\|q_x\|_{\mathcal W_{-1}^{0,\infty}}
        \|p-q\|_{\mathcal W_{-1}^{0,\infty}}
    \right).
\end{align*}
For $p(\K*(Wp))$ and $p(\K'*(Wp))$, the same expansion gives the same estimate with $p_x,q_x$ replaced by $p,q$. For the
last term $p^2$ we use $W(p^2-q^2)=W(p+q)(p-q)$. Then, the
difference of the Duhammel's term at each $s$ is bounded in
$\mathcal W_1^{0,1}\cap\mathcal W_{-1}^{0,\infty}$ by
\begin{align*}
    \frac{C}{\sqrt{s}(1+s)}
    \left(
        |\beta|+\norm{e^{a|\cdot|}(U_\beta-U_0)}_{L^\infty}
        +\norm{p}_\Theta+\norm{q}_\Theta
    \right)\norm{p-q}_\Theta.
\end{align*}
By \eqref{eq:Green-forcing-estimate} and \eqref{eq:nonlinear-time-convolution}, we obtain
\begin{align*}
    \norm{\Phi p-\Phi q}_\Theta
    \le C\left(
        |\beta|+\norm{e^{a|\cdot|}(U_\beta-U_0)}_{L^\infty}
        +\norm{p}_\Theta+\norm{q}_\Theta
    \right)\norm{p-q}_\Theta.
\end{align*}
On the ball $\norm{p}_{\Theta}\leq 2C_0E_0$, $\norm{p}_\Theta+\norm{q}_\Theta\le4C_0E_0$.
After decreasing $\beta_1$ and $\varepsilon$ if necessary, we have
\begin{align*}
    \norm{\Phi p-\Phi q}_\Theta\le\tfrac12\norm{p-q}_\Theta.
\end{align*}
Banach's fixed point theorem gives a unique fixed point \eqref{eq:nonlinear-Duhamel-expanded} for all $t>0$, and
\begin{equation}
\label{eq:Theta-bound}
    \norm{p}_\Theta\le 2C_0E_0.
\end{equation}
\paragraph{Step 3. The fixed point gives a global classical solution.} The semigroup $e^{t\mathcal L_\beta}p_0\to p_0$ in $\mathcal W_1^{0,1}$ and the Duhamel term tends to zero as $t\to 0$, so the fixed point $p$ in \eqref{eq:nonlinear-Duhamel-expanded} has initial value $p_0$. Thus, the fixed point \eqref{eq:nonlinear-Duhamel-expanded} is indeed a mild solution to \eqref{weighted equation} with initial value $p_0$. Then, $u=U_\beta+Wp$ is a global mild solution of \eqref{mother eq} with initial value $u_0$ and is classical for $t>0$ by standard
parabolic smoothing.

Finally, dividing \eqref{eq:Theta-bound} by $(1+t)^{3/2}$ in the
definition of $\Theta$ gives
\begin{align*}
    \|p(t)\|_{\mathcal W_{-1}^{0,\infty}}
    +\sqrt{\frac{t}{1+t}}\,
      \|p_x(t)\|_{\mathcal W_{-1}^{0,\infty}}
    \le \frac{2C_0E_0}{(1+t)^{3/2}}.
\end{align*}
Convert it back to the physical variable
\begin{align*}
    \frac{u-U_\beta}{W}=p,
    \qquad
    \frac{u_x-U_\beta'}{W}=p_x+\frac{W'}{W}p.
\end{align*}
Since $W'/W$ is bounded this gives \eqref{eq:physical-perturbation-decay}. The estimate
\eqref{eq: unweighted decay} follows from
$\sup_x(1+|x|)W(x)<\infty$.
\end{proof}
\section*{Acknowledgements}
The authors thank Mark A. Lewis for suggesting both the problem and the model studied in this paper. They also thank Takafumi Akahori, Kenji Nakanishi, Nobu Nishimoto, and Kevin Zumbrun for their helpful comments and suggestions. The authors gratefully acknowledge the hospitality of the Fields Institute, where part of this work was carried out. S.I.and Z.Y. are partially supported by NSERC grant No. 371637-2025
\appendix
\section{Appendix}
\label{appendix}
\begin{proof}[Proof of Lemma \ref{ass:profiles}]
The proof use the same method in \cite{LIY2024, Yue_2024a}. Let $U_0$ be the Fisher-KPP profile with $U_0(0)=1/2$. For $a>0$ sufficiently small, define
\begin{align*}
    C_a^j
    :=\left\{v\in C^j(\R):
    \sum_{k=0}^j\|e^{a|\cdot|}v^{(k)}\|_{L^\infty}<\infty
    \right\}.
\end{align*}
We look for a profile of the form $U_\beta=U_0+V_\beta$, with
$V_\beta\in C_a^2$ and $V_\beta(0)=0$. From \eqref{eq:TW-profile}, we obtain the equation for $V_\beta$
\begin{align*}
    V_\beta''-2V_\beta'+(1-2U_0)V_\beta
    =V_\beta^2
    -\beta\partial_x\left[
        \bigl(\K*(U_0+V_\beta)\bigr)(U_0+V_\beta)
    \right].
\end{align*}
The \eqref{kernel-exp-moment} shows that taking 
convolution with $\K$ is a bounded from $C_a^2$ to $C_a^0$. Since $U_0$ is
bounded and $U_0'\in C_a^0$, expanding the derivative in the last
term shows that the right-hand side is a Frechet differentiable map
$(\beta,V_\beta)\in \R\times C_a^2$ into $C_a^0$.

At $(\beta,V_\beta)=(0,0)$, the linearisation in $V_\beta$ is
\begin{align}
    \label{eq:new app local operator}
    \partial_x^2-2\partial_x+1-2U_0.
\end{align}
Its spatial roots are $1,1$ at $-\infty$ and $1\pm\sqrt{2}$ at
$+\infty$. Thus, for $0<a<\sqrt{2}-1$, the Fredholm index on
$C_a^2\to C_a^0$ is $2-1=1$ by
\cite[Theorems 3.2--3.3]{Sandstede2002}. The kernel of this operator is
$\operatorname{span}\{U_0'\}$. Since $U_0'(0)>0$, if we restrict the domain to $\{v\in C_a^2:v(0)=0\}$, then \eqref{eq:new app local operator} is an isomorphism onto $C_a^0$.

The implicit function theorem shows that there exists $V_\beta\in C_a^2$ continuous with respect to $\beta$ and $V_\beta(0)=0$. In addition, $U_\beta=U_0+V_\beta$ solves \eqref{eq:TW-profile} and satisfies $U_\beta(0)=1/2$. This proves the exponential decay of $U_\beta-H$ and $U_\beta'$ for all $|\beta|\le\beta_*$. The continuity estimate
\eqref{continuous dependency of TW profile with exponential decay}
follows from the continuity of $\beta\mapsto V_\beta$ in $C_a^2$.

Next, we prove positivity. Let $v_\beta(x)=e^{-x}U_\beta(x)$.
From \eqref{eq:TW-profile}, we obtain
\begin{align*}
    v_\beta''
    =
    \left[U_\beta-\beta(\K*U_\beta+\K*U_\beta')\right]v_\beta
    -\beta(\K*U_\beta)v_\beta'.
\end{align*}
The exponential bound and \eqref{kernel-exp-moment} show that
both coefficients on the right-hand side are bounded by $Ce^{ax}$
for $x\le0$, uniformly for small $|\beta|$. Thus, for $x\le0$,
\begin{align*}
    \frac{d}{dx}\binom{v_\beta-xv_\beta'}{v_\beta'}
    &=
    \underbrace{
    \left[
        \bigl(U_\beta-\beta\K*(U_\beta+U_\beta')\bigr)
        \begin{pmatrix} -x & -x^2 \\ 1 & x \end{pmatrix}
        -\beta(\K*U_\beta)
        \begin{pmatrix} 0 & -x \\ 0 & 1 \end{pmatrix}
    \right]
    }_{O((1+x^2)e^{ax})}
    \binom{v_\beta-xv_\beta'}{v_\beta'}.
\end{align*}
These coefficients converge pointwise to their values at $\beta=0$,
and hence also in $L^1(-\infty,0)$. Since $v_\beta(0)=1/2$ and
$v_\beta'(0)\to v_0'(0)$, Gronwall's inequality gives uniform
convergence of $v_\beta-xv_\beta',v_\beta'$ on $(-\infty,0]$. Thus
\begin{align*}
    \sup_{x\le0}
    \frac{|U_\beta(x)-U_0(x)|}{(1+|x|)e^x}
    \to0
    \qquad\text{as }\beta\to0.
\end{align*}
By the Fisher--KPP asymptotics
\cite[Eq.~(1.4)]{faye2019asymptotic} and the positivity of $U_0$,
we have
\begin{align*}
    \inf_{x\le0}\frac{U_0(x)}{(1+|x|)e^x}>0.
\end{align*}
Hence $U_\beta\ge U_0/2$ on $(-\infty,0]$ for all small $|\beta|$.
On $[0,\infty)$, the same bound follows from uniform convergence
and $U_0(x)\ge U_0(0)=1/2$. This proves positivity after
decreasing $\beta_*$ if necessary.
\end{proof}

\bibliographystyle{plain}
\bibliography{references}
\end{document}